\documentclass[12pt, reqno]{amsart}

\usepackage{amsthm,amsmath,amssymb,amsfonts}
\usepackage{natbib}
\setcitestyle{square,semicolon}
\usepackage{txfonts}
\usepackage{placeins}
\usepackage{graphicx}
\usepackage[colorlinks=true, allcolors=blue]{hyperref}
\usepackage{enumitem}
\usepackage{fullpage}

\usepackage{tikz}
\usepackage{booktabs,needspace}
\usepackage{xurl}
\usepackage{bookmark}
\hypersetup{
  pdftitle={A Universal Logistic Limit and Confidence Intervals from Total Variation Denoising},
  pdfauthor={Hirofumi Ota, Taishi Kuzumoto, Masaaki Imaizumi},
  bookmarksnumbered=true,
  pdfdisplaydoctitle=true
}
\newcommand{\doi}[1]{\mbox{doi~\href{https://doi.org/#1}{\nolinkurl{#1}}}}

\newcommand{\R}{\mathbb{R}}
\newcommand{\bP}{\mathbb{P}}

\renewcommand{\hat}{\widehat}

\renewcommand{\leq}{\leqslant}
\renewcommand{\geq}{\geqslant}

\theoremstyle{definition}\newtheorem*{question}{Question}
\theoremstyle{plain}\newtheorem{theorem}{Theorem}[section]
\theoremstyle{remark}\newtheorem{assumption}[theorem]{Assumption}
\theoremstyle{remark}\newtheorem{remark}[theorem]{Remark}
\newtheorem*{rankremark}{Remark}
\theoremstyle{plain}\newtheorem{lemma}[theorem]{Lemma}
\theoremstyle{plain}\newtheorem{proposition}[theorem]{Proposition}
\theoremstyle{plain}\newtheorem{corollary}[theorem]{Corollary}

\DeclareMathOperator{\Var}{Var}
\DeclareMathOperator{\E}{\mathbb{E}}
\DeclareMathOperator*{\argmin}{argmin}
\newcommand{\KL}{\mathsf{KL}}

\numberwithin{equation}{section}
\AddToHook{cmd/bibitem/before}{\rightskip=0pt plus 2em\relax}
\date{\today}

\title[A universal logistic limit and confidence intervals from TVD]{A Universal Logistic Limit and\\
Confidence Intervals from Total Variation Denoising}

\author[H. Ota]{Hirofumi Ota}
    \address[H. Ota]{Komaba Institute for Science, Graduate School of Arts and Sciences, The University of Tokyo.}
    \email{hirofumi-ota@g.ecc.u-tokyo.ac.jp}
\author[T. Kuzumoto]{Taishi Kuzumoto}
    \address[T. Kuzumoto]{Graduate School of Economics, The University of Tokyo.}
    \email{taishikuzumoto@gmail.com}
\author[M. Imaizumi]{Masaaki Imaizumi}
    \address[M. Imaizumi]{Graduate School of Arts and Sciences, The University of Tokyo; RIKEN Center for Advanced Intelligence Project; Kyoto University}
    \email{imaizumi@g.ecc.u-tokyo.ac.jp}

\NewCommandCopy{\TVDoriginalbf}{\bf}
\RenewDocumentCommand{\bf}{}{\TextOrMath{\TVDoriginalbf}{\boldsymbol}}
\begin{document}

\begin{abstract}
We construct confidence intervals for the one-sided limits of a regression function at a prespecified design point where the function may be discontinuous. Our construction is based on the pointwise minmax formula of \cite{chatterjee2024minmax} for total variation denoising (TVD). Under a one-sided pointwise H\"{o}lder condition, this formula allows us to bound the target up to a single noise term and to reduce the analysis of its distribution to a first-exit problem for partial sums. After normalization, the noise term converges in distribution to a standard logistic variable, yielding an explicit critical value. More generally, we derive a distributional approximation for TVD applied to pure noise that is uniform over all ranks and show that the limiting two-sided tail probabilities decrease strictly with the rescaled distance from the nearer end of the sample. The proposed intervals are uniformly asymptotically valid even with estimated variance. To first order, their expected lengths depend on the error distribution only through its variance but can vary with the local shape of the regression function.

\end{abstract}

\maketitle

\section{Introduction}

\subsection{Overview}

We consider the problem of constructing confidence intervals for the one-sided limits of a regression function at a prespecified point \(x\) where the function may be discontinuous. Suppose that we observe $n$ i.i.d.\ pairs
$(X_i,Y_i)\in[0,1]\times\R$ from the model
\begin{equation}\label{eq:model}
 Y_i=f(X_i)+\sigma_0\varepsilon_i,\qquad i=1,\ldots,n,
\end{equation}
where $f\colon[0,1]\to\R$ is an unknown regression function and
$\sigma_0>0$. The covariates have a density bounded above and
bounded away from zero on $[0,1]$, and the errors are i.i.d.\
with mean zero and unit variance and are independent of the covariates.

Our parameters of interest are the one-sided limits $f_-(x)$ and
$f_+(x)$. At an interior point of continuity, both coincide with
$f(x)$, while at a jump their difference gives the size of the
discontinuity. Since $f$ may be smooth on one side of $x$ and
have further jumps on the other, we impose a pointwise H\"older
condition only on the side of interest. This condition bounds
the deviation of $f$ from its limit but allows discontinuities
arbitrarily close to $x$.

Even under the same H\"older bound, functions may approach their
limits quite differently. An interval of fixed length given the
design cannot reflect these differences.

\begin{question}
Can we construct a confidence interval for a one-sided limit
whose expected length varies to first order with the local shape
of $f$, while maintaining uniform asymptotic coverage and attaining
the minimax rate for worst-case expected length over a given
H\"older class?
\end{question}
We use total variation denoising (TVD) because the responses
determine which neighboring observations it pools. We fit TVD
twice, first subtracting the pointwise H\"older bound from each
response and then adding it to each original response. The two
fits can pool different observations, allowing the interval
length to reflect the local shape of $f$.

\subsection{Contributions}

Our main contributions are threefold.

First, we construct a confidence interval for either one-sided
limit and establish its coverage and length properties.
We order the observations on the chosen side by distance from $x$.
By the pointwise minmax formula of \citet{chatterjee2024minmax},
the two fitted values nearest to $x$ bracket the sum of the
target limit and a single random term.
For known variance and a deterministic penalty, the worst-case
conditional noncoverage probability in either direction is exactly
equal to the corresponding tail probability of this random term
in finite samples (see \eqref{eq:general-one-sided}).
Its limiting distribution yields an explicit critical value.
Even when the same variance estimate determines both the penalty
and the critical value, the asymptotic coverage probability is
at least the nominal level uniformly over the model class
(Theorem~\ref{thm:ci}).
With the penalty in Section~\ref{sec:variance-estimation},
the worst-case expected length attains the minimax rate if
the error class contains the standard normal law
(Remark~\ref{rem:minimax}).

Second, we characterize the distribution of the random term used
for calibration. It is the first coordinate of the TVD fit to the
vector of unobserved errors. Its normalized limit is standard logistic,
irrespective of the location of $x$. More generally, for deterministic
penalties we use first exits of partial sums to approximate the
marginal distributions of all coordinates of this fit uniformly
over ranks, thresholds and admissible error laws
(Theorem~\ref{thm:logistic}). At every positive threshold, the
limiting two-sided tail probability decreases strictly with the
rescaled distance from the nearer end of the ordered sample.
For a fixed error law, a finite second moment suffices. For a class
of error laws, uniform integrability of the squared errors suffices
for the full approximation and is necessary even for uniform
accuracy at a single one-sided tail probability at the first
rank (Theorem~\ref{thm:criterion}).

This analysis also yields an interval for $f(x)$ when $x$ is an
interior point and $f$ is constant on a fixed neighborhood of $x$.
In this case we fit TVD to the full sample in covariate order.
The normalized estimation error converges in distribution to the
average of two independent standard logistic variables.\footnote{While
preparing this manuscript, we became aware of the concurrent work
of \citet{ghoshal2026limit} on the limiting distribution of TVD at
interior points. See Section~\ref{sec:related} and
Appendix~\ref{app:interior-comparison} for the relation between
the two results.}
The interval does not require the width of the constant region
(Proposition~\ref{prop:interior} and Corollary~\ref{cor:interior-ci}).

Third, we determine how the expected length of the one-sided
interval depends on the error law and on the regression function.
Uniformly over the model class, replacing the errors by Gaussian
errors of the same variance has no first-order effect on expected
length (Theorem~\ref{thm:length-universal}). When the local
average of the design density and the rescaled regression function
converge, we express the limiting normalized expected length as
a functional of the local profile, provided the variance is known
or consistently estimated (Theorem~\ref{thm:local}). For instance,
under a uniform design and at confidence levels of at least 95\%,
a jump approaching $x$ can yield a smaller limit than a constant
signal for a suitable penalty (Remark~\ref{rem:affine}).

We also quantify the cost of leaving the H\"older constant
unspecified when the exponent and neighborhood are known.
A single procedure can attain the rate for each fixed class up
to an arbitrarily slowly diverging factor while retaining uniform
asymptotic coverage on that class. Under Gaussian errors, such a
factor is necessary even at the zero function
(Corollary~\ref{cor:unknown-L}).
\Needspace{5\baselineskip}
\subsection{Related work}\label{sec:related}

Locally adaptive regression splines and trend filtering allow
the degree of smoothing to vary across the design space \citep{mammen1997locally,kim2009ell_1,tibshirani2014adaptive}.
For inference, the requirement of uniform coverage limits the
extent to which expected length can adapt to unknown smoothness
\citep{low1997nonparametric,cai2004adaptation}. Under shape
restrictions, \citet{cai2013shape} relate expected length to a
local modulus of continuity, and \citet{deng2021confidence}
use pivotal limits of block estimators for pointwise inference.
We study how expected length varies within a given pointwise
H\"older class, allowing $f$ to oscillate arbitrarily within
the prescribed bounds.

When $f$ has jumps, much of the literature concerns the locations
and sizes of the jumps \citep{wu1993kernel} or confidence sets
for the locations and the underlying curve
\citep{gijbels2004interval,frick2014multiscale}. In regression
discontinuity designs, the parameter of interest is often the
difference between the one-sided limits at a known design point
\citep{calonico2014robust,armstrong2020simple}. For either limit,
a natural approach is to form a weighted average of nearby
responses and account for its maximum bias over the function
class. When the weights are determined by the design, this
approach leads to fixed-length confidence intervals
\citep{armstrong2018optimal,armstrong2020simple} closely related
to minimax linear estimation \citep{sacks1978linear,donoho1994statistical}.
In our construction, the observations entering each average
also depend on the responses. Remark~\ref{rem:affine} compares
the resulting expected length with that of the optimal
fixed-length affine interval.

Total variation regularization has long been used to estimate
signals with abrupt changes
\citep{rudin1992nonlinear,mammen1997locally,tibshirani2005sparsity}.
For TVD, which is trend filtering of order zero, the minmax
formula of \citet{chatterjee2024minmax} expresses each coordinate
in terms of averages over intervals containing that coordinate.
Our construction exploits the monotonicity of these averages
in the responses. Extending it to higher orders is less
straightforward, as the local polynomial fits can have negative
weights
\citep[Definition~1.3]{chatterjee2024minmax}. Our analysis complements existing pointwise error bounds
\citep{zhang2023element,chatterjee2024minmax}.

\citet{ghoshal2026limit} also build on the pointwise minmax
formula of \citet{chatterjee2024minmax}.
They use it to derive the limiting distribution of the TVD
estimation error at a fixed interior point of a constant segment.
For a piecewise constant regression function with finitely many
jumps on an equally spaced grid, they establish a Brownian limit
for the $\sqrt n$-scaled estimation error when $\lambda=c\sqrt n$
with $c>0$ fixed, assuming that the errors have a finite absolute
moment of order greater than two
\citep[Theorem~1.1]{ghoshal2026limit}.
The limit depends on the distances to the ends of the segment
and the directions of the adjacent jumps.

We use the minmax formula to construct confidence intervals
for one-sided limits without requiring local constancy.
Under a one-sided pointwise H\"older condition, we exploit
the monotonicity and translation equivariance of TVD to
bracket the target up to a single noise term.
This allows us to separate the calibration problem from
the unknown local behavior of the regression function.
We further use the minmax formula to reduce the distributional
analysis of this noise term to a first-exit problem for
partial sums.

Our limiting distributions can also be recovered as small-penalty
limits of the Brownian functional of \citet{ghoshal2026limit}.
Their pointwise convergence theorem, however, does not directly
imply our uniform distributional approximation.
Specifically, for a constant function on the same grid, we first
let $n\to\infty$ with $c$ and the evaluation point fixed.
We then rescale the Brownian functional and let $c\downarrow0$.
A fixed interior point gives the law in
Proposition~\ref{prop:interior}.
Allowing the point to approach a sample boundary as $c\downarrow0$
gives the remaining laws in Theorem~\ref{thm:logistic}
(Appendix~\ref{app:interior-comparison}).

To obtain a uniform approximation for the discrete estimator,
we analyze first exits of partial sums at each rank. This allows us to let $\lambda\to\infty$ and
$\lambda/\sqrt n\to0$ jointly as $n\to\infty$, with the rank
and error law varying with $n$. The strict ordering of the
limiting tails follows from a comparison of the exit probabilities.
At a fixed interior point both exits occur within the constant
segment with probability tending to one, so the limit is free
of the segment lengths and jump directions, at the cost of a
slower rate. Our full-sample result
under random design therefore requires constancy only near $x$,
whereas inference on the one-sided limits allows $f$ to vary
on both sides of $x$.

The interior law also has a probabilistic interpretation through
the taut string representation of TVD
\citep{mammen1997locally,davies2001local}. It coincides with
the limiting occupation measure of the slopes of a Brownian
taut string in a strip of unit width
\citep{lifshits2025asymptotic}. Its distribution function can
also be recovered from the probability that the origin lies
on a downward slope of Brownian motion with drift
\citep{faggionato2009slopes}.

\subsection{Notation}

Unless otherwise stated, probabilities and expectations are taken
over both the design and the errors. The subscripts $p,f,Q$ refer
to the design density, regression function and standardized error
law, respectively. We write $\E_p$ for expectation over the design
and $\Phi$ for the standard normal law and its distribution function.
We use bold italic letters for vectors and interpret vector
inequalities coordinatewise. We write $\bf{1}$ for the vector of ones.

We write $\xrightarrow{p}$ and $\xrightarrow{d}$ for convergence
in probability and in distribution, respectively, and
$\xrightarrow{\text{a.s.}}$ for almost sure convergence. We use
$\to$ for convergence of deterministic quantities. In the
regression model, unless otherwise specified, $n\to\infty$ with $x$, the
side of interest, the model classes, $\sigma_0$ and the nominal
noncoverage level $\gamma$ fixed.

\subsection{Organization}

Section~\ref{sec:setup} introduces the model and constructs the
interval. Section~\ref{sec:main-results} derives the limit laws
for TVD and their implications for inference. Section~\ref{sec:local-length}
examines how the error law and the local shape of $f$ affect
expected length. Sections~\ref{sec:simulation} and~\ref{sec:discussion}
present the simulation study and discussion, respectively.
The appendices contain all proofs.

\section{Model and interval construction}\label{sec:setup}

We construct confidence intervals for the one-sided limits
and show how to combine them for inference on the jump or,
when the limits coincide, on their common value.
We observe independent pairs $(X_i,Y_i)$, $i=1,\ldots,n$, from
\eqref{eq:model} with measurable $f\colon[0,1]\to\R$ and
$\sigma_0>0$. Fix $x\in[0,1]$ and a side on which to estimate
$f_\pm(x)=\lim_{t\downarrow0}f(x\pm t)$. We use the upper sign
on the right and the lower sign on the left, and take $r>0$
such that $(x,x+r]$ or $[x-r,x)$, respectively, lies in $[0,1]$.
At $0$ and $1$ only the inward limit is defined.

\Needspace{8\baselineskip}
\begin{assumption}\label{ass:setup}
\leavevmode
\begin{enumerate}[label=\textup{(\roman*)},ref=\textup{(\roman*)},leftmargin=*]
\item\label{ass:noise-moments} \emph{Errors.} The errors are i.i.d.\ with law
$Q\in\mathcal Q$ and are independent of the design $\bf{X}=(X_1,\ldots,X_n)$.
Each $Q\in\mathcal Q$ has mean zero and variance one. The squared errors are
uniformly integrable over $\mathcal Q$, in the sense that
\[
 \lim_{M\to\infty}\sup_{Q\in\mathcal Q}
 \E_Q\bigl[\varepsilon_1^2\mathbb I\{|\varepsilon_1|>M\}\bigr]=0.
\]
\item\label{ass:design-holder} \emph{Design.} The covariates are i.i.d.\
with density $p\in\mathcal P$, where $\mathcal P$ is the class of
densities on $[0,1]$ satisfying $p_{\min}\leq p\leq p_{\max}$ almost
everywhere for fixed $0<p_{\min}\leq1\leq p_{\max}<\infty$.
\item\label{ass:target-envelope} \emph{One-sided pointwise H\"older bound.}
For prespecified $r,L>0$ and $0<\alpha\leq1$, the regression function
belongs to the class $\mathcal F$ of measurable functions on $[0,1]$
for which the selected limit $f_\pm(x)$ exists and
\begin{equation}\label{eq:known-target-envelope}
 |f(x\pm t)-f_\pm(x)|\leq Lt^\alpha,\qquad 0<t\leq r.
\end{equation}
\end{enumerate}
\end{assumption}

Parts~\ref{ass:noise-moments} and~\ref{ass:design-holder} impose
standard conditions on the errors and the random design.
Uniform integrability of the squared errors ensures that the
approximation in Theorem~\ref{thm:logistic} is uniform over
$\mathcal Q$. The density bounds imply that the probability of
any subinterval of $[0,1]$ is comparable to its length.

The usual H\"older condition on an interval bounds the difference
$|f(u)-f(v)|$ by $L|u-v|^\alpha$ for every pair of points in
the interval. In part~\ref{ass:target-envelope}, each value of
$f$ in the chosen neighborhood is compared only with
$f_\pm(x)$. Thus \eqref{eq:known-target-envelope} permits
jumps arbitrarily close to $x$ and leaves both $f(x)$ and the
behavior of $f$ on the opposite side unrestricted.

\subsection{Total variation denoising and one-sided limits}\label{sec:oracle-ident}

Let $K$ be the number of observations in the chosen one-sided
neighborhood. For $K\geq1$, relabel these observations and
their errors, breaking ties by the original indices, so that
\[
 X_i=x\pm t_i\quad(1\leq i\leq K),\qquad
 0<t_1\leq\cdots\leq t_K\leq r .
\]
With
\[
 \bf{Y}=(Y_i)_{i=1}^K,\qquad \bf{\varepsilon}=(\varepsilon_i)_{i=1}^K,\qquad
 \bf{\theta}=\bigl(f(x\pm t_i)\bigr)_{i=1}^K,\qquad
 \bf{b}=(Lt_i^\alpha)_{i=1}^K,
\]
\eqref{eq:model} and \eqref{eq:known-target-envelope} yield
\begin{equation}\label{eq:window-model}
 \bf{Y}=\bf{\theta}+\sigma_0\bf{\varepsilon},\qquad
 \bf{\theta}-\bf{b}\leq f_\pm(x)\bf{1}\leq\bf{\theta}+\bf{b}.
\end{equation}
Since the ordering depends only on $\bf{X}$, the reordered errors are
conditionally i.i.d.\ with law $Q$.

For an ordered vector $\bf{v}\in\R^N$ and $\lambda>0$, the TVD
estimator is defined by
\begin{equation}\label{eq:side-tvd-map}
 \hat{\bf{\theta}}_\lambda(\bf{v})=\argmin_{\bf{\vartheta}\in\R^N}
 \left\{\frac12\|\bf{\vartheta}-\bf{v}\|_2^2+
 \lambda\sum_{j=1}^{N-1}|\vartheta_{j+1}-\vartheta_j|\right\}.
\end{equation}
We write $\hat\theta_{\lambda,j}(\bf{v})$ for the $j$th coordinate
of this vector. The pointwise minmax formula of
\citet[Theorem~1.1 and Definition~1.2]{chatterjee2024minmax}
implies that each coordinate is nondecreasing in the responses
and translation equivariant. Taking $N=K$ and applying these
properties to \eqref{eq:window-model} yields
\[
 \hat{\bf{\theta}}_\lambda(\bf{Y}-\bf{b})
 \leq f_\pm(x)\bf{1}+\hat{\bf{\theta}}_\lambda(\sigma_0\bf{\varepsilon})
 \leq\hat{\bf{\theta}}_\lambda(\bf{Y}+\bf{b}).
\]

For every $j$, the two fitted values at rank $j$ bracket
$f_\pm(x)+\hat\theta_{\lambda,j}(\sigma_0\bf{\varepsilon})$.
We choose a rank
that minimizes the largest possible gap between the two fitted
values over all response vectors. Since $0\leq b_1\leq\cdots\leq b_K$,
Proposition~\ref{prop:identification} gives, for each fixed design
and penalty,
\begin{equation}\label{eq:rank-choice}
 1\in\argmin_{1\leq j\leq K} 
 \sup_{\bf{v}\in\R^K}
 \bigl\{\hat\theta_{\lambda,j}(\bf{v}+\bf{b})-\hat\theta_{\lambda,j}(\bf{v}-\bf{b})\bigr\}.
\end{equation}
Thus, for any prespecified $x$, we use the fitted value at the
observation nearest to $x$ on the chosen side. In distance order
this is $T_\lambda(\bf{v}):=\hat\theta_{\lambda,1}(\bf{v})$, and the vector
inequality above yields
\begin{equation}\label{eq:identification}
 T_\lambda(\bf{Y}-\bf{b})\leq f_\pm(x)+T_\lambda(\sigma_0\bf{\varepsilon})\leq T_\lambda(\bf{Y}+\bf{b}).
\end{equation}

\subsection{Construction of the confidence interval}\label{sec:calibration}

By \eqref{eq:identification}, extending the interval between
$T_\lambda(\bf{Y}-\bf{b})$ and $T_\lambda(\bf{Y}+\bf{b})$ by $w\geq0$ in each
direction ensures coverage of $f_\pm(x)$ whenever
$|T_\lambda(\sigma_0\bf{\varepsilon})|\leq w$. Under the conditions of
Theorem~\ref{thm:logistic}, $(2\lambda/\sigma_0^2)T_\lambda(\sigma_0\bf{\varepsilon})$
converges in distribution to a standard logistic variable $G$.
Since $\bP(|G|>y)=2/(1+e^y)$ for $y\geq0$, the critical value
at scale $\sigma$ for nominal coverage $1-\gamma$ is given by
\begin{equation}\label{eq:logistic-margin}
 w_\sigma=\frac{\sigma^2}{2\lambda}\log(2/\gamma-1),
 \qquad 0<\gamma<1 .
\end{equation}
When $\sigma_0$ is known, the confidence interval for $f_\pm(x)$
based on the observations on the corresponding side of $x$ is given by
\begin{equation}\label{eq:tvd-ci}
 \hat C_n^\pm(x)=[T_\lambda(\bf{Y}-\bf{b})-w_{\sigma_0},\
          T_\lambda(\bf{Y}+\bf{b})+w_{\sigma_0}],\qquad K\geq1 .
\end{equation}

\subsection{Choice of penalty and estimation of scale}\label{sec:variance-estimation}

The length of \eqref{eq:tvd-ci} is the difference between the
two TVD estimates plus twice the critical value. As $\lambda$
increases, the critical value decreases, whereas the upper bound
on the difference in \eqref{eq:pathwise-width} is nondecreasing.
Balancing these terms in the expected length bound of
Proposition~\ref{app:finite-length-bounds} leads to the choice
$\lambda=c\lambda_{n,0}$ for a fixed $c>0$, where
\begin{equation}\label{eq:implemented-lambda}
 \lambda_{n,0}=\sigma_0^{(2\alpha+2)/(2\alpha+1)}
 L^{-1/(2\alpha+1)}(np_{\min})^{\alpha/(2\alpha+1)}.
\end{equation}
Minimizing the leading term of this bound gives
\begin{equation}\label{eq:default-c}
 c_\star=\left\{\frac{\log(2/\gamma-1)}{2}\right\}^{(1+\alpha)/(1+2\alpha)}
          \left(\frac{1+\alpha}{\alpha}\right)^{1/(1+2\alpha)} .
\end{equation}
Although $c_\star$ depends only on $\alpha$ and $\gamma$,
computing the penalty in \eqref{eq:implemented-lambda} also
requires a lower bound $p_{\min}$ on the design density.
Since the length bound is uniform over $\mathcal F$, $c_\star$
need not minimize expected length at a given $f$.

When the variance is unknown, we use the successive difference
estimator studied by \citet{rice1984bandwidth}. In the distance
ordering of Section~\ref{sec:oracle-ident}, it is given by
\begin{equation}\label{eq:var-estimator-local}
 \hat\sigma_K^2=\frac1{2(K-1)}\sum_{i=2}^K(Y_i-Y_{i-1})^2,\qquad K\geq2 .
\end{equation}
To obtain $\hat\lambda$, replace $\sigma_0$ by $\hat\sigma_K$
in \eqref{eq:implemented-lambda} and multiply the result by $c$.
We recommend taking
$c=c_\star$ and using $\hat\lambda$ and $\hat\sigma_K$ in place
of $\lambda$ and $\sigma_0$ in \eqref{eq:logistic-margin} and
\eqref{eq:tvd-ci}. We also study the effect of estimating the
critical value alone with a deterministic penalty.

When \eqref{eq:tvd-ci} is undefined, we set $\hat C_n^\pm(x)=\{0\}$
by convention.

\begin{remark}\label{rem:contrast}
Suppose Assumption~\ref{ass:setup} holds on both sides of $x$.
With $\hat C_n^\pm(x)=[\ell_\pm,u_\pm]$ constructed at level
$1-\gamma/2$ on each side, use $[\ell_+-u_-,u_+-\ell_-]$ for
the jump $f_+(x)-f_-(x)$. If $f_-(x)=f_+(x)$, the intersection
of the two intervals gives a confidence interval for the common
limit, with an empty intersection replaced by a singleton.
At a point of continuity this limit equals $f(x)$.

Under the conditions of Theorem~\ref{thm:ci}\textup{(a)}, each
of these two intervals has asymptotic coverage at least
$1-\gamma$ uniformly over its respective class
(Appendix~\ref{app:both-sides}).
\end{remark}

\section{Pointwise limit laws and inference}\label{sec:main-results}
We first derive the distributions needed to calibrate the intervals.
We then establish coverage and length bounds and quantify the
cost of an unknown H\"older constant.

\Needspace{14\baselineskip}
\subsection{Limit distributions of individual TVD coordinates}\label{sec:logistic}

Computing \eqref{eq:tvd-ci} requires two fits, one to
$\bf{Y}-\bf{b}$ and the other to $\bf{Y}+\bf{b}$.
To analyze coverage, \eqref{eq:identification} introduces the
unobserved random variable $T_\lambda(\sigma_0\bf{\varepsilon})$.
We study its distribution together with those of the other
coordinates of $\hat{\bf{\theta}}_\lambda(\sigma_0\bf{\varepsilon})$.
For deterministic $\lambda$, the conditional distribution of
this vector depends on the design only through $K$, which we
may therefore take to be deterministic.

We begin with the first coordinate.
Since every interval of indices containing $1$ is an initial
segment, the pointwise minmax formula reduces to
\begin{equation}\label{eq:first-coordinate}
 T_\lambda(\bf{v})=\min_{1\leq m\leq K}
 \max\left\{\max_{1\leq s<m}\left(\bar v_s-\frac\lambda s\right),\
 \bar v_m+\frac\lambda m\mathbb I\{m<K\}\right\},
\end{equation}
where $\bar v_m=m^{-1}\sum_{i=1}^m v_i$ and $\max\emptyset=-\infty$.
Updating the inner maximum as $m$ increases gives an $O(K)$
algorithm for evaluating $T_\lambda(\bf{v})$.

For $\bf{v}=\sigma_0\bf{\varepsilon}$ and $y\in\R$, subtracting the threshold
$y\sigma_0^2/(2\lambda)$ from each $\bar v_k$ in
\eqref{eq:first-coordinate} and multiplying by $k/\lambda$ yields
the partial sums $S_k$ below. Let $J$ denote the first exit time
from $(-1,1]$ truncated at $K$, so that
\[
 S_k=\frac{\sigma_0}{\lambda}\sum_{i=1}^k\varepsilon_i
       -\frac{k\sigma_0^2}{2\lambda^2}y,\qquad
 J=\min\bigl(\{1\leq k<K:S_k\notin(-1,1]\}\cup\{K\}\bigr).
\]
Lemma~\ref{plug:g-exit} then gives the first-exit representation
\[
 \left\{\frac{2\lambda}{\sigma_0^2}T_\lambda(\sigma_0\bf{\varepsilon})\leq y\right\}
 =\{S_J\leq0\}
 =\{J<K, S_J\leq-1\}\cup\{J=K, S_K\leq0\}.
\]
The half-open interval $(-1,1]$ in the definition of $J$ makes
this identity valid even when the error law has atoms.

At time $t=k\sigma_0^2/\lambda^2$ the partial sum $S_k$ has mean
$-yt/2$ and variance $t$. Thus $(\lambda/\sigma_0)^2$ observations
correspond to one unit of time. Let $W$ be a standard Brownian
motion. Under the conditions of Theorem~\ref{thm:logistic},
for every fixed $T>0$ we have (Appendix~\ref{app:logistic})
\[
 \bigl(S_{\lfloor(\lambda/\sigma_0)^2 t\rfloor}\bigr)_{0\leq t\leq T}
 \xrightarrow{d}\bigl(W(t)-yt/2\bigr)_{0\leq t\leq T}
 \quad\text{in }D[0,T]\quad(K\to\infty).
\]
Since $K/(\lambda/\sigma_0)^2\to\infty$, $\bP(S_J\leq0)$ converges
to the probability that $W(t)-yt/2$ hits $-1$ before $1$.

For a general rank $j$, we split the sample at $j$. In the limit,
the observations on the longer side determine the initial value
of a process that runs from $j$ toward the nearer end of the
sample. Under the conditions of Theorem~\ref{thm:logistic}, the rescaled distances to the farther
and nearer ends are, respectively,
\[
 \frac{\max\{j-1,K-j\}}{(\lambda/\sigma_0)^2}
 \longrightarrow\infty,\qquad
 a_{K,j}=\frac{\min\{j-1,K-j\}}{(\lambda/\sigma_0)^2}.
\]
The limiting initial value $U_y$ is independent of the Brownian
motion $W$ on the shorter side. For $-1<u<1$, $\bP(U_y>u)$ is
the probability that a Brownian motion with drift $-y/2$ starting
at zero hits $u+1$ before $u-1$ (Appendices~\ref{app:interior}
and~\ref{app:rank}). Hence $U_y$ has density proportional to
$e^{-yu}$ on $(-1,1)$.

For a limiting time horizon $a\in[0,\infty]$, define
\[
 \mathcal Z_y(t)=U_y+W(t)-yt/2,\qquad
 \tau_y=\inf\{t\geq0:|\mathcal Z_y(t)|=1\},\qquad
 H_a(y)=\bP\{\mathcal Z_y(a\wedge\tau_y)\leq0\}.
\]
At $j=1$ we have $a_{K,1}=0$. Taking $u=0$ in the description
of $U_y$ recovers the probability of hitting $-1$ before $1$
as $H_0(y)=\bP(U_y\leq0)$.

\Needspace{14\baselineskip}
\begin{theorem}[Uniform approximation over ranks]\label{thm:logistic}
Let $\bf{\varepsilon}\in\R^K$ have i.i.d.\ coordinates with law
$Q\in\mathcal Q$ as in Assumption~\ref{ass:setup}\ref{ass:noise-moments}.
If $K\to\infty$, $\lambda/\sigma_0\to\infty$ and
$\lambda^2/(\sigma_0^2K)\to0$ along a deterministic sequence, then
\begin{equation}\label{eq:uniform-rank}
 \lim_{K\to\infty}\sup_{Q\in\mathcal Q}\max_{1\leq j\leq K}
 \sup_{y\in\R}\left|
 \bP_Q \left\{\frac{2\lambda}{\sigma_0^2}
 \hat\theta_{\lambda,j}(\sigma_0\bf{\varepsilon})\leq y\right\}
 -H_{a_{K,j}}(y)\right|=0.
\end{equation}
Each $H_a$ is a continuous distribution function symmetric about
zero. For each $y\in\R$, $H_a(y)$ is continuous in
$a\in[0,\infty]$ and, for $y>0$, strictly increasing in $a$.
The two extreme cases are given by
\[
 H_0(y)=\frac1{1+e^{-y}},\qquad
 H_\infty(y)=\bP\{(G_1+G_2)/2\leq y\},
\]
where $G_1,G_2$ are independent standard logistic variables.
\end{theorem}

\begin{rankremark}[Choice of rank]
For a fixed penalty, \eqref{eq:rank-choice} compares the gaps
between the two fitted values. Since the first rank has the
largest critical value $H_{a_{K,j}}^{-1}(1-\gamma/2)$, this
comparison alone does not order the interval lengths.
For a fixed design and scale, consider the maximum interval length
over all response vectors. For $0<\gamma\leq1/2$, minimizing
this maximum over penalties at the first rank gives the same
infimum as optimizing over both rank and penalty (Proposition~\ref{prop:joint-rank}).
\end{rankremark}

The standard logistic limit holds at every fixed rank and, more
generally, whenever $a_{K,j}\to0$. When $a_{K,j}\to a\in(0,\infty)$,
the first-exit problem has a finite time horizon $a$. For each
threshold $y$, partitioning the event defining $H_a(y)$
according to whether the process exits by time $a$ gives
\[
 H_a(y)=\bP\{\tau_y\leq a, \mathcal Z_y(\tau_y)=-1\}
       +\bP\{\tau_y>a, \mathcal Z_y(a)\leq0\}.
\]
As $a\to\infty$, the second probability vanishes and the first
converges to $H_\infty(y)$.

For $0<a<\infty$ and $y>0$, we have $H_0(y)<H_a(y)<H_\infty(y)$.
Yet $H_a$ and $H_\infty$ have asymptotically equivalent upper
tails. For each fixed $a\in(0,\infty]$,
\[
 1-H_a(y)\sim 2y e^{-2y}\qquad (y\to\infty).
\]
Since a centered logistic distribution with scale $s>0$ has
upper tail asymptotic to $e^{-y/s}$, only $H_0$ is logistic.
More generally, no two distinct members of this family are
rescalings of one another (Appendix~\ref{app:rank}).

The strict ordering yields the sharp marginal
tail bound
\[
 \lim_{K\to\infty}\sup_{Q\in\mathcal Q}\max_{1\leq j\leq K}
 \bP_Q\left\{\frac{2\lambda}{\sigma_0^2}
   \big|\hat\theta_{\lambda,j}(\sigma_0\bf{\varepsilon})\big|>y\right\}
 =\frac{2}{1+e^y},\qquad y>0 .
\]
Thus the standard logistic quantile is the smallest common
asymptotic cutoff for the absolute values of the normalized noise
coordinates when the tail probability is controlled separately
at each rank.

For a fixed $x\in(0,1)$, each one-sided interval
$\hat C_n^\pm(x)$ uses the first rank in distance order.
When $f$ is constant near $x$,
we can also estimate $f(x)$ by applying TVD to the full sample
in covariate order. The observation nearest to $x$ then typically
has many neighbors on either side. Let $\bf{Y}_{[\cdot]}=(Y_{[1]},\ldots,Y_{[n]})$,
where $Y_{[j]}$ is the response associated with $X_{(j)}$, the
$j$th order statistic of the covariates.
For $n\geq3$, let $i=i(x)$ minimize $|X_{(j)}-x|$ over
$2\leq j\leq n-1$, choosing the smaller rank in case of a tie.
We take $N=n$ in \eqref{eq:side-tvd-map} and define
\[
 \hat f_\lambda(x)=\hat\theta_{\lambda,i(x)}(\bf{Y}_{[\cdot]}).
\]
Restricting $i$ to interior ranks ensures that a neighboring
response is available on each side for variance estimation.

Fix $0<\delta<\min\{x,1-x\}$ and let $\mathcal F_0$ be the class
of measurable functions on $[0,1]$ that are constant on
$[x-\delta,x+\delta]$.

\Needspace{8\baselineskip}
\begin{proposition}[Interior limit]\label{prop:interior}
Suppose that parts~\ref{ass:noise-moments} and~\ref{ass:design-holder}
of Assumption~\ref{ass:setup} hold. If $\lambda$ is deterministic
with $\lambda\to\infty$ and $\lambda/\sqrt n\to0$ as $n\to\infty$, then
\[
 \lim_{n\to\infty}\sup_{\substack{p\in\mathcal P, f\in\mathcal F_0\\Q\in\mathcal Q}}
 \sup_{y\in\R}
 \left|\bP_{p,f,Q} \left\{\frac{2\lambda}{\sigma_0^2}
       \bigl(\hat f_\lambda(x)-f(x)\bigr)\leq y\right\}-H_\infty(y)\right|
 =0 .
\]
\end{proposition}

Conditional on the design, the observations on either side of
$X_{(i)}$ give rise to two independent first-exit problems
(Appendix~\ref{app:interior}). With probability tending to one,
the number of observations on each side within the constant
neighborhood is of order $n$. Both exits occur on the smaller
scale of $(\lambda/\sigma_0)^2$ observations, which explains
why the limiting law is independent of the segment boundaries.

\Needspace{12\baselineskip}
To use this law for inference, we estimate the variance from
responses near rank $i$. For
$h=\min\{i-1,n-i,\lceil\lambda^2\rceil\}$, let $\hat\sigma^2(x)$
be the estimator in \eqref{eq:var-estimator-local} applied to
$Y_{[i-h]},\ldots,Y_{[i+h]}$.

\Needspace{10\baselineskip}
\begin{corollary}\label{cor:interior-ci}
Suppose that the conditions of Proposition~\ref{prop:interior} hold.
For $0<\gamma<1$, let $q_\gamma=H_\infty^{-1}(1-\gamma/2)$. Then the
confidence interval
\begin{equation}\label{eq:interior-ci}
 I_n(x)=\left[\hat f_\lambda(x)-\frac{q_\gamma\hat\sigma^2(x)}{2\lambda}, 
              \hat f_\lambda(x)+\frac{q_\gamma\hat\sigma^2(x)}{2\lambda}\right]
\end{equation}
satisfies the uniform coverage property
\[
 \lim_{n\to\infty}\sup_{\substack{p\in\mathcal P, f\in\mathcal F_0\\Q\in\mathcal Q}}
 \left|\bP_{p,f,Q}\{f(x)\in I_n(x)\}-(1-\gamma)\right|
 =0 .
\]
\end{corollary}

The radius $\delta$ specifies the class over which coverage is
uniform, but its value is unnecessary for computing
\eqref{eq:interior-ci}. Proposition~\ref{prop:interior} gives
$\hat f_\lambda(x)-f(x)=O_p(\lambda^{-1})$ uniformly over
$p\in\mathcal P$, $f\in\mathcal F_0$ and $Q\in\mathcal Q$.
Since the limit is nondegenerate and $\lambda/\sqrt n\to0$,
this rate is slower than $n^{-1/2}$. Appendix~\ref{app:interior} gives
an explicit expression for $H_\infty$ and the proofs of
Proposition~\ref{prop:interior} and Corollary~\ref{cor:interior-ci}.

\Needspace{22\baselineskip}
\subsection{Coverage and expected length for one-sided limits}\label{sec:coverage}

For inference on $f_\pm(x)$, the bracket in
\eqref{eq:identification} yields a lower bound on coverage.
The same construction applies at any prespecified $x$ for which
the chosen neighborhood lies in $[0,1]$. In particular, the
bounds below hold along any deterministic sequence of such points
and sides with $r,L,\alpha$ fixed, taking $\mathcal F$ in
Assumption~\ref{ass:setup} at the corresponding point and side.
This is a pointwise coverage statement.

\begin{theorem}[Coverage and expected length]\label{thm:ci}
Suppose that Assumption~\ref{ass:setup} holds. For a deterministic
penalty, let $\hat C_n^\pm(x)$ be given by \eqref{eq:tvd-ci} with either
$\sigma_0$ or $\hat\sigma_K$ in the critical value.
\begin{enumerate}[label=\textup{(\alph*)},leftmargin=*]
\item If $\lambda\to\infty$ and $\lambda/\sqrt n\to0$ as $n\to\infty$, then
\begin{equation}\label{eq:general-coverage}
 \liminf_{n\to\infty}\inf_{Q\in\mathcal Q}\inf_{f\in\mathcal F,\ p\in\mathcal P}
 \bP_{p,f,Q}\{f_\pm(x)\in\hat C_n^\pm(x)\}\geq1-\gamma .
\end{equation}
\item If $\lambda=c\lambda_{n,0}$ for some fixed $c>0$, with
$\lambda_{n,0}$ as in \eqref{eq:implemented-lambda}, then
\[
 \sup_{Q\in\mathcal Q}\sup_{f\in\mathcal F,\ p\in\mathcal P}
 \E_{p,f,Q}|\hat C_n^\pm(x)|=O\bigl(n^{-\alpha/(2\alpha+1)}\bigr).
\]
\end{enumerate}
For every fixed $c>0$, \eqref{eq:general-coverage} and the bound
in \textup{(b)} also hold for the plug-in interval with penalty
$\hat\lambda$ and critical value $w_{\hat\sigma_K}$.
\end{theorem}

\begin{remark}\label{rem:minimax}
If $N(0,1)\in\mathcal Q$, the rate in
Theorem~\ref{thm:ci}\textup{(b)} is minimax optimal among intervals
satisfying \eqref{eq:general-coverage}. The inclusion of the standard
normal law is used only to derive the matching lower bound at the
zero function in Proposition~\ref{prop:local-lower-bound}.
\end{remark}

To see why the coverage in \eqref{eq:general-coverage} may exceed
$1-\gamma$, suppose first that the variance is known. On
$\{K\geq1\}$, noncoverage implies
$|T_\lambda(\sigma_0\bf{\varepsilon})|>w_{\sigma_0}$ by
\eqref{eq:identification}. The probability of this last event
conditional on $K\geq1$ tends to $\gamma$ by
Theorem~\ref{thm:logistic}, but the inclusion can be strict.

For $K\geq2$, the conditional bias of the variance estimator is
\[
 \E_{f,Q}(\hat\sigma_K^2\mid \bf{X})-\sigma_0^2
 =\frac{1}{2(K-1)}\sum_{i=2}^K(\theta_i-\theta_{i-1})^2\geq0 .
\]
The proof uses concentration about this conditional mean
(Lemma~\ref{plug:scale-lower}). With a fixed penalty the variance
estimate enters only through the critical value. With $\hat\lambda$
it also affects both TVD estimates. Appendix~\ref{app:estimated-coverage}
establishes the logistic limit with the true variance in the
normalization and uses the nonnegative conditional bias to control
the estimated critical value.

\Needspace{11\baselineskip}
\subsection{Uniform accuracy of logistic calibration}\label{sec:approx}

For known variance and a deterministic penalty, the bound on
noncoverage is sharp in each direction separately. Conditional on
a design with $K\geq1$, the probability that the lower endpoint
of $\hat C_n^\pm(x)$ exceeds $f_\pm(x)$ is maximized at
$\bf{\theta}=f_\pm(x)\bf{1}+\bf{b}$. The probability that the upper
endpoint falls below $f_\pm(x)$ is maximized at
$\bf{\theta}=f_\pm(x)\bf{1}-\bf{b}$. By \eqref{eq:general-one-sided},
these maxima are the upper and lower tail probabilities of
$T_\lambda(\sigma_0\bf{\varepsilon})$ at the corresponding critical
values. We now characterize when either probability converges
uniformly to $\gamma/2$.

\Needspace{10\baselineskip}
\begin{theorem}[One-sided calibration]\label{thm:criterion}
Let $\mathcal Q$ be a class of mean-zero, unit-variance laws and
let $\bf{\varepsilon}\in\R^K$ have i.i.d.\ coordinates with law
$Q\in\mathcal Q$. Set $\sigma_0=1$ and consider any deterministic
sequence with $K\to\infty$, $\lambda\to\infty$ and
$K/\lambda^2\to\infty$. For fixed $\nu\in\{-1,1\}$ and $0<\gamma<1$,
\begin{equation}\label{eq:directional-unif}
 \lim_{K\to\infty}\sup_{Q\in\mathcal Q}
 \left|\bP_Q\{2\lambda\nu T_\lambda(\bf{\varepsilon})>\log(2/\gamma-1)\}
       -\frac{\gamma}{2}\right|=0
\end{equation}
if and only if the squared errors are uniformly integrable over
$\mathcal Q$.
\end{theorem}

Theorem~\ref{thm:logistic} gives \eqref{eq:uniform-rank}
under uniform integrability, and taking $j=1$ in
\eqref{eq:uniform-rank} implies \eqref{eq:directional-unif}.
Thus the same condition characterizes both the approximation
over all ranks and accuracy at a single tail probability at the
first rank. The two maximal probabilities of noncoverage in
opposite directions need not be attained by the same function.

For the first coordinate alone, if
$\sup_{Q\in\mathcal Q}\E_Q|\varepsilon_1|^3<\infty$ and
$\sigma_0=1$, Theorem~\ref{thm:logistic-rate} bounds the error
of the logistic approximation by
$O(\lambda^{-1}+\exp\{-c_0K/\lambda^2\})$ for an absolute $c_0>0$.

\Needspace{11\baselineskip}
\subsection{Inference with an unknown H\"older constant}\label{sec:unknown-L}

The interval in \eqref{eq:tvd-ci} uses $L$ to bound the deviation
of $f$ from its one-sided limit. We now take $\alpha$ and $r$
as given but suppose that no upper bound on $L$ is available.
Write $\mathcal F(L)$ for the class in
Assumption~\ref{ass:setup}\ref{ass:target-envelope}. We require
one sequence of intervals to satisfy \eqref{eq:general-coverage}
on each $\mathcal F(L)$, taking $n\to\infty$ with $L>0$ fixed.

To dispense with the shifts in \eqref{eq:tvd-ci}, we apply TVD
to the $m$ nearest observations on the chosen side within distance
$r$. With $\kappa=\alpha/(2\alpha+1)$, let $\ell_n$ be any positive
deterministic sequence satisfying $\ell_n=o(n^\kappa)$, and set
$m=\lceil n^{2\kappa}\rceil$ and $\lambda=n^\kappa/\ell_n$.
For $K\geq m\geq2$, let $\bf{Y}^{(m)}$ consist of the first $m$ entries
of $\bf{Y}$ and compute $\hat\sigma_m^2$ from these entries by
\eqref{eq:var-estimator-local}. With $w_{\hat\sigma_m}$ as in
\eqref{eq:logistic-margin}, define
\begin{equation}\label{eq:unknown-L-ci}
 J_n=\bigl[T_\lambda(\bf{Y}^{(m)})-w_{\hat\sigma_m}, 
            T_\lambda(\bf{Y}^{(m)})+w_{\hat\sigma_m}\bigr].
\end{equation}
Otherwise set $J_n=\{0\}$.

\Needspace{15\baselineskip}
\begin{corollary}\label{cor:unknown-L}
Suppose that parts~\ref{ass:noise-moments} and~\ref{ass:design-holder}
of Assumption~\ref{ass:setup} hold. If $\ell_n\to\infty$, then
for every fixed $L>0$,
\begin{align*}
 \lim_{n\to\infty}\sup_{\substack{p\in\mathcal P,  f\in\mathcal F(L)\\Q\in\mathcal Q}}
 \left|\bP_{p,f,Q}\{f_\pm(x)\in J_n\}-(1-\gamma)\right|&=0,\\
 \lim_{n\to\infty}\sup_{\substack{p\in\mathcal P,  f\in\mathcal F(L)\\Q\in\mathcal Q}}
 \left|\lambda\E_{p,f,Q}|J_n|-\sigma_0^2\log(2/\gamma-1)\right|&=0 .
\end{align*}
Conversely, suppose that $\Phi\in\mathcal Q$ and that a single
sequence of intervals $C_n$ with measurable endpoints satisfies
\eqref{eq:general-coverage} on $\mathcal F(L)$ for every fixed
$L>0$. Then, for each $L>0$,
\begin{equation}\label{eq:unknown-L-lower}
 \lim_{n\to\infty}\inf_{p\in\mathcal P,  f\in\mathcal F(L)}
 n^\kappa \E_{p,f,\Phi}|C_n|=\infty .
\end{equation}
\end{corollary}

Thus, when $\Phi\in\mathcal Q$, a single procedure can satisfy
\eqref{eq:general-coverage} and have expected length
$O(\ell_n n^{-\kappa})$ uniformly on each fixed class if and
only if $\ell_n\to\infty$. For $J_n$, the smaller penalty makes
the effect of the signal variation negligible on the scale of
the estimation error. \citet[Section~4.2]{armstrong2020simple}
discuss this use of undersmoothing in local polynomial regression.
For confidence bands, \citet[Proposition~1]{hoffmann2011adaptive}
give a lower bound for an unknown H\"older radius, and
\citet[Section~6.4]{gine2016mathematical} discuss how the cost of
undersmoothing can grow arbitrarily slowly.

\section{Expected length}\label{sec:local-length}

For $J_n$ in Corollary~\ref{cor:unknown-L}, the
leading term of expected length is the same for all functions
in a fixed H\"older class. We now return to the interval
$\hat C_n^\pm(x)$, which
uses the specified constant $L$ and attains the rate in
Theorem~\ref{thm:ci}. We examine how the error law and the
local shape of $f$ affect expected length at this rate.

\subsection{Universality of expected length}\label{sec:length-universal}

To isolate the effect of the error distribution, we compare
conditional expected lengths at the same design and regression
function. Throughout this section $\lambda=c\lambda_{n,0}$ with
$c>0$ fixed serves as the reference penalty for normalization,
including when the interval uses $\hat\lambda$.
For a deterministic penalty and $K\geq2$, the length is given by
\[
 |\hat C_n^\pm(x)|=T_\lambda(\bf{Y}+\bf{b})-T_\lambda(\bf{Y}-\bf{b})+2w_\sigma,
 \qquad \sigma\in\{\sigma_0,\hat\sigma_K\}.
\]
By \eqref{eq:plugin-signal-energy}, the conditional expectation
of the last term depends on the error law only through its
variance. It remains to compare the expected separation of the
two estimates. With the plug-in penalty, the comparison must also
account for the dependence of all three terms on $\hat\lambda$.

\Needspace{9\baselineskip}
\begin{theorem}[Universality of expected length]\label{thm:length-universal}
Suppose that Assumption~\ref{ass:setup} holds and fix $c>0$.
For $\lambda=c\lambda_{n,0}$ and either known or estimated scale,
\begin{equation}\label{eq:length-universal}
 \lim_{n\to\infty}\sup_{\substack{p\in\mathcal P, f\in\mathcal F\\Q\in\mathcal Q}}
 \frac{\lambda}{\sigma_0^2} 
 \E_p\left|
 \E_{f,Q}\bigl(|\hat C_n^\pm(x)|\mid \bf{X}\bigr)
 -\E_{f,\Phi}\bigl(|\hat C_n^\pm(x)|\mid \bf{X}\bigr)
 \right|=0 .
\end{equation}
For estimated scale, \eqref{eq:length-universal} also holds when
the interval uses $\hat\lambda$ in place of $\lambda$, with the
normalizing factor $\lambda/\sigma_0^2$ unchanged.
\end{theorem}

Thus the difference between the normalized conditional expected
lengths converges to zero in $L^1$ with respect to the design
distribution, uniformly in $p,f,Q$. In particular, the unconditional
expected lengths differ by $o(n^{-\alpha/(2\alpha+1)})$ uniformly,
whether or not $\Phi\in\mathcal Q$. The pathwise bound in
\eqref{eq:pathwise-width} lets us pass from convergence in distribution along
subsequences to convergence of conditional expectations without
assuming local convergence of the rescaled regression functions
(Appendix~\ref{sec:length-proof}).

\subsection{Dependence on the local shape of the regression function}\label{sec:local-law}

In the proof of Theorem~\ref{thm:logistic}, the first exit occurs on the scale
of $(\lambda/\sigma_0)^2$ observations. If the design density averaged
over a shrinking neighborhood on the chosen side of $x$
converges to $p_*>0$, the
corresponding distance scale and normalized H\"older bound are
\[
 s_n=\frac{\lambda^2}{np_*\sigma_0^2},\qquad
 \Delta:=\frac{\lambda Ls_n^\alpha}{\sigma_0^2}
 =c^{2\alpha+1}(p_{\min}/p_*)^\alpha .
\]
Thus $Ls_n^\alpha$ and $w_{\sigma_0}$ are both of order
$\sigma_0^2/\lambda$.

A sequence $f_n\in\mathcal F$ has local profile $g$ if, for every
fixed $T>0$,
\begin{equation}\label{eq:local-drift}
 g_n(u):=\frac{\lambda}{\sigma_0^2}
 \{f_n(x\pm s_nu)-f_{n,\pm}(x)\},\qquad
 \lim_{n\to\infty}\|g_n-g\|_{L^1[0,T]}=0 .
\end{equation}
Let $W$ be a standard Brownian motion and let $\mathcal T$ be
the functional in \eqref{eq:path-functional}. For a profile $g$, set
\begin{align*}
 H_\pm(t)&=\int_0^t\{g(u)\pm\Delta u^\alpha\} du,\\
 \mathcal L(g)&=\log(2/\gamma-1)
    +\E\{\mathcal T(W+H_+)-\mathcal T(W+H_-)\}.
\end{align*}
The signs in $H_\pm$ refer to the shifts $\pm \bf{b}$ on the chosen
side of $x$. The two evaluations of $\mathcal T$ use the same Brownian motion.

\Needspace{8\baselineskip}
\begin{theorem}[Local limit of expected length]\label{thm:local}
Suppose that Assumption~\ref{ass:setup} holds. Fix $p\in\mathcal P$
such that $t^{-1}\int_0^t p(x\pm v) dv\to p_*>0$ as $t\downarrow0$
and let $f_n\in\mathcal F$ satisfy \eqref{eq:local-drift}.
For known variance and $\lambda=c\lambda_{n,0}$ with $c>0$ fixed,
\begin{equation}\label{eq:profile-length}
 \lim_{n\to\infty}\sup_{Q\in\mathcal Q}
 \left|\frac{\lambda}{\sigma_0^2}\E_{p,f_n,Q}|\hat C_n^\pm(x)|
       -\mathcal L(g)\right|=0 .
\end{equation}
If $\hat\sigma_K^2\xrightarrow{p}\sigma_0^2$ as $n\to\infty$
under $\bP_{p,f_n,Q_n}$ for every sequence $Q_n\in\mathcal Q$, then
\eqref{eq:profile-length} also holds with estimated variance for
either penalty $\lambda$ or $\hat\lambda$.
\end{theorem}

The critical value contributes $\log(2/\gamma-1)$ to the
limiting normalized length. Only the expected separation of
the two TVD estimates depends on $g$.

The consistency condition holds for every fixed $f\in\mathcal F$
and for sequences of functions of uniformly bounded variation on
the chosen side of $x$. For a deterministic penalty,
\eqref{eq:local-length} gives the correction to the limiting
expression when the bias of the variance estimator persists.

\Needspace{6\baselineskip}

For example, if $f(x\pm t)-f_\pm(x)=aLt^\alpha+o(t^\alpha)$ as
$t\downarrow0$, then
\[
 g(u)=a\Delta u^\alpha,\qquad |a|\leq1 .
\]
Thus constant functions and, more generally, functions whose
deviation from the one-sided limit is $o(t^\alpha)$ have profile
$g=0$. Opposite coefficients $a$ and $-a$ give the same limiting
expected length after normalization, since Brownian symmetry and
the identity $T_\lambda(-\bf{v})=-T_\lambda(\bf{v})$ imply
$\mathcal L(-g)=\mathcal L(g)$ (Appendix~\ref{sec:path-limit-proof}).

\begin{remark}\label{rem:affine}
Suppose that $p\equiv1$, $p_{\min}=1$ and $0<\gamma\leq0.05$.
For a jump at distance $\rho s_n$, consider the profile
$g_\rho(u)=\Delta u^\alpha(2\mathbb I\{u\leq\rho\}-1)$.
By Theorem~\ref{thm:all}, there exist $c,\rho>0$ such that
$\mathcal L(g_\rho)<\mathcal L(0)$. The sequence attaining the two H\"older bounds in succession
has uniformly bounded variation. Hence Theorem~\ref{thm:local}
gives this ordering for every $Q\in\mathcal Q$ even with
estimated variance. For Gaussian errors of known variance, let $C_{\rm aff}$
denote the limiting normalized length of the shortest affine
interval whose length depends only on the design and whose
finite-sample conditional coverage is at least $1-\gamma$ over
$\mathcal F$ for designs with $K\geq1$. Then
\[
 \mathcal L(g_\rho)<C_{\rm aff}<\mathcal L(0).
\]
The multiplier $c$ need not equal $c_\star$.
\end{remark}

\Needspace{10\baselineskip}
\section{Simulation study}\label{sec:simulation}

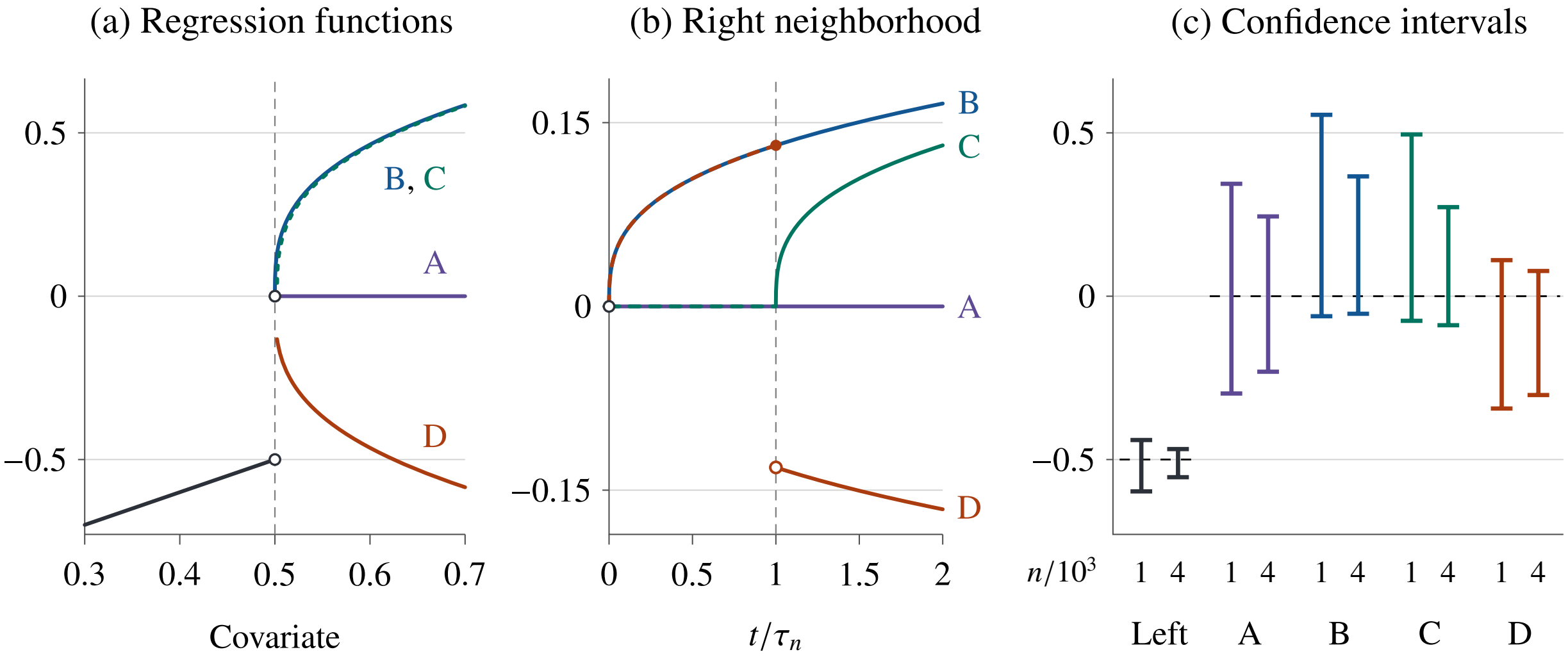
\begin{figure}[p]
\centering
\definecolor{common}{RGB}{44,48,56}
\definecolor{profileA}{RGB}{94,74,148}
\definecolor{profileB}{RGB}{18,87,148}
\definecolor{profileC}{RGB}{0,117,95}
\definecolor{profileD}{RGB}{171,60,15}
\begin{tikzpicture}[x=.98pt,y=1pt,font=\footnotesize,
 axisline/.style={draw=black!70,line width=.38pt},
 guide/.style={draw=black!18,line width=.35pt},
 curve/.style={line width=1.12pt,line cap=round},
 boundary/.style={draw=black!50,densely dashed,line width=.42pt}]
\node at (56,150) {\small (a) Regression functions};
\node at (216,150) {\small (b) Right neighborhood};
\node at (379,150) {\small (c) Confidence intervals};
\foreach \y/\lab in {22/-0.5,70/0,118/0.5}{
 \draw[guide] (0,\y)--(114,\y);
 \draw[axisline] (-2,\y)--(0,\y) node[left=1pt] {$\lab$};
}
\draw[axisline] (0,134)--(0,0)--(114,0);
\foreach \x/\lab in {0/0.3,28.5/0.4,57/0.5,85.5/0.6,114/0.7}
 \draw[axisline] (\x,0)--(\x,-3) node[below=1pt] {$\lab$};
\node at (57,-30) {Covariate};
\draw[boundary] (57,0)--(57,134);
\draw[curve,common] (0,2.8)--(57,22);
\draw[curve,profileA] (57,70)--(114,70);
\draw[curve,profileB] (57.000000,70.000000)
 ..controls (57.000000,88.713714) and (57.000000,107.427427)..
 (114.000000,126.141141);
\draw[curve,profileC,dash pattern=on 1.2pt off 2.7pt] (57.647316,70.000000)
 ..controls (57.647316,88.642603) and (57.647316,107.285207)..
 (114.000000,125.927810);
\draw[curve,profileD] (57.647316,57.380898)
 ..controls (59.879846,42.873552) and (69.812152,28.366206)..
 (114.000000,13.858859);
\draw[common,fill=white,line width=.65pt] (57,22) circle[radius=1.55pt] (57,70) circle[radius=1.55pt];
\node[profileA] at (105,80) {A};
\node at (99,104) {\textcolor{profileB}{B}, \textcolor{profileC}{C}};
\node[profileD] at (105,29) {D};
\begin{scope}[xshift=154pt]
\foreach \y/\lab in {13/-0.15,67/0,121/0.15}{
 \draw[guide] (0,\y)--(100,\y);
 \draw[axisline] (-2,\y)--(0,\y) node[left=1pt] {$\lab$};
}
\draw[axisline] (0,134)--(0,0)--(100,0);
\foreach \x/\lab in {0/0,25/0.5,50/1,75/1.5,100/2}
 \draw[axisline] (\x,0)--(\x,-3) node[below=1pt] {$\lab$};
\node at (50,-30) {$t/\tau_n$};
\draw[boundary] (50,0)--(50,134);
\draw[curve,profileA] (0,67)--(100,67);
\draw[curve,profileB] (0.000000,67.000000)
 ..controls (0.000000,86.873840) and (-0.000000,106.747680)..
 (100.000000,126.621520);
\draw[curve,profileC] (50.000000,67.000000)
 ..controls (50.000000,82.773877) and (50.000000,98.547754)..
 (100.000000,114.321632);
\draw[curve,profileD] (50.000000,19.678368)
 ..controls (62.996052,15.578406) and (79.370053,11.478443)..
 (100.000000,7.378480);
\draw[curve,profileC,dashed] (0,67)--(50,67);
\draw[curve,profileD,dashed] (0.000000,67.000000)
 ..controls (0.000000,82.773877) and (-0.000000,98.547754)..
 (50.000000,114.321632);
\fill[profileD] (50,114.321632) circle[radius=1.65pt];
\draw[profileD,fill=white,line width=.75pt] (50,19.678368) circle[radius=1.65pt];
\draw[common,fill=white,line width=.65pt] (0,67) circle[radius=1.55pt];
\node[profileA] at (108,67) {A};
\node[profileB] at (108,127) {B};
\node[profileC] at (108,114) {C};
\node[profileD] at (108,8) {D};
\end{scope}
\begin{scope}[xshift=302pt]
\foreach \y/\lab in {22/-0.5,70/0,118/0.5}{
 \draw[guide] (0,\y)--(135,\y);
 \draw[axisline] (-2,\y)--(0,\y) node[left=1pt] {$\lab$};
}
\draw[axisline] (0,134)--(0,0)--(135,0);
\draw[black,dashed,line width=.52pt] (2,22)--(25,22) (29,70)--(134,70);
\foreach \x/\lab in {14/Left,41/A,68/B,95/C,122/D}{
 \node at (\x,-29) {\lab};
 \node at ({\x-5.5},-11) {\scriptsize $1$};
 \node at ({\x+5.5},-11) {\scriptsize $4$};
}
\node[left=0pt] at (0,-11) {\scriptsize $n/10^3$};
\draw[common,line width=1.25pt] (8.5,12.639232)--(8.5,27.735656)
  (5.25,12.639232)--++(6.5,0) (5.25,27.735656)--++(6.5,0);
\draw[profileA,line width=1.25pt] (35.5,41.403175)--(35.5,103.030446)
  (32.25,41.403175)--++(6.5,0) (32.25,103.030446)--++(6.5,0);
\draw[profileB,line width=1.25pt] (62.5,64.109917)--(62.5,123.303424)
  (59.25,64.109917)--++(6.5,0) (59.25,123.303424)--++(6.5,0);
\draw[profileC,line width=1.25pt] (89.5,62.764377)--(89.5,117.529324)
  (86.25,62.764377)--++(6.5,0) (86.25,117.529324)--++(6.5,0);
\draw[profileD,line width=1.25pt] (116.5,36.990528)--(116.5,80.594680)
  (113.25,36.990528)--++(6.5,0) (113.25,80.594680)--++(6.5,0);
\draw[common,line width=1.25pt] (19.5,16.809023)--(19.5,25.077202)
  (16.25,16.809023)--++(6.5,0) (16.25,25.077202)--++(6.5,0);
\draw[profileA,line width=1.25pt] (46.5,47.804176)--(46.5,93.440680)
  (43.25,47.804176)--++(6.5,0) (43.25,93.440680)--++(6.5,0);
\draw[profileB,line width=1.25pt] (73.5,64.835111)--(73.5,105.209793)
  (70.25,64.835111)--++(6.5,0) (70.25,105.209793)--++(6.5,0);
\draw[profileC,line width=1.25pt] (100.5,61.466760)--(100.5,96.171027)
  (97.25,61.466760)--++(6.5,0) (97.25,96.171027)--++(6.5,0);
\draw[profileD,line width=1.25pt] (127.5,40.954963)--(127.5,77.411824)
  (124.25,40.954963)--++(6.5,0) (124.25,77.411824)--++(6.5,0);
\end{scope}
\end{tikzpicture}
\caption{Regression functions in Cases A--D at $n=4000$ (a), detail near $x$ (b)
and individual $95\%$ intervals in the first Gaussian replication
for each $n$ (c). Horizontal dashed lines mark the one-sided limits.}
\label{fig:example}
\end{figure}

We study the length and coverage of \eqref{eq:tvd-ci} in four
cases with a common jump at $x=1/2$. For $0<t\leq0.2$, we set
$f(x-t)=-1/2-t$ in all four cases and vary the shape on the
right as follows.
\[
 f(x+t)=
 \begin{cases}
  0,                                 & \text{Case A},\\
  t^{1/3},                           & \text{Case B},\\
  (t-\tau_n)_+^{1/3},                & \text{Case C},\\
  t^{1/3}(2\mathbb I\{t\leq\tau_n\}-1), & \text{Case D}.
 \end{cases}
\]
Here $\tau_n=s_n/8$, where $s_n$ is the distance scale in
Section~\ref{sec:local-law} for the right limit evaluated at
$c=c_\star$ and the true variance. At $x+\tau_n$, the regression
function begins to increase continuously from zero in Case C
and has a downward jump in Case D (Figure~\ref{fig:example}).

We use a uniform design on $[0,1]$ and set $\sigma_0=0.25$.
For each error law in Table~\ref{tab:simulation}, standardized to
mean zero and variance one, we use the same design and errors for
all four cases in each replication. We construct separate
$95\%$ intervals for $f_-(x)=-1/2$ and $f_+(x)=0$ with $\alpha=1$
and $1/3$, respectively, and $L=p_{\min}=1$, $r=0.2$. In each
case, we estimate the variance and select the penalty for each side
as in Section~\ref{sec:variance-estimation} with $c=c_\star$.

For both sample sizes and all three error laws, mean length for
the right limit decreases from Case A through Case D. Case D yields
shorter intervals on average and higher empirical coverage than
Case B, although the absolute deviations from the right limit
agree throughout the neighborhood. Empirical coverage exceeds
the nominal level in all settings. Subtracting $\bf{b}$ removes the
entire deviation in Case B, whereas both inequalities in
\eqref{eq:window-model} are strict in Case A. Since $Ls_n^\alpha$
and $w_{\sigma_0}$ have the same order, the H\"older correction
can affect coverage even in large samples.

\begin{table}[p]
\centering\small
\vspace*{9pt}
\caption{Mean length and coverage in $100{,}000$ replications.
Results for the left limit are common to all four cases.
Monte Carlo standard errors are in parentheses, in percentage
points for coverage.}
\label{tab:simulation}
\renewcommand{\arraystretch}{0.94}
\setlength{\tabcolsep}{2pt}
\begin{tabular*}{\linewidth}{@{\extracolsep{\fill}}llrrrr@{}}
\toprule
 & &\multicolumn{2}{c}{$n=1000$}&\multicolumn{2}{c}{$n=4000$}\\
\cmidrule(lr){3-4}\cmidrule(l){5-6}
Errors & Limit & Mean length & Coverage (\%) & Mean length & Coverage (\%)\\
\midrule
Gaussian & Left & 0.16531 {\footnotesize (0.00008)} & 96.886 {\footnotesize (0.055)} & 0.10323 {\footnotesize (0.00005)} & 97.648 {\footnotesize (0.048)} \\
 & Right A & 0.63591 {\footnotesize (0.00017)} & 99.998 {\footnotesize (0.001)} & 0.47835 {\footnotesize (0.00010)} & 99.999 {\footnotesize (0.001)} \\
 & Right B & 0.58177 {\footnotesize (0.00021)} & 97.999 {\footnotesize (0.044)} & 0.43736 {\footnotesize (0.00014)} & 98.058 {\footnotesize (0.044)} \\
 & Right C & 0.53472 {\footnotesize (0.00022)} & 99.942 {\footnotesize (0.008)} & 0.40062 {\footnotesize (0.00015)} & 99.939 {\footnotesize (0.008)} \\
 & Right D & 0.49243 {\footnotesize (0.00026)} & 99.739 {\footnotesize (0.016)} & 0.36527 {\footnotesize (0.00017)} & 99.816 {\footnotesize (0.014)} \\
\midrule
Student $t_3$ & Left & 0.16223 {\footnotesize (0.00011)} & 97.034 {\footnotesize (0.054)} & 0.10238 {\footnotesize (0.00006)} & 97.497 {\footnotesize (0.049)} \\
 & Right A & 0.62892 {\footnotesize (0.00023)} & 99.602 {\footnotesize (0.020)} & 0.47747 {\footnotesize (0.00015)} & 99.554 {\footnotesize (0.021)} \\
 & Right B & 0.57479 {\footnotesize (0.00025)} & 97.350 {\footnotesize (0.051)} & 0.43581 {\footnotesize (0.00017)} & 97.343 {\footnotesize (0.051)} \\
 & Right C & 0.52769 {\footnotesize (0.00026)} & 99.473 {\footnotesize (0.023)} & 0.39862 {\footnotesize (0.00017)} & 99.412 {\footnotesize (0.024)} \\
 & Right D & 0.48509 {\footnotesize (0.00030)} & 99.136 {\footnotesize (0.029)} & 0.36293 {\footnotesize (0.00019)} & 99.172 {\footnotesize (0.029)} \\
\midrule
Bernoulli$(0.1)$ & Left & 0.16498 {\footnotesize (0.00009)} & 96.320 {\footnotesize (0.060)} & 0.10331 {\footnotesize (0.00005)} & 97.661 {\footnotesize (0.048)} \\
 & Right A & 0.63755 {\footnotesize (0.00019)} & 99.801 {\footnotesize (0.014)} & 0.47935 {\footnotesize (0.00012)} & 99.878 {\footnotesize (0.011)} \\
 & Right B & 0.58353 {\footnotesize (0.00019)} & 95.848 {\footnotesize (0.063)} & 0.43920 {\footnotesize (0.00013)} & 95.852 {\footnotesize (0.063)} \\
 & Right C & 0.53560 {\footnotesize (0.00022)} & 99.459 {\footnotesize (0.023)} & 0.40231 {\footnotesize (0.00014)} & 99.595 {\footnotesize (0.020)} \\
 & Right D & 0.49455 {\footnotesize (0.00028)} & 99.155 {\footnotesize (0.029)} & 0.36704 {\footnotesize (0.00018)} & 99.313 {\footnotesize (0.026)} \\
\bottomrule
\end{tabular*}
\end{table}
\section{Discussion}\label{sec:discussion}
We construct confidence intervals for the one-sided limits of
a regression function at a prespecified point. The same standard
logistic quantile calibrates the intervals on both sides of the
point. The expected length can depend to first order on how the
function approaches its limit. In Section~\ref{sec:simulation},
the simulated mean length is smaller in Case D than in Case B
even though the absolute deviations from the right limit agree
at every distance. Replacing the errors by Gaussian errors of
the same variance has no first-order effect on expected length.

Our direct analysis of the discrete estimator gives a marginal
approximation uniform over ranks and error laws as the penalty
diverges more slowly than the square root of the sample size.
The limiting two-sided tails are largest at either end of the
ordered sample. For one-sided inference, ordering observations
by distance from the target point places the term used for
calibration at the first rank for every choice of this point.

Two questions remain. The first concerns adaptation to unknown
smoothness. For a known exponent, an arbitrarily slowly diverging
factor in expected length suffices to accommodate any fixed
H\"older constant (Corollary~\ref{cor:unknown-L}). Under Gaussian
errors, nesting of the classes and \eqref{eq:unknown-L-lower}
preclude the same guarantee for two distinct exponents. See
\citet[Example~1]{cai2004adaptation} for a related result in
Gaussian white noise. It would be useful to identify local
conditions under which a data-dependent choice of neighborhood
and penalty gives uniform asymptotic coverage and attains the
minimax rate for each exponent up to such a factor.

The second question concerns inference at an interior point of
continuity. Under pointwise H\"older bounds on both sides of $x$,
the two one-sided intervals can be combined to cover $f(x)$
(Remark~\ref{rem:contrast}). For TVD applied to the full sample in
covariate order, Proposition~\ref{prop:interior} assumes that $f$
is constant near $x$. Under a two-sided pointwise H\"older
condition of order $\alpha$, it would be useful to determine how
the local shape of $f$ affects the limit law and the choice of
critical values when $\lambda\asymp n^{\alpha/(2\alpha+1)}$.
\clearpage
\appendix
\section{Preliminary results}\label{app:proofs}

We derive \eqref{eq:first-coordinate} from the optimality
conditions for \eqref{eq:side-tvd-map} and use it to bound the
length of the interval and its noncoverage probability.
Throughout this appendix, $A_m(\bf{v})$ denotes the maximum
in \eqref{eq:first-coordinate} for a given $m$.

\begin{lemma}\label{lem:first-coordinate}
For $\bf{v},\bf{v}'\in\R^K$ and $\lambda>0$, $T_\lambda(\bf{v})$ is given by
\eqref{eq:first-coordinate}. Moreover, for $a\in\R$ and $\sigma\ne0$,
\[
 \bf{v}\leq \bf{v}'\ \Longrightarrow\ T_\lambda(\bf{v})\leq T_\lambda(\bf{v}'),
 \qquad T_\lambda(a\bf{1}+\sigma \bf{v})=a+\sigma T_{\lambda/|\sigma|}(\bf{v}).
\]
\end{lemma}

\begin{proof}
Set $\bf{u}=\hat{\bf{\theta}}_\lambda(\bf{v})$. The optimality conditions for
\eqref{eq:side-tvd-map} imply the existence of dual variables satisfying
$z_0=z_K=0$, $|z_j|\leq1$ and
$z_j(u_{j+1}-u_j)=|u_{j+1}-u_j|$ for $1\leq j<K$ such that
\[
 u_i-v_i=\lambda(z_i-z_{i-1}),\qquad
 \bar u_j=\bar v_j+\lambda z_j/j .
\]
In particular,
\[
 \bar v_s-\lambda/s\leq\bar u_s\leq
 \bar v_s+\lambda\mathbb I\{s<K\}/s,\qquad 1\leq s\leq K.
\]
Define
\[
 r_+=\min\bigl(\{1\leq j<K:u_{j+1}>u_1\}\cup\{K\}\bigr),\qquad
 r_-=\min\bigl(\{1\leq j<K:u_{j+1}<u_1\}\cup\{K\}\bigr).
\]
We have $u_i\leq u_1$ for
$i\leq r_+$ and, if $r_+<K$, then $u_{r_++1}>u_1\geq u_{r_+}$ and $z_{r_+}=1$.
Consequently,
\[
 \bar v_{r_+}+\lambda\mathbb I\{r_+<K\}/r_+=\bar u_{r_+},\qquad
 A_{r_+}(\bf{v})\leq\max_{1\leq s\leq r_+}\bar u_s\leq u_1 .
\]
Conversely, $u_i\geq u_1$ for $i\leq r_-$, and $z_{r_-}=-1$
if $r_-<K$. Hence, for every $m$,
\[
 A_m(\bf{v})\geq
 \begin{cases}
  \bar v_m+\lambda\mathbb I\{m<K\}/m\geq\bar u_m\geq u_1,
    &m\leq r_-,\\
  \bar v_{r_-}-\lambda/r_-=\bar u_{r_-}\geq u_1,&m>r_- .
 \end{cases}
\]
These inequalities establish the representation, which implies
monotonicity because each $A_m$ is nondecreasing in every coordinate.
For the equivariance property, take arbitrary $a\in\R$ and
$\sigma\ne0$. Substitution of $\bf{\vartheta}=a\bf{1}+\sigma \bf{w}$ in
\eqref{eq:side-tvd-map} gives
\[
 \tfrac12\|\bf{\vartheta}-a\bf{1}-\sigma \bf{v}\|_2^2+
 \lambda\sum_{i<K}|\vartheta_{i+1}-\vartheta_i|
 =\sigma^2\left\{\tfrac12\|\bf{w}-\bf{v}\|_2^2+
 \frac{\lambda}{|\sigma|}\sum_{i<K}|w_{i+1}-w_i|\right\},
\]
so the two minimizers are related by
$\hat{\bf{\theta}}_\lambda(a\bf{1}+\sigma \bf{v})
=a\bf{1}+\sigma\hat{\bf{\theta}}_{\lambda/|\sigma|}(\bf{v})$.
\end{proof}

\begin{proposition}\label{prop:identification}
Let $K\geq1$ and $\lambda>0$. Under \eqref{eq:window-model},
\eqref{eq:identification} holds. Moreover, for all $\bf{Y}\in\R^K$
and $0\leq b_1\leq\cdots\leq b_K$,
\begin{equation}\label{eq:pathwise-width}
 0\leq T_\lambda(\bf{Y}+\bf{b})-T_\lambda(\bf{Y}-\bf{b})
 \leq 2\min_{1\leq m\leq K}
 \left\{\bar b_m+\frac{\lambda}{m}\mathbb I\{m<K\}\right\}.
\end{equation}
For every $1\leq j\leq K$,
\[
 \sup_{\bf{Y}\in\R^K}\{T_\lambda(\bf{Y}+\bf{b})-T_\lambda(\bf{Y}-\bf{b})\}
 =2T_\lambda(\bf{b})
 \leq \sup_{\bf{Y}\in\R^K}
 \{\hat\theta_{\lambda,j}(\bf{Y}+\bf{b})-\hat\theta_{\lambda,j}(\bf{Y}-\bf{b})\}.
\]
\end{proposition}

\begin{proof}
By \eqref{eq:window-model} and Lemma~\ref{lem:first-coordinate},
\begin{align*}
 &\bf{Y}-\bf{b}\leq f_\pm(x)\bf{1}+\sigma_0\bf{\varepsilon}\leq \bf{Y}+\bf{b}\\
 &\qquad\Longrightarrow\
 T_\lambda(\bf{Y}-\bf{b})\leq f_\pm(x)+T_\lambda(\sigma_0\bf{\varepsilon})
 \leq T_\lambda(\bf{Y}+\bf{b}).
\end{align*}
To establish the upper bound, fix $m$ and choose $j$ such that
$A_j(\bf{Y}-\bf{b})=T_\lambda(\bf{Y}-\bf{b})$. Since $\bar b_s$ is nondecreasing in
$s$, for $j\leq m$ we have
\[
 T_\lambda(\bf{Y}+\bf{b})\leq A_j(\bf{Y}+\bf{b})
 \leq A_j(\bf{Y}-\bf{b})+2\bar b_j\leq T_\lambda(\bf{Y}-\bf{b})+2\bar b_m .
\]
If $j>m$, then $m<K$ and, for every $s\leq m$,
\[
 \bar Y_s+\bar b_s-\lambda/s
 =(\bar Y_s-\bar b_s-\lambda/s)+2\bar b_s
 \leq A_j(\bf{Y}-\bf{b})+2\bar b_m .
\]
The term at $s=m$ in $A_m(\bf{Y}+\bf{b})$ has the opposite sign on the
penalty. Thus
\[
 \bar Y_m+\bar b_m+\lambda/m\leq A_j(\bf{Y}-\bf{b})+2\bar b_m+2\lambda/m,
 \qquad T_\lambda(\bf{Y}+\bf{b})\leq A_m(\bf{Y}+\bf{b}).
\]
Taking the minimum over $m$ gives \eqref{eq:pathwise-width}.
Finally, $A_m(\bf{b})=\bar b_m+\lambda\mathbb I\{m<K\}/m$, whence
\[
 T_\lambda(a\bf{1}+\bf{b})-T_\lambda(a\bf{1}-\bf{b})
 =2T_\lambda(\bf{b})=2\min_{1\leq m\leq K}A_m(\bf{b}).
\]
Since $\bf{b}$ is nondecreasing, sorting any candidate vector in
increasing order cannot increase its squared distance from $\bf{b}$
by the rearrangement inequality. Sorting also reduces its total
variation to its range, or leaves it unchanged. Uniqueness of
the minimizer therefore gives
$\hat\theta_{\lambda,1}(\bf{b})\leq\hat\theta_{\lambda,j}(\bf{b})$.
Taking $\bf{Y}=\bf{0}$ in the last supremum and using
$\hat{\bf{\theta}}_\lambda(-\bf{b})=-\hat{\bf{\theta}}_\lambda(\bf{b})$ proves the claim.
\end{proof}

For every $\lambda>0$ and $w\geq0$, \eqref{eq:identification}
gives the event inclusions
\begin{equation}\label{cmp:calibration-true-inclusion}
 \begin{aligned}
 \{f_\pm(x)<T_\lambda(\bf{Y}-\bf{b})-w\}&\subseteq\{T_\lambda(\sigma_0\bf{\varepsilon})>w\},\\
 \{f_\pm(x)>T_\lambda(\bf{Y}+\bf{b})+w\}&\subseteq\{T_\lambda(\sigma_0\bf{\varepsilon})<-w\}.
 \end{aligned}
\end{equation}
These inclusions hold pathwise even when the penalty and critical
value depend on the data. For $w=w_{\sigma_0}$ and a penalty fixed
given the design, the bounds on the conditional probabilities of
noncoverage are attained separately
(Appendix~\ref{app:general-coverage}).

In the first-exit representation below, the distinction between
strict and weak inequalities is needed for error laws with atoms.

\begin{lemma}\label{plug:g-exit}
For $\bf{v}\in\R^K$, $\lambda>0$ and $w\in\R$, set
\[
 V_j=\sum_{i=1}^j(v_i-w),\qquad
 J=\min\bigl(\{1\leq j<K:V_j\notin(-\lambda,\lambda]\}\cup\{K\}\bigr).
\]
Then
\[
 T_\lambda(\bf{v})>w
 \quad\Longleftrightarrow\quad
 (J<K\ \text{and}\ V_J>\lambda)\quad\text{or}\quad (J=K\ \text{and}\ V_K>0).
\]
\end{lemma}

\begin{proof}
Since $V_s=s(\bar v_s-w)$, the inequality $T_\lambda(\bf{v})\leq w$ is
equivalent to the existence of an $m\leq K$ such that
\[
 \max_{s<m} V_s\leq\lambda,\qquad V_m\leq-\lambda\mathbb I\{m<K\}.
\]
No $m<J$ satisfies the second inequality. If $V_J>\lambda$ and
$J<K$, no $m>J$ satisfies the first. Thus
\[
 \{T_\lambda(\bf{v})\leq w\}
 =\{J<K,\ V_J\leq-\lambda\}\cup\{J=K,\ V_K\leq0\}.
\]
Taking complements proves the claim.
\end{proof}

The following binomial tail bounds apply to the number of
observations in the one-sided neighborhood.

\begin{lemma}\label{cmp:design}
If $N$ is binomial and $0<\mu\leq\E N$, then
$\bP(N\leq\mu/2)\leq e^{-\mu/8}$ and $\bP(N=0)\leq e^{-\mu}$.
\end{lemma}

\begin{proof}
For $N\sim\mathrm{Binomial}(n,q)$ with $nq\geq\mu$,
\begin{align*}
 \bP(N=0)&=(1-q)^n\leq e^{-\mu},\\
 \bP(N\leq\mu/2)&\leq 2^{\mu/2}\E 2^{-N}
 =2^{\mu/2}(1-q/2)^n\leq e^{-(1-\log 2)\mu/2}\leq e^{-\mu/8}.
\end{align*}
\end{proof}


\section{Proofs of Theorem~\ref{thm:logistic}, Proposition~\ref{prop:interior} and Corollary~\ref{cor:interior-ci}}\label{app:known}

We first analyze the coordinate used in the confidence interval,
then derive the interior law, and finally connect the two
through the approximation in \eqref{eq:uniform-rank}.

\subsection{Proof of the logistic limit at the first rank}\label{app:logistic}

At $j=1$, \eqref{eq:uniform-rank} specializes to
\begin{equation}\label{eq:logistic-limit}
 \lim_{K\to\infty}\sup_{Q\in\mathcal Q}\sup_{y\in\R}
 \left|\bP_Q\left\{\frac{2\lambda}{\sigma_0^2}T_\lambda(\sigma_0\bf{\varepsilon})\leq y\right\}
 -\frac1{1+e^{-y}}\right|=0 .
\end{equation}
The upper tail at each threshold in \eqref{eq:logistic-limit}
can be expressed as a two-boundary crossing probability
\citep{wald1945sequential,siegmund1979corrected,stadje1989upper}.
We first restrict the exit time to a fixed interval and then let
the length of this interval tend to infinity.

\begin{proof}
By Lemma~\ref{lem:first-coordinate},
\[
 \frac{2\lambda}{\sigma_0^2}T_\lambda(\sigma_0\bf{v})
 =2(\lambda/\sigma_0)T_{\lambda/\sigma_0}(\bf{v}).
\]
We may therefore assume $\sigma_0=1$ after replacing $\lambda$ by
$\lambda/\sigma_0$. To establish uniformity, take $Q_k\in\mathcal Q$
and let $\lambda_k\to\infty$ and $K_k/\lambda_k^2\to\infty$
jointly as $k\to\infty$. Since the logistic distribution
function is continuous, it suffices to prove convergence at each
fixed $y\in\R$ along every such sequence. Let $\bf{v}_k$ be the vector of
$K_k$ independent errors $\varepsilon_{k,i}$ with law $Q_k$.
At the threshold $w_k=y/(2\lambda_k)$, Lemma~\ref{plug:g-exit}
relates $\{T_{\lambda_k}(\bf{v}_k)>w_k\}$ to the first exit from
$(-1,1]$ of the rescaled process
\[
 S_k(t)=\frac1{\lambda_k}\sum_{i\leq\lambda_k^2t}\varepsilon_{k,i}
-\frac{y\lfloor\lambda_k^2t\rfloor}{2\lambda_k^2},\qquad 0\leq t\leq K_k/\lambda_k^2.
\]

For any fixed $t_0>0$, the cumulative variance on $[0,t_0]$,
given by $\lfloor\lambda_k^2t\rfloor/\lambda_k^2$, converges
uniformly to $t$. Moreover, for each $\delta>0$ the Lindeberg
sum satisfies
\[
 \sum_{i\leq\lambda_k^2t_0}\E\left[\frac{\varepsilon_{k,i}^2}{\lambda_k^2}
 \mathbb I\{|\varepsilon_{k,i}|>\delta\lambda_k\}\right]
 \leq t_0\sup_{Q\in\mathcal Q}\E_Q\bigl[\varepsilon_1^2
 \mathbb I\{|\varepsilon_1|>\delta\lambda_k\}\bigr]\longrightarrow0\quad(k\to\infty)
\]
by uniform integrability. The functional central limit theorem for
independent triangular arrays \citep{billingsley1999convergence}
and uniform convergence of the drift yield
\[
 S_k\ \xrightarrow{d}\ W_y,\qquad
 W_y(t)=W(t)-yt/2,\quad 0\leq t\leq t_0,
\]
in $D[0,t_0]$ with the Skorokhod $J_1$ topology as $k\to\infty$,
where $W$ is standard Brownian motion.

Let $\tau=\inf\{t\geq0:|W_y(t)|=1\}$. Since $W_y$ has continuous
paths, the Skorokhod representation theorem gives a coupling
on which $\sup_{0\leq t\leq t_0}|S_k(t)-W_y(t)|
\xrightarrow{\text{a.s.}}0$. On $\{\tau<t_0\}$, let
$b=W_y(\tau)\in\{-1,1\}$.
By the strong Markov property and the law of the iterated logarithm,
the path crosses the boundary immediately after $\tau$. Hence
there exists $s\in(\tau,t_0)$ such that
\[
 bW_y(s)>1,\qquad \min_{0\leq t\leq s}bW_y(t)>-1 .
\]
Both inequalities hold with $S_k$ in place of $W_y$ for all
sufficiently large $k$. Since $\lambda_k^2t_0<K_k$ eventually,
an upper exit by $t_0$ implies $T_{\lambda_k}(\bf{v}_k)>w_k$ and
a lower exit implies the complementary event, by
Lemma~\ref{plug:g-exit}. Applying Fatou's lemma to the two
exit indicators on $[0,t_0]$ gives
\begin{align*}
 \liminf_{k\to\infty}\bP\{T_{\lambda_k}(\bf{v}_k)>w_k\}
 &\geq\bP\{\tau<t_0, W_y(\tau)=1\},\\
 \liminf_{k\to\infty}\bP\{T_{\lambda_k}(\bf{v}_k)\leq w_k\}
 &\geq\bP\{\tau<t_0, W_y(\tau)=-1\}.
\end{align*}
Since $\bP(\tau=t_0)\leq\bP\{|W_y(t_0)|=1\}=0$, these bounds give
\begin{equation}\label{pf:logistic-sandwich}
 \limsup_{k\to\infty}\left|\bP\{T_{\lambda_k}(\bf{v}_k)>w_k\}
 -\bP\{W_y(\tau)=1\}\right|\leq\bP(\tau>t_0).
\end{equation}
The right-hand side converges to zero as $t_0\to\infty$, since
\[
 \bP(\tau>t_0)\leq\bP\{|W_y(t_0)|<1\}
 \leq\frac{2}{\sqrt{2\pi t_0}} .
\]
To evaluate $q_y=\bP\{W_y(\tau)=1\}$ for $y\ne0$, note
that the exponential martingale $\exp\{yW_y(t)\}$ is
bounded by $e^{|y|}$ up to $\tau$. Optional stopping at
$t\wedge\tau$ followed by bounded convergence as $t\to\infty$ gives
\[
 q_y e^y+(1-q_y)e^{-y}=1,\qquad q_y=\frac1{1+e^y}.
\]
The formula also holds for $y=0$, when symmetry gives $q_y=1/2$.
Having taken $k\to\infty$ at fixed $t_0$ in
\eqref{pf:logistic-sandwich}, we let $t_0\to\infty$ to obtain
\[
 \lim_{k\to\infty}\bP\{2\lambda_k T_{\lambda_k}(\bf{v}_k)\leq y\}
 =1-q_y=\frac1{1+e^{-y}}.
\]
\end{proof}

\begin{remark}\label{rem:penalty-condition}
For $\mathcal Q=\{N(0,1)\}$, convergence in \eqref{eq:logistic-limit}
requires $\lambda/(\sigma_0\sqrt K)\to0$.
Indeed, let $d=\lambda/\sigma_0$ and let $\bar Z$ be the sample
mean of the coordinates of $\bf{Z}\sim N(0,I_K)$. By translation
equivariance,
\[
 2dT_d(\bf{Z})=2d\bar Z+2dT_d(\bf{Z}-\bar Z\bf{1}).
\]
The two summands are independent because the sample mean and the
centered Gaussian vector are independent. If $d/\sqrt K\geq\eta>0$
along a subsequence, then on this subsequence
\[
 \left|\E e^{2\mathrm i tdT_d(\bf{Z})}\right|
 \leq \left|\E e^{2\mathrm i td\bar Z}\right|
 =e^{-2t^2d^2/K}\leq e^{-2\eta^2t^2},\qquad t\in\R .
\]
The characteristic function of the standard logistic law,
$\pi t/\sinh(\pi t)$, exceeds this bound for all sufficiently
large $|t|$, contradicting convergence in distribution.
\end{remark}

\subsection{Proofs of Proposition~\ref{prop:interior} and Corollary~\ref{cor:interior-ci}}\label{app:interior}

Conditional on the design, the ordered responses are independent.
We first consider the corresponding model with
observations $Y_j=\theta_j+\sigma_0\varepsilon_j$, $1\leq j\leq n$,
with deterministic means. For $m<i\leq n-m$, let
\[
 \Theta_{i,m}=\{\bf{\theta}\in\R^n:\theta_j=\theta_i
                    \text{ whenever } |j-i|\leq m\}.
\]
Uniformity over the ranks $i$ will allow us to apply the following
result at the random rank $i(x)$.

For the proof, let $F_2$ denote the distribution function of
$(G_1+G_2)/2$ for independent standard logistic variables $G_1,G_2$.
We identify $F_2$ with $H_\infty$ in Appendix~\ref{app:rank}.

\begin{proposition}\label{prop:sequence-interior}
Suppose that Assumption~\ref{ass:setup}\ref{ass:noise-moments}
holds. Let $m$ and $\lambda$ be deterministic sequences with
$1\leq m\leq(n-1)/2$, $\lambda\to\infty$ and $\lambda^2=o(m)$ as $n\to\infty$.
Then
\[
 \lim_{n\to\infty}\sup_{m<i\leq n-m}
 \sup_{\substack{Q\in\mathcal Q\\ \bf{\theta}\in\Theta_{i,m}}}
 \sup_{y\in\R}
 \left|\bP_{\bf{\theta},Q} \left\{\frac{2\lambda}{\sigma_0^2}
       (\hat\theta_{\lambda,i}(\bf{Y})-\theta_i)\leq y\right\}-F_2(y)\right|
 =0 .
\]
\end{proposition}

\begin{proof}
Write $d=\lambda/\sigma_0$ and, for fixed $y\in\R$, set
$w=\theta_i+\sigma_0 y/(2d)$. To determine whether the $i$th
coordinate of $\hat{\bf{\theta}}_\lambda(\bf{Y})$ exceeds $w$, we fix the
$i$th coordinate of the optimization variable and minimize over
the two sides separately. Let $(j_1,\ldots,j_q)$ be $(1,\ldots,i-1)$
on the left and $(n,\ldots,i+1)$ on the right. On each side, set
$M_0=0$ and define
\[
 M_r=\Pi\{M_{r-1}+(Y_{j_r}-w)/\lambda\},\quad 1\leq r\leq q,
 \qquad \Pi(u)=\max(-1,\min(1,u)).
\]
Denote the terminal values of the two recursions by $M_-$ and $M_+$
on the left and right, respectively. The dynamic programming recursion for the fused lasso
\citep{johnson2013dynamic,kolmogorov2016tree} relates these
quantities to the derivative of the objective after minimization
over all coordinates except $i$.

Let $V_r(t)$ denote the minimum of the objective function over the
coordinates $j_1,\ldots,j_r$, including the penalty for the
difference between the last coordinate and $t$. With $V_0=0$, we
obtain
\[
 g_r(u)=V_{r-1}(u)+\tfrac12(u-Y_{j_r})^2,\qquad
 V_r(t)=\min_u\{g_r(u)+\lambda|u-t|\}.
\]
Suppose inductively that $V_{r-1}$ is convex and continuously
differentiable, as is the case for $V_0$. Then $g'_r$ is continuous
and strictly increasing from $-\infty$ to $\infty$. For
$u_\pm=(g'_r)^{-1}(\pm\lambda)$, the condition
$0\in g'_r(u)+\lambda\partial_u|u-t|$ gives
\[
 V_r(t)=
 \begin{cases}
 g_r(u_-)+\lambda(u_--t),&t<u_-,\\
 g_r(t),&u_-\leq t\leq u_+,\\
 g_r(u_+)+\lambda(t-u_+),&t>u_+.
 \end{cases}
\]
Since the derivatives agree at $u_-$ and $u_+$, $V_r$ is convex
and continuously differentiable with
$V'_r(t)=\lambda\Pi\{g'_r(t)/\lambda\}$. It follows recursively that
\[
 -V'_r(w)/\lambda
 =\Pi\{(-V'_{r-1}(w)+Y_{j_r}-w)/\lambda\}=M_r.
\]
Let $V_-$ and $V_+$ denote the terminal value functions. Since
$\hat\theta_{\lambda,i}(\bf{Y})$ uniquely minimizes the strictly convex
function $t\mapsto\tfrac12(t-Y_i)^2+V_-(t)+V_+(t)$, we have
\begin{align*}
 \hat\theta_{\lambda,i}(\bf{Y})>w
 &\ \Longleftrightarrow\ w-Y_i+V_-'(w)+V_+'(w)<0\\
 &\ \Longleftrightarrow\ M_-+M_++(Y_i-w)/\lambda>0 .
\end{align*}

To determine whether the terminal value $M_q$ of either recursion
exceeds $z$, we work backwards from the observation adjacent
to $i$. This reversal is a discrete form of Siegmund duality
\citep[Section~IV.1]{gueneau2024duality}. We give the argument
to specify the inequalities at the two boundaries for errors
with atoms.
Set $S_0=0$ and $S_k=\lambda^{-1}\sum_{r=1}^k(Y_{i\pm r}-w)$
for $1\leq k\leq m$, with the sign corresponding to that side.
For $-1<z<1$, let
$J=\inf\{1\leq k\leq m:S_k\notin(z-1,z+1]\}$, with $\inf\varnothing=\infty$.
For $k\leq J\wedge m$, the definition of $J$ gives
$-1\leq z-S_{k-1}<1$. Using $\Pi(u)>v$ if and only if $u>v$
for $-1\leq v<1$, we obtain
\begin{align*}
 M_{q-k+1}>z-S_{k-1}
 &\ \Longleftrightarrow\
 M_{q-k}+(S_k-S_{k-1})>z-S_{k-1}\\
 &\ \Longleftrightarrow\ M_{q-k}>z-S_k.
\end{align*}
Iterating from $k=1$ to $k=J$ on $\{J\leq m\}$ shows that
$M_q>z$ if and only if $M_{q-J}>z-S_J$.
An exit through the upper boundary implies $z-S_J<-1$, whereas an
exit through the lower boundary implies $z-S_J\geq1$.
Since $|M_{q-J}|\leq1$ on $\{J\leq m\}$, it follows that
\[
 \{M_q>z\}\cap\{J\leq m\}=\{J\leq m,\ S_J>z+1\}
\]
for arbitrary observations outside the segment.

For $k\leq m$ and $\bf{\theta}\in\Theta_{i,m}$, we have
\[
 S_k=d^{-1}\sum_{r=1}^k\varepsilon_{i\pm r}-ky/(2d^2).
\]
Since $m/d^2\to\infty$, the argument in Appendix~\ref{app:logistic}
applies on every fixed interval $[0,t_0]$. Thus, along any sequence
$Q_n\in\mathcal Q$, as $n\to\infty$,
\[
 (S_{\lfloor d^2t\rfloor})_{0\leq t\leq t_0}
 \ \xrightarrow{d}\ (W_y(t))_{0\leq t\leq t_0}
 \quad\text{in }D[0,t_0]\text{ with the }J_1\text{ topology}.
\]
Let
$\tau_z$ be the first time at which $W_y$ reaches either $z-1$ or
$z+1$. The same continuity argument yields
\[
 \limsup_{n\to\infty}
 \left|\bP(M_q>z)-\bP\{W_y(\tau_z)=z+1\}\right|
 \leq\bP(\tau_z>t_0).
\]
Since $\tau_z<\infty$ almost surely, letting $t_0\to\infty$
identifies the limiting tail probability. For $y\ne0$, optional
stopping as in Appendix~\ref{app:logistic} gives
\begin{align*}
 1&=\E\exp\{yW_y(\tau_z)\}\\
 &=e^{y(z-1)}+\bigl(e^{y(z+1)}-e^{y(z-1)}\bigr)
     \bP\{W_y(\tau_z)=z+1\}.
\end{align*}
For $y=0$, applying optional stopping to $W$ instead yields
$\E W(\tau_z)=0$. It follows that
\[
 \lim_{n\to\infty}\bP(M_q>z)
 =\bP\{W_y(\tau_z)=z+1\}
 =\begin{cases}
 (e^{y(1-z)}-1)/(e^{2y}-1),& y\ne0,\\
 (1-z)/2,& y=0.
 \end{cases}
\]
These tails tend to $1$ as $z\downarrow-1$ and to $0$ as
$z\uparrow1$. Differentiation yields the limiting density
$p_y(z)=ye^{-yz}/(2\sinh y)$ on $(-1,1)$, with $p_0(z)=1/2$.

As $n\to\infty$, $(Y_i-w)/\lambda=\varepsilon_i/d-y/(2d^2)
\xrightarrow{p}0$, and the independent variables $M_-$ and
$M_+$ converge jointly in distribution to independent variables
with density $p_y$. The sum of the limiting variables has a continuous distribution.
By Slutsky's theorem and the derivative criterion above, for $y\ne0$,
\begin{align*}
 \lim_{n\to\infty}\bP\{\hat\theta_{\lambda,i}(\bf{Y})\leq w\}
 &=\int_{-1}^1 p_y(u)\int_{-1}^{-u}p_y(v) dv du\\
 &=\frac{y}{4\sinh^2 y}\int_{-1}^1\{e^{y(1-u)}-1\} du
 =\frac{e^{2y}-1-2y}{4\sinh^2 y}.
\end{align*}
To identify this expression with $F_2(y)$, write
$G_1=\log\{U/(1-U)\}$ for $U$ uniform on $(0,1)$ and independent
of $G_2$. Conditioning on $U$ and substituting
$t=s+e^{2y}(1-s)$ give
\begin{align*}
 F_2(y)&=\int_0^1\frac{e^{2y}(1-s)}{s+e^{2y}(1-s)} ds\\
 &=\frac{e^{2y}}{(e^{2y}-1)^2}\int_1^{e^{2y}}(1-t^{-1}) dt
 =\frac{e^{2y}-1-2y}{4\sinh^2 y}.
\end{align*}
For $y=0$, symmetry gives $1/2$ both for the limiting probability
and for $F_2(0)$.
The argument applies along every sequence of admissible ranks $i$, mean vectors $\bf{\theta}\in\Theta_{i,m}$
and error distributions $Q\in\mathcal Q$. Since $F_2$ is continuous,
convergence of the distribution functions along each such sequence
is uniform in $y$, proving the assertion.
\end{proof}

\begin{proof}[Proof of Proposition~\ref{prop:interior} and Corollary~\ref{cor:interior-ci}]
Let $N_-$ and $N_+$ count the design points in $[x-\delta,x)$
and $(x,x+\delta]$, respectively. Set
\[
 m=\lfloor np_{\min}\delta/2\rfloor,\qquad
 A_n=\{\min(N_-,N_+)>m\}.
\]
Both counts have means at least $np_{\min}\delta$, so
Lemma~\ref{cmp:design} gives
$\sup_{p\in\mathcal P}\bP_p(A_n^c)\leq2e^{-np_{\min}\delta/8}$.
Writing $j$ for the number of design points below $x$, we have
$i=i(x)\in\{j,j+1\}$ on $A_n$ for all sufficiently large $n$.
In particular,
\[
 j-N_-+1\leq i-m\leq i+m\leq j+N_+,
 \qquad x-\delta\leq X_{(i-m)}\leq X_{(i+m)}\leq x+\delta .
\]
Thus, for every $f\in\mathcal F_0$, the vector with coordinates
$\theta_j=f(X_{(j)})$ belongs to $\Theta_{i,m}$ and $\theta_i=f(x)$
on $A_n$. Conditional on $\bf{X}$, the reordered errors are i.i.d.\
with law $Q$, and $\hat f_\lambda(x)=\hat\theta_{\lambda,i}(\bf{Y}_{[\cdot]})$.

Since $\lambda^2=o(n)$, we have $\lambda^2=o(m)$. Put
$Z_n=2\lambda\{\hat f_\lambda(x)-f(x)\}/\sigma_0^2$. Conditioning
on $\bf{X}$ and using the uniformity in Proposition~\ref{prop:sequence-interior}
over all admissible $i$ and $\bf{\theta}$ give
\begin{align*}
 \left|\bP_{p,f,Q}(Z_n\leq y)-F_2(y)\right|
 &\leq \E_p \left[\mathbb I\{A_n\}
 \left|\bP_{f,Q}(Z_n\leq y\mid \bf{X})-F_2(y)\right|\right]+\bP_p(A_n^c)\\
 &\leq o(1)+2e^{-np_{\min}\delta/8}
\end{align*}
uniformly in $p,f,Q$ and $y$. This proves Proposition~\ref{prop:interior}.

For Corollary~\ref{cor:interior-ci}, $h=\lceil\lambda^2\rceil\leq m$
on $A_n$ for all sufficiently large $n$. On this event the
differences in \eqref{eq:var-estimator-local} involve only errors.
In fact, conditional on $\bf{X}\in A_n$, the centered responses
in the window have the law of $2h+1$ i.i.d.\ errors multiplied by
$\sigma_0$. Thus
\[
 \hat\sigma^2(x)=\frac1{4h}\sum_{j=i-h+1}^{i+h}
             (Y_{[j]}-Y_{[j-1]})^2,\qquad
 \E_{f,Q}(\hat\sigma^2(x)\mid \bf{X})=\sigma_0^2 .
\]
In particular, $\E_{f,Q}(|I_n(x)|\mid \bf{X})=q_\gamma\sigma_0^2/\lambda$
on $A_n$. Applying Lemma~\ref{plug:scale-lower} to this constant
mean vector with $K=2h+1$ gives, for every $\eta>0$,
\begin{align*}
 &\bP_{p,f,Q} \left(\left|\hat\sigma^2(x)-\sigma_0^2\right|>\eta\right)\\
 &\quad\leq\bP_p(A_n^c)+\eta^{-1}
  \E_p \left[\mathbb I\{A_n\}\E_{f,Q}
  \bigl(\big|\hat\sigma^2(x)-\sigma_0^2\big|\mid \bf{X}\bigr)\right]
 \leq 2e^{-np_{\min}\delta/8}+o(1)
\end{align*}
uniformly over $p,f,Q$, since $h\to\infty$ on $A_n$.
Along any sequence of admissible design densities, functions
and error laws, Slutsky's theorem and the continuity and symmetry
of $F_2$ now give
\[
 \lim_{n\to\infty}\bP_{p,f,Q}\{f(x)\in I_n(x)\}
 =\lim_{n\to\infty}\bP_{p,f,Q} \left\{|Z_n|\leq
 q_\gamma\hat\sigma^2(x)/\sigma_0^2\right\}
 =2F_2(q_\gamma)-1=1-\gamma .
\]
The same argument conditional on a fixed design applies to
Proposition~\ref{prop:sequence-interior}. In that model,
$\lceil\lambda^2\rceil\leq m$ eventually, so the interval formed
at rank $i$ using the $2\lceil\lambda^2\rceil+1$ observations
centered at $i$ has expected length $q_\gamma\sigma_0^2/\lambda$
for all sufficiently large $n$ and coverage converging to
$1-\gamma$ uniformly in $i,\bf{\theta}$ and $Q$ as in the proposition.
\end{proof}

\Needspace{10\baselineskip}
\subsection{Proof of Theorem~\ref{thm:logistic}}\label{app:rank}

We use the two recursions in the proof of
Proposition~\ref{prop:sequence-interior}. The longer recursion
has limiting density $p_y$ as in Appendix~\ref{app:interior},
the density of $U_y$ in Section~\ref{sec:logistic}. We first
derive the limit along any sequence $j=j_K$ for which
$a_{K,j}\to a\in[0,\infty]$ as $K\to\infty$.

\begin{proof}
Write $d=\lambda/\sigma_0$.
Fix $y$ and any sequence $Q_K\in\mathcal Q$. By reversal we may
take $q=j-1\leq K-j$. Use the recursions in
Appendix~\ref{app:interior} with $\bf{Y}=\sigma_0\bf{\varepsilon}$ and
$w=\sigma_0 y/(2d)$. Since $(K-j)/d^2\to\infty$,
\[
 R_K:=M_++(Y_j-w)/\lambda\xrightarrow{d}U_y
 \qquad(K\to\infty).
\]
This random variable is independent of the observations to the
left of $j$. Set
\[
 Z_k=R_K+d^{-1}\sum_{r=1}^k\varepsilon_{j-r}-ky/(2d^2),
 \qquad J=\inf\{1\leq k\leq q: Z_k\notin(-1,1]\}.
\]
With $\inf\varnothing=\infty$, the derivative criterion and the
backward recursion at $z=-R_K$ give, on $\{|R_K|<1\}$,
\[
 \hat\theta_{\lambda,j}(\bf{Y})\leq w
 \quad\Longleftrightarrow\quad M_-\leq-R_K
 \quad\Longleftrightarrow\quad Z_{J\wedge q}\leq0 .
\]
Indeed, on $\{J>q\}$ the recursion ends at $M_0=0$, which
gives the last inequality also when $q=0$.

Extend the reversed errors by independent copies beyond $q$.
By independence and the functional central limit theorem in
Appendix~\ref{app:logistic}, for each $T>0$,
\[
 (Z_{\lfloor d^2t\rfloor})_{0\leq t\leq T}
 \xrightarrow{d}(\mathcal Z_y(t))_{0\leq t\leq T}
 \quad\text{in }D[0,T]\quad (K\to\infty).
\]
For $a<\infty$ take $T>a$. Since $\mathcal Z_y(a)$ has a density,
$\bP\{\tau_y=a\}=\bP\{\mathcal Z_y(a)=0\}=0$. The path crosses the
boundary immediately upon hitting it. Thus the same coupling
as in Appendix~\ref{app:logistic}, together with $q/d^2\to a$
and $\bP(|R_K|\geq1)\to0$, gives
\[
 \lim_{K\to\infty}\bP_{Q_K}\{\hat\theta_{\lambda,j}(\bf{Y})\leq w\}
 =\bP\{\mathcal Z_y(a\wedge\tau_y)\leq0\}.
\]
For $a=\infty$ the same conclusion follows by first taking
$K\to\infty$ on $[0,T]$ and then letting $T\to\infty$, since
$\bP(\tau_y>T)\to0$. Proposition~\ref{prop:sequence-interior}
with $m=q$ then gives $H_\infty=F_2$. Integrating $p_y$ over
$(-1,0)$ yields $H_0$, and reflection gives $H_a(-y)=1-H_a(y)$.

To compare the distributions, write $\bP_v^0$ for the law of
standard Brownian motion $B$ started at $v$ and let
$\tau=\inf\{t:|B(t)|=1\}$. For $0<a<\infty$, the joint measure of
$\mathcal Z_y(0)$ and $\mathcal Z_y(a)$ restricted to $\{\tau_y>a\}$ is
\[
 \frac{y}{2\sinh y}\exp\{-y(u+v)/2-y^2a/8\}
  du \bP_u^0\{B(a)\in dv,\ \tau>a\},\qquad y>0.
\]
Indeed, the likelihood ratio for drift $-y/2$ at time $t$ is
$\exp\{-y(B(t)-u)/2-y^2t/8\}$. Multiplying by $p_y(u)$ gives
the displayed measure. It is symmetric in $u,v$ by reversing the
order of the positions on a uniform grid and passing to the limit,
since the driftless Gaussian transition densities are symmetric. Thus paths changing sign without exiting
make zero net contribution to $H_a(y)-H_0(y)$.

For exits, stop the likelihood ratio at $a\wedge\tau$ and pair paths from $v>0$ to $-1$ with their reflections
from $-v$ to $1$. At $\tau\leq a$ the respective likelihood
ratios, multiplied by the starting densities, are
\[
 \frac{y}{2\sinh y}\exp\{\pm y(1-v)/2-y^2\tau/8\}.
\]
Subtracting and integrating gives
\[
 H_a(y)-H_0(y)=\frac{y}{\sinh y}\int_0^1
 \sinh \left(\frac{y(1-v)}2\right)
 \E_v^0 \left[e^{-y^2\tau/8}\mathbb I\{\tau\leq a,B(\tau)=-1\}\right]dv .
\]
The identity extends to $a=\infty$ by bounded convergence.
For $0<v<1$, Brownian motion has positive probability of exiting
at $-1$ in any open time interval in $(0,\infty)$, since Brownian paths have full support in the space of
continuous paths starting at $v$ on every finite time interval. This
proves strict increase. Dominated convergence gives continuity for $y>0$.
At zero, $H_a(0)=1/2$ and the integral vanishes as $y\downarrow0$.
Reflection gives continuity on the negative half-line.
The bounds $H_0(y)\leq H_a(y)\leq H_\infty(y)$ for $y>0$ give the
limits at infinity. Monotonicity in $y$ follows by pointwise
convergence along a sequence of ranks with the given limit $a$.
Such ranks exist for every $a$, since $K/d^2\to\infty$.

To obtain the tail asymptotics, fix $0<a<\infty$. The two
stopped values $\mathcal Z_y(a\wedge\tau_y)$ and
$\mathcal Z_y(\tau_y)$ agree on $\{\tau_y\leq a\}$. On
$\{\tau_y>a\}$, we have $U_y+W(a)-ay/2>-1$ and $U_y<1$.
Hence, for $y>0$, the Gaussian tail bound gives
\[
 0\leq H_\infty(y)-H_a(y)
 \leq \bP\{\tau_y>a\}
 \leq \bP\{W(a)>ay/2-2\}
 =o(e^{-2y})\qquad(y\to\infty).
\]
Since $H_\infty=F_2$, the formula in Appendix~\ref{app:interior}
yields
\[
 1-H_\infty(y)=\frac{2y-1+e^{-2y}}{4\sinh^2 y}
 \sim 2y e^{-2y}\qquad(y\to\infty).
\]
It follows that $1-H_a(y)\sim 2ye^{-2y}$ for each fixed
$a\in(0,\infty]$. No $s>0$ gives this asymptotic behavior for
$1-H_0(y/s)\sim e^{-y/s}$. If $a,b\in(0,\infty]$ and
$H_a(y)=H_b(y/s)$ for all $y$, the exponential rates give
$2=2/s$, so $s=1$. Strict ordering then gives $a=b$.

It remains to show uniformity in the rank. If $a_k\to a$ in
$[0,\infty]$, then, for each fixed $y$,
\[
 \mathcal Z_y(a_k\wedge\tau_y)\xrightarrow{\text{a.s.}}
 \mathcal Z_y(a\wedge\tau_y)\qquad(k\to\infty),
\]
by continuity and almost sure finiteness of $\tau_y$. The limit
has no atom at zero. Thus $H_{a_k}(y)\to H_a(y)$, uniformly in
$y$ by continuity of the limiting distribution function.
For any sequence $Q_K,j_K$, extract a subsequence along which
$a_{K,j_K}\to a\in[0,\infty]$. Writing $D_K$ for the distribution
function of the corresponding normalized coordinate, we have
along this subsequence
\[
 \|D_K-H_{a_{K,j_K}}\|_\infty
 \leq \|D_K-H_a\|_\infty+\|H_a-H_{a_{K,j_K}}\|_\infty\to0 .
\]
The first term tends to zero by the sequential limit just proved
and continuity of $H_a$. Applying the argument to any subsequence
on which the error in \eqref{eq:uniform-rank} stays bounded away
from zero gives a contradiction. Finally, for $y>0$, the marginal
two-sided tails equal $2\{1-H_{a_{K,j}}(y)\}+o(1)$ uniformly
in $Q,j$, by taking the left limit at $-y$. Their limiting upper
bound is attained at $j=1$.
\end{proof}

\Needspace{10\baselineskip}
\subsection{Relation to the limit for a fixed penalty ratio}\label{app:interior-comparison}

Consider the fixed design $j/n$ and a piecewise constant
regression function with finitely many jumps, as in
\citet{ghoshal2026limit}. Let $h_-$ and $h_+$ be the distances from
$x$ to the left and right ends of the constant segment containing $x$,
and let $h=\min(h_-,h_+)>0$. For $i=\lceil nx\rceil$ and
$m=\lfloor nh/2\rfloor$, we have $[ (i-m)/n,(i+m)/n ]\subset
(x-h_-,x+h_+)$ for all sufficiently large $n$.
Proposition~\ref{prop:sequence-interior} therefore applies when
$\lambda\to\infty$ and $\lambda/\sqrt n\to0$ as $n\to\infty$.
We compare this joint limit with the iterated limit obtained by
fixing $\lambda/\sqrt n=c>0$ as $n\to\infty$ and then letting
$c\downarrow0$.

For fixed $c>0$, let $L_c=L_c(x)$ have the limiting distribution of the
$\sqrt n$-scaled estimation error in \citet[Theorem~1.1]{ghoshal2026limit}
with error variance $\sigma_0^2$.
With $H_\infty$ as in
Section~\ref{sec:logistic}, there is an absolute constant $C$
such that, for all $c>0$,
\[
 \sup_{y\in\R}
 \left|\bP\{2cL_c/\sigma_0^2\leq y\}-H_\infty(y)\right|
 \leq C\exp\{-\pi^2\sigma_0^2 h/(8c^2)\}.
\]
The factor $2c/\sigma_0^2$ converts the normalization $\sqrt n$
to $2\lambda/\sigma_0^2$. The bound therefore identifies the
iterated limit with the law in Proposition~\ref{prop:sequence-interior}.

The same Brownian functional also gives the intermediate laws.
If the segment reaches the left sample boundary, so that $h_-=x$, then
\[
 \sup_{y\in\R}\left|
 \bP\{2cL_c(x)/\sigma_0^2\leq y\}
 -H_{\sigma_0^2 x/c^2}(y)\right|
 \leq C\exp\{-\pi^2\sigma_0^2 h_+/(8c^2)\}.
\]
For example, take a constant signal and, for each $c>0$, first
let $n\to\infty$ at a fixed $x_c\in(0,1)$. If
$\sigma_0^2x_c/c^2\to a$ and $\sigma_0^2(1-x_c)/c^2\to\infty$
as $c\downarrow0$, continuity in $a$ yields
\[
 \lim_{c\downarrow0}\sup_{y\in\R}
 \left|\bP\{2cL_c(x_c)/\sigma_0^2\leq y\}-H_a(y)\right|=0 .
\]
Here the nearer boundary for finite $a$ is a sample boundary.
A jump at that distance changes the terminal condition below.
These iterated limits identify the candidate laws but do not by
themselves give \eqref{eq:uniform-rank}. To pass from fixed
ratios to varying ranks and penalties by localization, one
would also need to control the effect of truncating the sample
\citep[cf.][Lemma~3.10]{ghoshal2026limit} and establish stability
of the local distribution as both ratios vary. The proof in
Appendix~\ref{app:rank} obtains the joint limit directly.

For fixed $c>0$, the law of $2cL_c/\sigma_0^2$ differs from $H_\infty$. Indeed, the Brownian
bridge decomposition of \citet[Appendix~B, proof
of Proposition~1.2(i)]{ghoshal2026limit} implies that $L_c$ contains an independent Gaussian component with
variance
$\sigma_0^2/(h_-+h_+)$. Consequently,
\[
 \left|\E e^{\mathrm i t 2c L_c/\sigma_0^2}\right|
 \leq\exp\left\{-\frac{2c^2t^2}{\sigma_0^2(h_-+h_+)}\right\},
 \qquad
 \E e^{\mathrm i t(G_1+G_2)/2}
 =\left\{\frac{\pi t}{2\sinh(\pi t/2)}\right\}^2 .
\]
For large $|t|$, the second characteristic function exceeds
the upper bound on the first.

\begin{proof}[Proof of the comparison bounds]
We use the supremum of infima in
\citet[equations~(9), (10) and (12)]{ghoshal2026limit}.
Rescale all four lengths there by writing each original length
as $c^2/\sigma_0^2$ times its new value. With
$T_\pm=\sigma_0^2h_\pm/c^2$, the two processes
\[
 W_\pm(t)=\pm\frac{\sigma_0}{c}
 \left\{W\left(x\pm\frac{c^2t}{\sigma_0^2}\right)-W(x)\right\},
 \qquad 0\leq t\leq T_\pm ,
\]
are independent standard Brownian motions by independence and
scaling of Brownian increments.
For each side $j\in\{-,+\}$, define $\delta_j$ to be $1$ or $-1$
according as the adjacent level is higher or lower than the level
on the constant segment. Set $\delta_j=0$ if the segment reaches
the sample boundary on that side. In the notation of
\citet[equation~(8)]{ghoshal2026limit},
$(\delta_-,\delta_+)=(-\varsigma_\ell,\varsigma_r)$.
For outer and inner lengths $a$ and $u$ on side $j$, respectively,
define
\[
 H_j(a,u)=W_j(u)-yu/2+1-2\mathbb I\{u=a\}
                     +(1+\delta_j)\mathbb I\{u=a=T_j\}.
\]
The two constant terms $1$ in $H_-$ and $H_+$, together with
the indicator terms, sum to twice the penalty coefficient in
\citet[equation~(9)]{ghoshal2026limit}. Substituting the rescaled
lengths in their slope formula therefore gives
\[
 \frac{2cL_c}{\sigma_0^2}-y
 =\sup_{\substack{0\leq a_j\leq T_j,\ j\in\{-,+\}\\ a_-+a_+>0}}
 \ \inf_{\substack{0\leq u_j\leq a_j,\ j\in\{-,+\}\\ u_-+u_+>0}}
 \frac{2\{H_-(a_-,u_-)+H_+(a_+,u_+)\}}{u_-+u_+}
\]
when $L_c$ is realized by this Brownian functional.

If one outer length is zero, its contribution is $-1$, and
negative excursions of the other Brownian motion with drift
arbitrarily close to zero preclude a positive infimum. For fixed
$a_-,a_+>0$, the sum $H_-+H_+$ tends to $2$ as $u_-+u_+\downarrow0$.
Away from the origin the denominator is bounded above and bounded
away from zero. Hence the infimum of the ratio is positive if and
only if $\inf(H_-+H_+)>0$, where the latter infimum may include
the origin. Minimizing separately in $u_-,u_+$ and then maximizing
over $a_-,a_+$ gives
\[
 \bP\{2cL_c/\sigma_0^2>y\}=\bP(R_-+R_+>0),\qquad
 R_j=\sup_{0<a\leq T_j}\inf_{0\leq u\leq a}H_j(a,u).
\]
Suppressing the subscript $j$, write $W_y(t)=W_j(t)-yt/2$.
For $a>0$, the infimum over $0\leq u<a$ equals
$1+\inf_{0\leq u\leq a}W_y(u)$ by continuity. Including the
value at $u=a$ yields
\[
 R=\sup_{0<a\leq T}
 \min\left\{1+\inf_{0\leq u\leq a}W_y(u),\
 W_y(a)-1+(1+\delta)\mathbb I\{a=T\}\right\}.
\]
In particular, $R\leq1$ by evaluating the inner infimum at zero,
and $R\geq-1$ by letting $a\downarrow0$.

For $-1<z<1$, let $\tau_z$ be the first exit of $W_y$ from $(z-1,z+1)$.
Upon reaching the upper boundary the process crosses it immediately,
whereas upon reaching the lower boundary the running infimum term
remains at or below $z$ thereafter.
As $\bP(\tau_z=T)=0$, almost surely
\[
 \{R>z\}
 =\{\tau_z<T,\ W_y(\tau_z)=z+1\}
 \cup\{\tau_z>T,\ W_y(T)+\delta>z\}.
\]
For a random variable $U_y$ of density $p_y$ in Appendix~\ref{app:interior},
$\bP(U_y>z)=\bP\{W_y(\tau_z)=z+1\}$. Thus
\[
 \sup_{z\in\R}|\bP(R>z)-\bP(U_y>z)|
 \leq\sup_{-1<z<1}\bP(\tau_z>T),
\]
where the bound at $z=-1$ follows by right continuity.
For independent $V,V',Z$ we have
\begin{align*}
 |\bP(V+Z\leq0)-\bP(V'+Z\leq0)|
 &\leq \int_{\R}|\bP(V\leq-z)-\bP(V'\leq-z)| d\bP_Z(z)\\
 &\leq\sup_z|\bP(V>z)-\bP(V'>z)|.
\end{align*}
Replacing $R_-$ and $R_+$ successively by independent copies
of $U_y$ and using Appendix~\ref{app:interior} gives
\[
 \big|\bP(R_-+R_+\leq0)-H_\infty(y)\big|
 \leq\sum_{j\in\{-,+\}}\sup_{-1<z<1}\bP(\tau_z>T_j).
\]

If $h_-=x$ and $\delta_-=0$, replace only $R_+$ by an
independent $U_y$. Conditional on $U_y=u$, the preceding
exit identity for $R_-$ at $z=-u$ gives
\[
 \bP\{R_-\leq-u\}=
 \bP\{\mathcal Z_y(T_-\wedge\tau_y)\leq0\mid U_y=u\}.
\]
Indeed, when the process has not exited by $T_-$, the condition
is $u+W_-(T_-)-yT_-/2\leq0$. Integrating in $u$ therefore gives
\[
 \big|\bP(R_-+R_+\leq0)-H_{T_-}(y)\big|
 \leq\sup_{-1<z<1}\bP(\tau_z>T_+).
\]

To bound the survival probabilities, put $\beta=\pi^2/8$ and
$\psi(u)=\cos(\pi u/2)$. For standard
Brownian motion $B$ started at $v\in(-1,1)$ with exit time $\tau$
from $(-1,1)$, It\^o's formula applied to $e^{\beta t}\psi(B_t)$
up to $\tau\wedge t$ gives
\[
 \E_v[\psi(B_t)\mathbb I\{\tau>t\}]=e^{-\beta t}\psi(v).
\]
By the reflection principle at the nearer boundary,
\[
 \bP_v(\tau>1)\leq 2\Phi(1-|v|)-1
 \leq\sqrt{2/\pi} (1-|v|)
 \leq\sin\{\pi(1-|v|)/2\}=\psi(v),
\]
where the last inequality follows from concavity of the sine on
$[0,\pi/2]$.
The Markov property at $T-1$ gives, for $T\geq1$,
\[
 \bP_v(\tau>T)
 \leq \E_v[\mathbb I\{\tau>T-1\}\psi(B_{T-1})]
 =e^{-\beta(T-1)}\psi(v).
\]
Taking $v=-z$ and $b=-y/2$ and changing the drift gives
\[
 \bP(\tau_z>T)=
 \E_v[\mathbb I\{\tau>T\}\exp\{b(B_T-v)-b^2T/2\}]
 \leq e^{2/T-\beta(T-1)},
\]
since $b(B_T-v)-b^2T/2\leq(B_T-v)^2/(2T)\leq2/T$ on the event of survival. Bounding each probability by one for $T<1$
and summing over the sides replaced
proves both bounds with $C=2e^{2+\beta}$.
\end{proof}

\subsection{Proof of Theorem~\ref{thm:ci}(a) for known variance}\label{app:general-coverage}

On $\{K\geq1\}$, the maximal conditional one-sided noncoverage probabilities satisfy
\begin{equation}\label{eq:general-one-sided}
 \begin{aligned}
 \sup_{f\in\mathcal F}\bP_f\{f_\pm(x)<\inf\hat C_n^\pm(x)\mid \bf{X}\}
 &=\bP_Q\{T_\lambda(\sigma_0\bf{\varepsilon})>w_{\sigma_0}\mid \bf{X}\},\\
 \sup_{f\in\mathcal F}\bP_f\{f_\pm(x)>\sup\hat C_n^\pm(x)\mid \bf{X}\}
 &=\bP_Q\{T_\lambda(\sigma_0\bf{\varepsilon})<-w_{\sigma_0}\mid \bf{X}\}.
 \end{aligned}
\end{equation}
For $0<t\leq r$, the choice $f(x\pm t)=f_\pm(x)+Lt^\alpha$
gives equality in the first inclusion in
\eqref{cmp:calibration-true-inclusion}, and
$f(x\pm t)=f_\pm(x)-Lt^\alpha$ gives equality in the second.

By Lemma~\ref{cmp:design},
$\bP(K<np_{\min}r/2)\leq e^{-np_{\min}r/8}$ uniformly over $\mathcal P$.
As $n\to\infty$ along any sequence of designs with $K\geq np_{\min}r/2$,
we have $\lambda/\sigma_0\to\infty$ and $\lambda^2/(\sigma_0^2 K)\to0$.
Theorem~\ref{thm:logistic} and continuity of the logistic distribution
therefore give, for either sign $\nu\in\{-1,1\}$,
\[
 \bP_Q\{\nu T_\lambda(\sigma_0\bf{\varepsilon})>w_{\sigma_0}\mid \bf{X}\}
 =\frac{\gamma}{2}+o(1)
\]
uniformly in $Q$ and in these designs. Thus, by
\eqref{eq:general-one-sided},
\[
 \sup_{p,f,Q}\bP_{p,f,Q}\{f_\pm(x)\notin\hat C_n^\pm(x)\}
 \leq e^{-np_{\min}r/8}+2\{\gamma/2+o(1)\}=\gamma+o(1),
\]
which proves \eqref{eq:general-coverage}. The bound holds uniformly
over all admissible choices of $x$ and the side of interest.
\qed

\section{Proofs of Theorem~\ref{thm:ci}(b) and Remark~\ref{rem:minimax}}\label{app:length}

We first derive a bound on expected length that applies to all
three choices of scale and penalty in Theorem~\ref{thm:ci}.
A lower bound at the zero function then establishes optimality
of the rate when $\Phi\in\mathcal Q$.

\subsection{Upper bound on expected length}\label{app:upper-length}

The inequality in \eqref{eq:pathwise-width} holds for every
realization of the responses. We may therefore apply it before
taking conditional expectations, even when the penalty depends on
the responses.

In Appendices~\ref{app:length} and~\ref{app:scale}, let $\lambda_n(s)$ denote the right-hand
side of \eqref{eq:implemented-lambda} with $s$ in place of $\sigma_0$.

\begin{proposition}\label{app:finite-length-bounds}
Suppose that parts~\ref{ass:design-holder} and~\ref{ass:target-envelope}
of Assumption~\ref{ass:setup} hold and that the errors are i.i.d.\
with mean zero and variance one, independently of the design.
Let $\varsigma^2=\sigma_0^2$ for known scale and
$\varsigma^2=\sigma_0^2+2L^2r^{2\alpha}$ for estimated scale.
For any deterministic penalty $\lambda>0$ and integer $1\leq m\leq n$,
\begin{equation}\label{eq:Um}
 \sup_{f\in\mathcal F,\ p\in\mathcal P}\E_{p,f}|\hat C_n^\pm(x)|
 \leq\frac{2L}{m\{(n+1)p_{\min}\}^{\alpha}}\sum_{j=1}^m j^{\alpha}
      +\frac{2\lambda}{m}+\frac{\varsigma^2}{\lambda}\log(2/\gamma-1).
\end{equation}
For $\hat\lambda=c\lambda_n(\hat\sigma_K)$ with $c>0$, the bound
in \eqref{eq:Um} holds with $\lambda=c\lambda_n(\varsigma)$
on the right-hand side.
\end{proposition}

\begin{proof}
In this proof, extend the ordered distances by setting $t_j=r$
for $K<j\leq n$, assigning distance $r$ to each observation
outside the chosen neighborhood. On $\{K\geq1\}$, applying
\eqref{eq:pathwise-width} at $m\wedge K$ gives
\begin{align*}
 T_\lambda(\bf{Y}+\bf{b})-T_\lambda(\bf{Y}-\bf{b})
 &\leq \frac{2L}{m\wedge K}\sum_{j=1}^{m\wedge K}t_j^\alpha
      +\frac{2\lambda}{m}\mathbb I\{m<K\}\\
 &\leq \frac{2L}{m}\sum_{j=1}^m t_j^\alpha+\frac{2\lambda}{m},
\end{align*}
since $k^{-1}\sum_{j=1}^k t_j^\alpha$ is nondecreasing in $k$.
Before ordering, the assigned distances are i.i.d.\ with
distribution function $F$ satisfying
\[
 F(u)=\int_0^u p(x\pm t) dt\geq p_{\min}u\quad(0\leq u<r),
 \qquad F(u)=1\quad(u\geq r).
\]
Hence the generalized inverse satisfies $F^{-1}(v)\leq v/p_{\min}$
for $0<v<1$. If $U_{(j)}$ is the $j$th order statistic of $n$
independent uniform variables on $[0,1]$, then
\[
 \E_p t_j^\alpha
 =\E\{F^{-1}(U_{(j)})^\alpha\}
 \leq p_{\min}^{-\alpha}(\E U_{(j)})^\alpha
 =\left\{\frac{j}{(n+1)p_{\min}}\right\}^\alpha ,
\]
where the inequality follows from concavity.

The interval has length zero when $K=0$ or when $K=1$ and the
scale must be estimated. Otherwise, for $\sigma=\sigma_0$ or
$\hat\sigma_K$ and a deterministic penalty, \eqref{eq:logistic-margin}
and \eqref{eq:plugin-signal-energy} give
\[
 2\E_f(w_\sigma\mid \bf{X})
 =\frac{\E_f(\sigma^2\mid \bf{X})}{\lambda}\log(2/\gamma-1)
 \leq\frac{\varsigma^2}{\lambda}\log(2/\gamma-1).
\]
Adding this bound to the expected separation gives \eqref{eq:Um}.

For the plug-in penalty, suppose $K\geq2$ and recall that
$\kappa=\alpha/(2\alpha+1)$. By \eqref{eq:implemented-lambda},
\[
 \hat\lambda=c\lambda_n(\varsigma)
         \left(\frac{\hat\sigma_K^2}{\varsigma^2}\right)^{1-\kappa},
 \qquad
 2w_{\hat\sigma_K}=\frac{\varsigma^2\log(2/\gamma-1)}
                         {c\lambda_n(\varsigma)}
         \left(\frac{\hat\sigma_K^2}{\varsigma^2}\right)^\kappa ,
\]
where both quantities are taken to be zero when $\hat\sigma_K=0$.
Since $\E_f(\hat\sigma_K^2\mid \bf{X})\leq\varsigma^2$, Jensen's
inequality yields
\[
 \E_f \left[\left(\frac{\hat\sigma_K^2}{\varsigma^2}\right)^a
             \middle| \bf{X}\right]
 \leq\left\{\frac{\E_f(\hat\sigma_K^2\mid \bf{X})}{\varsigma^2}\right\}^a
 \leq1,\qquad 0<a\leq1.
\]
Taking $a=1-\kappa$ and $a=\kappa$ gives
\[
 \E_f(|\hat C_n^\pm(x)|\mid \bf{X})
 \leq\frac{2L}{m}\sum_{j=1}^m t_j^\alpha
 +\frac{2c\lambda_n(\varsigma)}m
 +\frac{\varsigma^2\log(2/\gamma-1)}{c\lambda_n(\varsigma)}.
\]
Integration over the design proves the asserted bound. Moreover,
$2\kappa<1$, so taking $a=2\kappa$ and applying
\eqref{eq:pathwise-width} at $m=K$ gives
\[
 \E_f(|\hat C_n^\pm(x)|^2\mid \bf{X})
 \leq 8L^2r^{2\alpha}
 +2\left\{\frac{\varsigma^2\log(2/\gamma-1)}
                  {c\lambda_n(\varsigma)}\right\}^2.
\]
In particular, the plug-in interval has a length of finite variance
under each error law in Section~\ref{sec:simulation}.
\end{proof}

\noindent\textit{Choice of the multiplier.}
To derive \eqref{eq:default-c}, fix $u,c>0$ and take
$m\sim u\{\lambda_n(\varsigma)/\varsigma\}^2$ and
$\lambda=c\lambda_n(\varsigma)$ in the upper bound. By
\eqref{eq:implemented-lambda},
\[
 L\left\{\frac{\lambda_n(\varsigma)^2}
                  {\varsigma^2np_{\min}}\right\}^\alpha
 =\frac{\varsigma^2}{\lambda_n(\varsigma)}
 =L^{1/(2\alpha+1)}
  \left(\frac{\varsigma^2}{np_{\min}}\right)^{\alpha/(2\alpha+1)}.
\]
Since $m^{-1-\alpha}\sum_{j=1}^m j^\alpha\to1/(1+\alpha)$ as
$n\to\infty$, dividing the right-hand side of \eqref{eq:Um}
by $\varsigma^2/\lambda_n(\varsigma)$ gives
\[
 \frac{2u^\alpha}{1+\alpha}+\frac{2c}{u}
 +\frac{\log(2/\gamma-1)}{c}+o(1).
\]
The leading term is strictly convex in $(\log u,\log c)$.
Differentiating with respect to these two variables gives
the first-order conditions
\[
 \frac{2\alpha u^\alpha}{1+\alpha}=\frac{2c}{u}
 =\frac{\log(2/\gamma-1)}{c}.
\]
Substitution of $u=2c^2/\log(2/\gamma-1)$ into the first
equality yields
$c^{1+2\alpha}=\{(1+\alpha)/\alpha\}\{\log(2/\gamma-1)/2\}^{1+\alpha}$,
which gives \eqref{eq:default-c}.

\subsection{Lower bound at the zero function}\label{app:lower-length}

We compare the Gaussian regression model at zero with a family
of alternatives indexed by their one-sided limits. The argument
allows for auxiliary randomization whose conditional law given
the data is common to all regression functions.

\begin{proposition}\label{prop:local-lower-bound}
Suppose $\Phi\in\mathcal Q$ and $0<\gamma<1$.
If an interval $C_n$ with measurable endpoints satisfies
\[
 \inf_{Q\in\mathcal Q}\inf_{f\in\mathcal F,\ p\in\mathcal P}
 \bP_{p,f,Q}\{f_\pm(x)\in C_n\}\geq1-\gamma,
\]
then, for every $p\in\mathcal P$,
\begin{equation}\label{eq:local-lower-bound}
 \E_{p,0,\Phi}|C_n|\geq (1-\gamma)^{(4\alpha+1)/(2\alpha+1)}
 L^{1/(2\alpha+1)}
 \left(\frac{\sigma_0^2}{np_{\max}}\right)^{\alpha/(2\alpha+1)} .
\end{equation}
\end{proposition}

\begin{proof}
Fix $p\in\mathcal P$ and take $Q=\Phi$. We may replace $C_n$ by
its closure, since this preserves length and can only increase
coverage. Set
\[
 h=\left\{\frac{(1-\gamma)^2\sigma_0^2}{np_{\max}L^2}\right\}^{1/(2\alpha+1)}.
\]
For $|u|\leq Lh^\alpha$, let $g_u(x\pm t)=u\{1-(t/h)^\alpha\}_+$
on the chosen side of $x$ for $t>0$ and $x\pm t\in[0,1]$, and
let $g_u=0$ elsewhere. The one-sided limit is $u$, and
\[
 |g_u(x\pm t)-u|=|u|\min\{(t/h)^\alpha,1\}\leq Lt^\alpha .
\]
Thus $g_u\in\mathcal F$ and the support of $g_u$ has length at most $h$.

Write $P_g$ for the joint law of the data and any auxiliary
randomization under $g$. The design law and the conditional law
of the randomization cancel in the likelihood ratio. Conditional
on $\bf{X}$, the responses are independent Gaussian random variables,
so
\begin{align*}
 \KL(P_{g_u},P_0)
 &=\frac1{2\sigma_0^2}\E_p\sum_{i=1}^n g_u(X_i)^2
 =\frac n{2\sigma_0^2}\int_0^1 g_u(y)^2p(y) dy\\
 &\leq\frac{np_{\max}hu^2}{2\sigma_0^2}
 \leq\frac{np_{\max}L^2h^{2\alpha+1}}{2\sigma_0^2}
 =\frac{(1-\gamma)^2}{2}.
\end{align*}
By Pinsker's inequality, for every $|u|\leq Lh^\alpha$,
\[
 P_0\{u\in C_n\}\geq P_{g_u}\{u\in C_n\}
 -\sqrt{\KL(P_{g_u},P_0)/2}\geq(1-\gamma)/2 .
\]
The indicator $\mathbb I\{u\in C_n\}$ is jointly measurable.
Tonelli's theorem therefore gives
\[
 \E_{p,0,\Phi}|C_n|=\int_{\R}P_0\{u\in C_n\} du
 \geq \int_{-Lh^\alpha}^{Lh^\alpha} \frac{1-\gamma}{2} du
 =(1-\gamma)Lh^\alpha ,
\]
which is \eqref{eq:local-lower-bound} by the choice of $h$.
\end{proof}

\subsection{Completion of the proofs}

\begin{proof}[Proof of Theorem~\ref{thm:ci}\textup{(b)}]
Take $m=\lceil n^{2\kappa}\rceil$ with $\kappa=\alpha/(2\alpha+1)$.
For fixed $c>0$ and $\sigma\in\{\sigma_0,\varsigma\}$,
\eqref{eq:implemented-lambda} gives
\[
 \frac{c\lambda_n(\sigma)}{n^\kappa}
 =c\sigma^{2(1-\kappa)}L^{-1/(2\alpha+1)}p_{\min}^\kappa
 \in(0,\infty).
\]
Using $\sigma_0$ for the deterministic penalty and $\varsigma$
in the bound for the plug-in penalty, we obtain from
Proposition~\ref{app:finite-length-bounds}, uniformly in $Q$,
\[
 \sup_{f\in\mathcal F, p\in\mathcal P}\E_{p,f,Q}|\hat C_n^\pm(x)|
 \leq C\{(m/n)^\alpha+n^\kappa/m+n^{-\kappa}\}
 =O(n^{-\kappa}),
\]
since $\alpha(2\kappa-1)=-\kappa$. This bound is uniform in the
point and side because $F(u)\geq p_{\min}u$ for $0\leq u<r$
in the proof of Proposition~\ref{app:finite-length-bounds}.
\end{proof}

\begin{proof}[Proof of Remark~\ref{rem:minimax}]
Suppose $\Phi\in\mathcal Q$ and $C_n$ satisfies
\eqref{eq:general-coverage}. For each $\gamma'\in(\gamma,1)$,
the coverage is uniformly at least $1-\gamma'$ for all
sufficiently large $n$. Applying
Proposition~\ref{prop:local-lower-bound} at this level yields
\[
 \liminf_{n\to\infty}\inf_{p\in\mathcal P}
 n^\kappa\E_{p,0,\Phi}|C_n|
 \geq (1-\gamma')^{(4\alpha+1)/(2\alpha+1)}
 L^{1/(2\alpha+1)}
 \left(\frac{\sigma_0^2}{p_{\max}}\right)^\kappa .
\]
Letting $\gamma'\downarrow\gamma$ gives a strictly positive lower
bound at the rate attained in Theorem~\ref{thm:ci}\textup{(b)}.
\end{proof}

\section{Proofs of Theorem~\ref{thm:ci}(a) with estimated variance and Corollary~\ref{cor:unknown-L}}\label{app:scale}

For the interval in \eqref{eq:tvd-ci}, the conditional bias of
$\hat\sigma_K^2$ may remain positive as $n\to\infty$.
We first show that concentration about its conditional expectation
suffices for coverage, even when the same estimate determines
the penalty. For the interval in \eqref{eq:unknown-L-ci}, the
restriction to the $m$ nearest observations also makes the bias
asymptotically negligible.

\subsection{Conditional concentration of the variance estimator}\label{app:plugin-scale}

\begin{lemma}\label{plug:scale-lower}
Suppose that Assumption~\ref{ass:setup} holds. For $K\geq2$,
\begin{equation}\label{eq:plugin-signal-energy}
 s_{\bf{X}}^2:=\E_f(\hat\sigma_K^2\mid \bf{X})
 =\sigma_0^2+d_n(\bf{X}),\qquad
 d_n(\bf{X})=\frac{1}{2(K-1)}\sum_{i=2}^K(\theta_i-\theta_{i-1})^2 .
\end{equation}
In particular, $\sigma_0^2\leq s_{\bf{X}}^2\leq\sigma_0^2+2L^2r^{2\alpha}$.
Moreover,
\begin{equation}\label{plug:eq:scale-ui}
 \lim_{K\to\infty}
 \sup_{\substack{f\in\mathcal F,  Q\in\mathcal Q\\
                  0<t_1\leq\cdots\leq t_K\leq r}}
 \E_{f,Q}\bigl(|\hat\sigma_K^2-s_{\bf{X}}^2|\mid \bf{X}\bigr)=0 .
\end{equation}
\end{lemma}

\begin{proof}
Let $D_i=(Y_i-Y_{i-1})^2/2$ for $2\leq i\leq K$. Independence
of the errors conditional on $\bf{X}$ gives
\[
 \E_f(D_i\mid \bf{X})
 =\tfrac12(\theta_i-\theta_{i-1})^2
 +\tfrac12\sigma_0^2\E_Q(\varepsilon_i-\varepsilon_{i-1})^2
 =\tfrac12(\theta_i-\theta_{i-1})^2+\sigma_0^2 .
\]
Since $|\theta_i-\theta_{i-1}|\leq b_i+b_{i-1}\leq2Lr^\alpha$,
averaging yields \eqref{eq:plugin-signal-energy} and the asserted
bounds on $s_{\bf{X}}^2$. This calculation requires only the first two
moments of the independent errors.

For $M>0$, $D_i\wedge M$ and $D_j\wedge M$ are conditionally
independent whenever $|i-j|>1$. Each of the remaining covariances
is bounded in absolute value by $M^2$. Consequently,
\[
 \Var_{f,Q}\left(\frac1{K-1}\sum_{i=2}^K(D_i\wedge M)
                     \middle| \bf{X}\right)
 \leq\frac{\{K-1+2(K-2)\}M^2}{(K-1)^2}
 \leq\frac{3M^2}{K-1}.
\]
Using $D_i=(D_i\wedge M)+(D_i-M)_+$ and applying the
Cauchy--Schwarz inequality to the centered truncated sum gives
\[
 \E_{f,Q}\bigl(|\hat\sigma_K^2-s_{\bf{X}}^2|\mid \bf{X}\bigr)
 \leq \frac{\sqrt{3}M}{\sqrt{K-1}}
 +\frac2{K-1}\sum_{i=2}^K\E_{f,Q}\{(D_i-M)_+\mid \bf{X}\}.
\]
For a constant $C$ depending only on $L,r,\alpha,\sigma_0$,
$D_i\leq C(1+\varepsilon_i^2+\varepsilon_{i-1}^2)$. Thus for $M\geq3C$,
\[
 \E_{f,Q}\{(D_i-M)_+\mid \bf{X}\}
 \leq 2C \E_Q\{(\varepsilon_1^2-M/(3C))_+\}.
\]
The supremum of the last expression over $\mathcal Q$ tends to
zero as $M\to\infty$ by Assumption~\ref{ass:setup}\ref{ass:noise-moments}.
Taking the supremum in \eqref{plug:eq:scale-ui} and letting
$K\to\infty$ followed by $M\to\infty$ proves the result.
\end{proof}

\subsection{Proof of Theorem~\ref{thm:ci}(a) with estimated variance}\label{app:estimated-coverage}

Fix a sequence of designs with $K\geq np_{\min}r/2$ and allow
$f\in\mathcal F$ and $Q\in\mathcal Q$ to vary with $n$.
Until we integrate over the design, all stochastic limits are
under the conditional laws given $\bf{X}$ as $n\to\infty$.
By Lemma~\ref{plug:scale-lower}, for $0<\delta<1$,
\[
 \bP_{f,Q}\left(\left|\frac{\hat\sigma_K^2}{s_{\bf{X}}^2}-1\right|>\delta
                   \middle| \bf{X}\right)
 \leq\frac{\E_{f,Q}(|\hat\sigma_K^2-s_{\bf{X}}^2|\mid \bf{X})}{\delta\sigma_0^2}
 =o(1).
\]
In this proof, $\lambda$ denotes the penalty used in the interval,
whether deterministic or estimated. We first
establish
\begin{equation}\label{pf:ui-reduction}
 U_n:=\frac{2\lambda}{\sigma_0^2}T_{\lambda}(\sigma_0\bf{\varepsilon})
 \ \xrightarrow{d}\ G ,
\end{equation}
where $G$ is standard logistic and $U_n=0$ on $\{\lambda=0\}$.
For a deterministic penalty, this follows from
Theorem~\ref{thm:logistic}, since $\lambda\to\infty$ and
$\lambda^2/K\leq2\lambda^2/(np_{\min}r)\to0$.

For $\lambda=\hat\lambda$, rescale time using the penalty
$c\lambda_n(s_{\bf{X}})$, which is deterministic conditional on $\bf{X}$.
Recalling that $\kappa=\alpha/(2\alpha+1)$ and setting
$d=c\lambda_n(s_{\bf{X}})/\sigma_0$ and
$R_{n,\bf{X}}=\hat\lambda/(\sigma_0 d)$, we have
\[
 d\asymp n^\kappa,\qquad K/d^2\to\infty,\qquad
 R_{n,\bf{X}}=\left(\frac{\hat\sigma_K^2}{s_{\bf{X}}^2}\right)^{1-\kappa}
 \xrightarrow{p}1
\]
by \eqref{eq:implemented-lambda} and the bounds on $s_{\bf{X}}^2$.
Fix $y\in\R$. On $\{R_{n,\bf{X}}>0\}$, the partial sums in
Lemma~\ref{plug:g-exit} at threshold $y\sigma_0^2/(2\hat\lambda)$
satisfy, for $0\leq t\leq K/d^2$,
\[
 S_n(t):=\frac{1}{\hat\lambda}\sum_{i\leq d^2t}
 \left(\sigma_0\varepsilon_i-\frac{y\sigma_0^2}{2\hat\lambda}\right)
 =\frac{1}{dR_{n,\bf{X}}}\sum_{i\leq d^2t}\varepsilon_i
       -\frac{y\lfloor d^2t\rfloor}{2d^2R_{n,\bf{X}}^2}.
\]
Set $S_n=0$ on $\{R_{n,\bf{X}}=0\}$, whose conditional probability is $o(1)$.
For each fixed $t_0>0$, the functional central limit theorem
used in Appendix~\ref{app:logistic} and Slutsky's theorem yield
\[
 \left(d^{-1}\sum_{i\leq d^2 \cdot}\varepsilon_i,R_{n,\bf{X}}\right)
 \xrightarrow{d}(W,1),\qquad
 S_n\xrightarrow{d}W_y,\qquad W_y(t)=W(t)-yt/2
\]
with the $J_1$ topology on $D[0,t_0]$. In particular, no
independence between $R_{n,\bf{X}}$ and the partial sums is required.

Let $\tau=\inf\{t\geq0:|W_y(t)|=1\}$. For all sufficiently large
$n$, $\lfloor d^2t_0\rfloor<K$. On $\{R_{n,\bf{X}}>0\}$, an exit of $S_n$
from $(-1,1]$ by $t_0$ therefore determines whether $U_n>y$,
according as the exit is through the upper or the lower boundary.
The argument of \eqref{pf:logistic-sandwich} gives
\[
 \limsup_{n\to\infty}
 \left|\bP_{f,Q}(U_n>y\mid \bf{X})-\bP\{W_y(\tau)=1\}\right|
 \leq\bP(\tau>t_0).
\]
Letting $t_0\to\infty$ proves \eqref{pf:ui-reduction}, since
$\tau<\infty$ almost surely and $\bP\{W_y(\tau)=1\}=1/(1+e^y)$.

For either penalty, on $\{\hat\sigma_K^2\geq(1-\delta)s_{\bf{X}}^2\}$
we have $\lambda>0$ and
\[
 \frac{2\lambda}{\sigma_0^2}w_{\hat\sigma_K}
 =\frac{\hat\sigma_K^2}{\sigma_0^2}\log(2/\gamma-1)
 \geq(1-\delta)\log(2/\gamma-1).
\]
Thus \eqref{cmp:calibration-true-inclusion} and
\eqref{pf:ui-reduction} imply
\begin{align*}
 \bP_{f,Q}\{f_\pm(x)\notin\hat C_n^\pm(x)\mid \bf{X}\}
 &\leq \bP_{f,Q}\{\hat\sigma_K^2<(1-\delta)s_{\bf{X}}^2\mid \bf{X}\}\\
 &\quad+\bP_{f,Q}\{|U_n|>(1-\delta)\log(2/\gamma-1)\mid \bf{X}\}\\
 &=\frac{2}{1+(2/\gamma-1)^{1-\delta}}+o(1).
\end{align*}
The remainder is uniform over the stated designs, functions and
error laws since the sequences were arbitrary. Integrating over
$\bf{X}$ and using Lemma~\ref{cmp:design} gives
\[
 \sup_{p,f,Q}\bP_{p,f,Q}\{f_\pm(x)\notin\hat C_n^\pm(x)\}
 \leq e^{-np_{\min}r/8}
 +\frac{2}{1+(2/\gamma-1)^{1-\delta}}+o(1).
\]
Taking the limit superior as $n\to\infty$ and then letting
$\delta\downarrow0$ yields \eqref{eq:general-coverage}.
All bounds hold along arbitrary sequences of admissible points
and sides, since $K\geq np_{\min}r/2$ and
$|\theta_i-\theta_{i-1}|\leq2Lr^\alpha$ suffice for the conditional
argument.
\qed

\subsection{Proof of Remark~\ref{rem:contrast}}\label{app:both-sides}

By Theorem~\ref{thm:ci}\textup{(a)} and the union bound,
\[
 \bP\{f_+(x)\notin[\ell_+,u_+]\ \text{or}\
      f_-(x)\notin[\ell_-,u_-]\}
 \leq\gamma/2+\gamma/2+o(1)
\]
uniformly over the intersection of the model classes. On the
complementary event,
\[
 \ell_+-u_-\leq f_+(x)-f_-(x)\leq u_+-\ell_-,
 \qquad
 \max\{\ell_-,\ell_+\}\leq f_-(x)=f_+(x)\leq\min\{u_-,u_+\},
\]
where the second pair of inequalities applies when the limits coincide.\qed

\Needspace{10\baselineskip}
\subsection{Proof of Corollary~\ref{cor:unknown-L}}\label{app:unknown-L}

Fix $L>0$ and suppose first that $\ell_n\to\infty$. All bounds
below are uniform over $p\in\mathcal P$, $f\in\mathcal F(L)$
and $Q\in\mathcal Q$. With $m$ and $\lambda$ as in
Section~\ref{sec:unknown-L}, take $h_n=2m/(np_{\min})$. Since
$2\kappa-1=-1/(2\alpha+1)$,
\[
 h_n\asymp n^{-1/(2\alpha+1)},\qquad
 \lambda h_n^\alpha=O(\ell_n^{-1}),\qquad
 \lambda^2/m\leq\ell_n^{-2}.
\]
For all sufficiently large $n$, $h_n\leq r$ and $m\geq2$.
The number of observations on the chosen side within distance
$h_n$ is binomial with mean at least $np_{\min}h_n=2m$. Thus for
$A_n=\{K\geq m,\ t_m\leq h_n\}$, Lemma~\ref{cmp:design} yields
$\bP_p(A_n^c)\leq e^{-m/4}$.

On $A_n$, write $\bf{\varepsilon}^{(m)}$ for the first $m$ errors in
distance order. Since $\max_{i\leq m}|\theta_i-f_\pm(x)|\leq Lh_n^\alpha$,
Lemma~\ref{lem:first-coordinate} gives
\[
 \frac{2\lambda}{\sigma_0^2}
 \left|T_\lambda(\bf{Y}^{(m)})-f_\pm(x)
       -T_\lambda(\sigma_0\bf{\varepsilon}^{(m)})\right|
 \leq\frac{2\lambda Lh_n^\alpha}{\sigma_0^2}=o(1).
\]
Conditional on $\bf{X}$ in $A_n$, $\bf{\varepsilon}^{(m)}$ has law
$Q^{\otimes m}$. Since $\lambda\to\infty$ by $\ell_n=o(n^\kappa)$
and $\lambda^2/m\to0$ by $\ell_n\to\infty$, Theorem~\ref{thm:logistic}
applies to the noise term. Thus, along every sequence
$p_n,f_n,Q_n$ in the stated classes,
\[
 \frac{2\lambda}{\sigma_0^2}
 \{T_\lambda(\bf{Y}^{(m)})-f_{n,\pm}(x)\}\xrightarrow{d} G
 \quad\text{under }\bP_{p_n,f_n,Q_n}\text{ as }n\to\infty,
\]
where $G$ is standard logistic and the statistic is set to zero
on $\{K<m\}$. The exceptional event $A_n^c$ has probability at
most $e^{-m/4}$ and therefore does not affect this limit.

Set $\hat\sigma_m^2=0$ when $K<m$. On $\{K\geq m\}$,
\eqref{eq:plugin-signal-energy} applied to the first $m$ observations
gives
\[
 0\leq\E_f(\hat\sigma_m^2\mid \bf{X})-\sigma_0^2
 =\frac1{2(m-1)}\sum_{i=2}^m(\theta_i-\theta_{i-1})^2
 \leq 2L^2t_m^{2\alpha}.
\]
By \eqref{plug:eq:scale-ui}, the conditional mean absolute
deviation from $\E_f(\hat\sigma_m^2\mid \bf{X})$ is uniformly $o(1)$.
Splitting the bias according to $A_n$ and $A_n^c$, we obtain
\begin{align*}
 \E_{p,f,Q}|\hat\sigma_m^2-\sigma_0^2|
 &\leq o(1)+\E_p|\E_f(\hat\sigma_m^2\mid \bf{X})-\sigma_0^2|\\
 &\leq o(1)+2L^2h_n^{2\alpha}
     +(\sigma_0^2+2L^2r^{2\alpha})e^{-m/4}=o(1).
\end{align*}
Since $(2\lambda/\sigma_0^2)w_{\hat\sigma_m}
=(\hat\sigma_m^2/\sigma_0^2)\log(2/\gamma-1)$, Slutsky's theorem
and continuity of the logistic law imply
\[
 \lim_{n\to\infty}\bP_{p_n,f_n,Q_n}\{f_{n,\pm}(x)\in J_n\}
 =\bP\{|G|\leq\log(2/\gamma-1)\}=1-\gamma .
\]
The sequence was arbitrary, which proves uniform convergence.
The assertion on expected length follows from
\[
 \left|\lambda\E_{p,f,Q}|J_n|-\sigma_0^2\log(2/\gamma-1)\right|
 \leq \log(2/\gamma-1)\E_{p,f,Q}|\hat\sigma_m^2-\sigma_0^2|.
\]

For the converse, fix $M>0$ and $\gamma'\in(\gamma,1)$.
For $f\in\mathcal F(L)$ and $g\in\mathcal F(M)$, the triangle
inequality gives
\[
 |(f+g)(x\pm t)-(f+g)_\pm(x)|\leq (L+M)t^\alpha,\qquad 0<t\leq r.
\]
By \eqref{eq:general-coverage} on the fixed class $\mathcal F(L+M)$,
there exists $n_0$ independent of $f,g,p,Q$ such that for
$n\geq n_0$ the translated interval
\[
 C_{n,f}=C_n\bigl((X_i,Y_i+f(X_i))_{i=1}^n\bigr)-f_\pm(x)
\]
satisfies
\[
 \bP_{p,g,Q}\{g_\pm(x)\in C_{n,f}\}
 =\bP_{p,f+g,Q}\{(f+g)_\pm(x)\in C_n\}\geq1-\gamma'.
\]
In particular, $C_{n,f}$ meets the coverage requirement of
Proposition~\ref{prop:local-lower-bound} on $\mathcal F(M)$ at
level $1-\gamma'$. Since translating an interval preserves its
length, for all $n\geq n_0$,
\[
 n^\kappa \E_{p,f,\Phi}|C_n|
 =n^\kappa \E_{p,0,\Phi}|C_{n,f}|.
\]
Since $n_0$ is independent of $p$ and $f$,
Proposition~\ref{prop:local-lower-bound} gives, for each fixed $M>0$,
\[
 \liminf_{n\to\infty}\inf_{\substack{p\in\mathcal P\\ f\in\mathcal F(L)}}
 n^\kappa\E_{p,f,\Phi}|C_n|
 \geq (1-\gamma')^{(4\alpha+1)/(2\alpha+1)}
 M^{1/(2\alpha+1)}
 \left(\frac{\sigma_0^2}{p_{\max}}\right)^\kappa .
\]
Letting $M\to\infty$ proves \eqref{eq:unknown-L-lower}.\qed

\section{Proof of Theorem~\ref{thm:criterion}}\label{app:uniform-rates}

Throughout this appendix, set $\sigma_0=1$ and
$U=2\lambda T_\lambda(\bf{\varepsilon})$.
The proof of necessity uses the fact that failure of uniform
integrability gives rise to a weak limit with variance strictly
less than one.

\begin{proof}
Suppose first that the squared errors are uniformly integrable.
By oddness of $T_\lambda$, $\nu U=2\lambda T_\lambda(\nu\bf{\varepsilon})$.
The laws of $\nu\varepsilon_1$ satisfy the same moment conditions
as those of $\varepsilon_1$. Hence Theorem~\ref{thm:logistic} and
$1-H_0(\log(2/\gamma-1))=\gamma/2$ imply \eqref{eq:directional-unif}.

Conversely, if uniform integrability fails, there are $a>0$ and
$Q_j\in\mathcal Q$ such that
$\E_{Q_j}[\varepsilon_1^2\mathbb I\{|\varepsilon_1|>j\}]\geq a$.
Since $\E_{Q_j}\varepsilon_1^2=1$, the laws are tight and the
first absolute moments are uniformly integrable. Along a
subsequence, $Q_j$ converges weakly as $j\to\infty$ to a
probability measure $Q_*$ with $\E_{Q_*}\varepsilon_1=0$. For fixed $R>0$,
\begin{align*}
 \E_{Q_*}(\varepsilon_1^2\wedge R)
 &=\lim_{j\to\infty}\E_{Q_j}(\varepsilon_1^2\wedge R)\\
 &\leq\limsup_{j\to\infty}\{1-a+R\bP_{Q_j}(|\varepsilon_1|>j)\}
 \leq 1-a .
\end{align*}
By monotone convergence, $v=\Var_{Q_*}(\varepsilon_1)\leq1-a$.

Fix $K$ and $\lambda$, and denote the supremum in
\eqref{eq:directional-unif} by $\delta_{K,\lambda}$. The map
$\bf{\varepsilon}\mapsto U$ is continuous by \eqref{eq:first-coordinate}.
Since $Q_j^{\otimes K}$ converges weakly to $Q_*^{\otimes K}$ as
$j\to\infty$ along the same subsequence, the Portmanteau theorem gives
\begin{align*}
 \frac{\gamma}{2}-\delta_{K,\lambda}
 &\leq\limsup_{j\to\infty}\bP_{Q_j}\{\nu U>\log(2/\gamma-1)\}\\
 &\leq\limsup_{j\to\infty}\bP_{Q_j}\{\nu U\geq\log(2/\gamma-1)\}
 \leq\bP_{Q_*}\{\nu U\geq\log(2/\gamma-1)\}.
\end{align*}
The last probability is zero if $v=0$. If $v>0$,
Lemma~\ref{lem:first-coordinate} gives
\[
 \frac{\nu U}{v}
 =2\frac{\lambda}{\sqrt v} 
 T_{\lambda/\sqrt v} \left(\frac{\nu\bf{\varepsilon}}{\sqrt v}\right).
\]
Under $Q_*$ the standardized errors on the right have mean zero
and variance one. Applying Theorem~\ref{thm:logistic} to this
single law as $\lambda\to\infty$ and $K/\lambda^2\to\infty$ gives
\[
 \liminf_{K\to\infty}\delta_{K,\lambda}
 \geq\frac{\gamma}{2}
   -\left[1-H_0 \left(\frac{\log(2/\gamma-1)}{v}\right)\right]>0 ,
\]
where strict positivity follows from $v<1$ and $0<\gamma<1$.
Thus \eqref{eq:directional-unif} fails in either case.
\end{proof}

\subsection*{A bound on the approximation error}
The condition in Theorem~\ref{thm:criterion} also arises in
resampling inference for means
\citep[equation~(12)]{romano2012uniform}. The following bound
quantifies its role here. As in the normal approximation for sums
of independent variables \citep[Theorem~1]{osipov1966refinement},
the bound involves the truncated third absolute moment and the
second moment on the complementary event.

\begin{theorem}\label{thm:logistic-rate}
There are absolute constants $C,c>0$ such that, for every
$Q\in\mathcal Q$, $\lambda\geq1$ and $K\geq1$,
\begin{equation}\label{eq:rate-bound}
 \sup_{y\in\R}\left|\bP_Q\{2\lambda T_\lambda(\bf{\varepsilon})\leq y\}-\frac{1}{1+e^{-y}}\right|
 \leq C\left\{\E_Q \left[\varepsilon_1^2
       \min\{|\varepsilon_1|/\lambda,1\}\right]+e^{-cK/\lambda^2}\right\}.
\end{equation}
\end{theorem}

For any $R>0$, the expectation on the right of \eqref{eq:rate-bound}
is bounded by
\[
 \frac{R}{\lambda}
   +\E_Q[\varepsilon_1^2\mathbb I\{|\varepsilon_1|>R\}].
\]
Taking the supremum over $Q$, letting $\lambda\to\infty$ and
$K/\lambda^2\to\infty$ jointly, and then letting $R\to\infty$
recovers \eqref{eq:logistic-limit} under uniform integrability.

\begin{proof}[Proof of Theorem~\ref{thm:logistic-rate}]
Fix $Q$ and suppress the subscript $Q$ in probabilities and
expectations. For $\lambda\geq1$, define
\[
 \eta=\E[\varepsilon_1^2\min\{|\varepsilon_1|/\lambda,1\}].
\]
Restricting the expectation to $|\varepsilon_1|\geq1/2$ gives
\[
 \lambda\eta\geq\tfrac12\E[\varepsilon_1^2\mathbb I\{|\varepsilon_1|\geq1/2\}]
 \geq 3/8 .
\]
It suffices to treat $\eta$ smaller than an absolute constant,
as the left-hand side of \eqref{eq:rate-bound} is at most one.
Below $C,c>0$ are absolute constants that may vary from line to line.

\textit{Step 1. Truncation and the exit time.}
Put $A=\varepsilon_1\mathbb I\{|\varepsilon_1|\leq\lambda/64\}$,
$\mu=\E A$ and $\xi=A-\mu$. Since $\E\varepsilon_1=0$,
\[
 \E[\varepsilon_1^2\mathbb I\{|\varepsilon_1|>\lambda/64\}]\leq64\eta,
 \qquad |\mu|\leq \frac{64}{\lambda}
 \E[\varepsilon_1^2\mathbb I\{|\varepsilon_1|>\lambda/64\}].
\]
Moreover, $\E|A|^3\leq\lambda\eta$ and
$\E|\xi|^3\leq4(\E|A|^3+|\mu|^3)\leq8\E|A|^3$. Using
$1-\E\xi^2=\E(\varepsilon_1^2-A^2)+\mu^2$ and Markov's
inequality on $\{A\ne\varepsilon_1\}$, we obtain
\[
 \lambda^2\bP(A\ne\varepsilon_1)+\lambda|\mu|+
 |1-\E \xi^2|+\lambda^{-1}\E|\xi|^3\leq C\eta,\qquad |\xi|\leq \lambda/32 .
\]
For independent copies $\xi_i$ of $\xi$, let $\tau$ be the first exit
of $S_j=S_0+\sum_{i=1}^j(\xi_i-h)$ from $(-\lambda,\lambda]$. Uniformly over
$S_0\in(-\lambda,\lambda]$ and $h\in\R$,
\begin{equation}\label{eq:rate-stop}
 \E\tau\leq C\lambda^2,\qquad
 \bP(\tau\geq K)\leq C\exp(-cK/\lambda^2).
\end{equation}
To prove these bounds, let $N=\tau\wedge j$, so that
$|S_N|\leq \lambda+\lambda/32+|h|$. For $|h|\leq1/(8\lambda)$,
summing the conditional second moment increments yields
\[
 \tfrac12\E N
 \leq \sum_{i=1}^j \E[\mathbb I\{\tau\geq i\}
       \{\E \xi^2+h^2-2hS_{i-1}\}]
 =\E S_N^2-S_0^2\leq C\lambda^2,
\]
since $\E \xi^2\geq3/4$ and $|S_{i-1}|\leq\lambda$ before exit.
For $|h|>1/(8\lambda)$, Wald's identity gives
$|h|\E N=|\E(S_N-S_0)|\leq3\lambda+|h|$.
Letting $j\to\infty$ proves $\sup_{S_0,h}\E\tau\leq C\lambda^2$.
For $\ell=\lceil2C\lambda^2\rceil$, Markov's inequality and the Markov property give
\[
 \bP(\tau>k\ell)
 \leq \bigl\{\sup_{S_0,h}\bP(\tau>\ell)\bigr\}^k
 \leq 2^{-k},\qquad k\geq1,
\]
which proves \eqref{eq:rate-stop}.

To compare the original and truncated walks, set $S_0=0$ and
couple $\xi_i$ and $\varepsilon_i$ by the preceding truncation.
Write $\bf{\xi}=(\xi_1,\ldots,\xi_K)$. Since
$\xi_i-h=\varepsilon_i-(h+\mu)$ on $\{|\varepsilon_i|\leq\lambda/64\}$,
Lemma~\ref{plug:g-exit} gives
\[
 \{T_\lambda(\bf{\varepsilon})>h+\mu\}\mathbin{\triangle}
 \{T_\lambda(\bf{\xi})>h\}
 \subseteq\bigcup_{i=1}^K\{\tau\geq i,\ |\varepsilon_i|>\lambda/64\}.
\]
Independence of $\{\tau\geq i\}$ and $\varepsilon_i$ now gives
\begin{align*}
 &\big|\bP\{T_\lambda(\bf{\varepsilon})>h+\mu\}
       -\bP\{T_\lambda(\bf{\xi})>h\}\big|\\
 &\qquad\leq\sum_{i=1}^K\bP(\tau\geq i)\bP(|\varepsilon_i|>\lambda/64)
 =\E(\tau\wedge K)\bP(A\ne\varepsilon_1)\leq C\eta .
\end{align*}
Since $\sup_y|H_0(y+2\lambda\mu)-H_0(y)|\leq\lambda|\mu|/2\leq C\eta$,
it suffices to prove \eqref{eq:rate-bound} for $2\lambda T_\lambda(\bf{\xi})$
with $\eta$ defined in terms of the original error distribution.

\textit{Step 2. Approximation of the upper exit probability.}
Fix $0<y\leq\lambda$ and take $h=y/(2\lambda)$.
For $Z=\xi-h$ we have, by Step~1 and $\lambda\eta\geq3/8$,
\[
 V=\E Z^2=\E\xi^2+h^2\in[1/2,2],\quad
 |V-1|\leq C(\eta+y^2/\lambda^2),\quad
 \E|Z|^3\leq 4(\E|\xi|^3+h^3)\leq C\lambda\eta .
\]
Write $\bP_x$ for the law of the walk started at $x$. With $a=2h/V$, put
\[
 p(x)=\bP_x(S_\tau>\lambda),\qquad
 u(x)=\frac{e^{a(x+\lambda)}-1}{e^{2a\lambda}-1}.
\]
Since $u$ solves $-hu'+Vu''/2=0$ with $u(-\lambda)=0$ and
$u(\lambda)=1$, the absorption probability bound of
\citet{nagaev1971absorption} gives
\begin{equation}\label{eq:rate-nagaev}
 \sup_{-\lambda<x\leq \lambda}|p(x)-u(x)|
 \leq C\frac{\E|Z|^3}{\lambda V}\left(1+\frac{\lambda h}{V}\right)
 \leq C\eta(1+y).
\end{equation}
For the half-open interval, apply the result to
$(-\lambda,\lambda+\epsilon)$ and let $\epsilon\downarrow0$ at
fixed $\lambda,h,x$. On $\{\tau<\infty\}$ the exit side is eventually
unchanged, so the exit indicators converge almost surely. The exit
probabilities therefore converge by bounded convergence, and the
corresponding solutions of the boundary value problem tend to $u$.

To remove the factor $1+y$ from the error at $x=0$, we apply
\eqref{eq:rate-nagaev} after the walk first exceeds $\lambda/2$.
For $S_0=0$, let $\sigma$ be the first exit time from
$(-\lambda,\lambda/2]$. Since $\sigma\leq\tau$ and
$S_\sigma\geq-\lambda-\lambda/32-h$, Wald's identity and
\eqref{eq:rate-stop} yield
\[
 h\E\sigma=-\E S_\sigma\leq2\lambda,\qquad
 \E\sigma\leq\min\{C\lambda^2,2\lambda/h\}
 \leq C\lambda^2/(1+y).
\]
On $D=\{S_\sigma>\lambda/2\}$, the centered sum
$S_\sigma+h\sigma$ exceeds $\lambda/2$. Hence Wald's second identity gives
\[
 \bP(D)\leq 4\lambda^{-2}\E(S_\sigma+h\sigma)^2
 =4\lambda^{-2}\E \xi^2 \E\sigma\leq C/(1+y).
\]
On $D$ we have $\lambda/2<S_\sigma<3\lambda/4$, whereas on $D^c$
the walk exits through the lower boundary at $\sigma$. By the
strong Markov property and \eqref{eq:rate-nagaev},
\begin{align*}
 |p(0)-\E[\mathbb I_D u(S_\sigma)]|
 &=\left|\E[\mathbb I_D\{p(S_\sigma)-u(S_\sigma)\}]\right|\\
 &\leq C\eta(1+y)\bP(D)\leq C\eta .
\end{align*}

\textit{Step 3. Control of the overshoot and the remainder.}
To control the contribution from an exit through the lower
boundary, let $\tau_-=\inf\{j\geq1:-S_j\geq \lambda\}$. Since
$\tau_-=\sigma$ on $D^c$ and the reflected walk has positive
drift, the overshoot bound of
\citet[Theorem~2(I), equation~(7)]{mogulskii1973absolute}
with exponent one yields
\[
 \E(-\lambda-S_\sigma)_+\leq\E(-S_{\tau_-}-\lambda)
 \leq 3\E|Z|^3/V\leq C\eta \lambda .
\]
For $x\leq-\lambda$, we have
$0<u'(x)\leq a/(e^{2a\lambda}-1)\leq1/(2\lambda)$.
Since $u(-\lambda)=0$, the contribution on $D^c$ satisfies
\[
 \E[\mathbb I_{D^c}|u(S_\sigma)|]
 \leq (2\lambda)^{-1}\E(-\lambda-S_\sigma)_+ .
\]
Combining this inequality with Step~2, we obtain
\[
 |p(0)-\E u(S_\sigma)|
 \leq C\eta+\frac{C}{\lambda}\E(-\lambda-S_\sigma)_+\leq C\eta .
\]

For $x\leq3\lambda/4$,
\[
 \lambda^3|u'''(x)|
 \leq\frac{(a\lambda)^3e^{-a\lambda/4}}{1-e^{-2a\lambda}}\leq C.
\]
If $-\lambda<x\leq\lambda/2$, then $x+Z<3\lambda/4$.
Taylor's formula and the differential equation give
\[
 \E u(x+Z)-u(x)
 =-hu'(x)+\tfrac12 Vu''(x)+O(\lambda^{-3}\E|Z|^3)
 =O(\lambda^{-3}\E|Z|^3).
\]
Apply this estimate conditionally on the increments through time
$j-1$ on $\{\sigma\geq j\}$. For any integer $N\geq1$,
\begin{align*}
 |\E u(S_{\sigma\wedge N})-u(0)|
 &\leq\sum_{j=1}^N
   \left|\E[\mathbb I\{\sigma\geq j\}\{u(S_j)-u(S_{j-1})\}]\right|\\
 &\leq C\lambda^{-3}\E|Z|^3\sum_{j=1}^N\bP(\sigma\geq j)
 \leq C\lambda^{-3}\E|Z|^3 \E\sigma\leq C\eta .
\end{align*}
The stopped walk takes values in $[-2\lambda,3\lambda/4]$, so
bounded convergence gives the same bound for $\sigma$ as
$N\to\infty$. Finally, $a\lambda=y/V$ and hence
\[
 u(0)=\frac{1}{1+e^{y/V}}=1-H_0(y/V).
\]
Since $H_0'(t)\leq e^{-t}$ for $t\geq0$ and $1/2\leq V\leq2$,
\begin{align*}
 |H_0(y/V)-H_0(y)|
 &\leq e^{-y/2}y|V^{-1}-1|\\
 &\leq C e^{-y/2}(y\eta+y^3/\lambda^2)\leq C\eta .
\end{align*}
Thus $|p(0)-\{1-H_0(y)\}|\leq C\eta$ uniformly for $0<y\leq\lambda$.

By Lemma~\ref{plug:g-exit} and \eqref{eq:rate-stop},
\[
 \left|\bP\{2\lambda T_\lambda(\bf{\xi})>y\}-p(0)\right|
 \leq\bP(\tau\geq K)\leq C e^{-cK/\lambda^2}.
\]
The bound at $y=0$ follows by right continuity. For $y>\lambda$,
monotonicity bounds both tails by
$1-H_0(\lambda)+C\eta+C e^{-cK/\lambda^2}$, where
$1-H_0(\lambda)\leq e^{-\lambda}\leq C\eta$. For the lower tail, use
oddness of $T_\lambda$ and apply the same argument to $-\xi$.
In fact, for $y>0$,
\[
 \bP\{2\lambda T_\lambda(\bf{\xi})\leq-y\}
 =\lim_{t\uparrow y}\bP\{2\lambda T_\lambda(-\bf{\xi})>t\},
\]
so the bound also holds in the presence of atoms. Step~1 now
gives \eqref{eq:rate-bound} for the original errors.
\end{proof}

\section{Proofs of Theorems~\ref{thm:length-universal} and~\ref{thm:local}}\label{app:local}

Throughout this appendix let $\lambda=c\lambda_{n,0}$ with $c>0$ fixed.
We measure the number of observations in units of
$m=(\lambda/\sigma_0)^2$ and interval length in units of
$a_n=\sigma_0^2/\lambda$, including when the penalty is estimated.
Thus $ma_n=\lambda$, $m\to\infty$ and $m/n\to0$ as $n\to\infty$.

\subsection{Proof of Theorem~\ref{thm:length-universal}}\label{sec:length-proof}

We first express the TVD estimates as functionals of the partial
sums. For $h\in C[0,\infty)$ with $h(0)=0$, define
\begin{equation}\label{eq:path-functional}
 \mathcal T(h)=\inf_{t>0}M_h(t),\qquad
 M_h(t)=\max\left\{\sup_{0<s<t}\frac{h(s)-1}{s},\frac{h(t)+1}{t}\right\}.
\end{equation}
Given $\bf{v}\in\R^K$ with $K\geq1$, let $h_{\bf{v}}$ interpolate linearly
between the values $\lambda^{-1}\sum_{i=1}^k v_i$ at $k/m$,
$0\leq k\leq K$, and put $h_{\bf{v}}(t)=t h_{\bf{v}}(K/m)/(K/m)$ for $t>K/m$.
Then
\begin{equation}\label{eq:interpolation}
 T_\lambda(\bf{v})/a_n=\mathcal T(h_{\bf{v}}).
\end{equation}
To verify this identity, observe that at the positive knots,
\[
 \frac{h_{\bf{v}}(j/m)\pm1}{j/m}
 =\frac{1}{a_n}\left(\bar v_j\pm\frac{\lambda}{j}\right),
 \qquad 1\leq j\leq K .
\]
For $j/m\leq t\leq(j+1)/m$, $1\leq j<K$, linearity between
knots implies that each quotient $(h_{\bf{v}}(t)\pm1)/t$ is of the form
$a+b/t$ and is therefore monotone. In particular,
\[
 M_{h_{\bf{v}}}(t)=\max\left\{
   \max_{1\leq i\leq j}\frac{h_{\bf{v}}(i/m)-1}{i/m},\
   \frac{h_{\bf{v}}(t)+1}{t}\right\},
\]
since $(h_{\bf{v}}(t)-1)/t$ is smaller than the last term. The minimum
on this interval is attained at one of the knots. On $(0,1/m]$,
$M_{h_{\bf{v}}}(t)=v_1/a_n+1/t$, and for $t\geq K/m$,
$(h_{\bf{v}}(t)\pm1)/t=\bar v_K/a_n\pm1/t$. Consequently,
\[
 \inf_{t\geq K/m}M_{h_{\bf{v}}}(t)
 =\frac{1}{a_n}\max\left\{
 \max_{1\leq j<K}\left(\bar v_j-\frac{\lambda}{j}\right),\bar v_K\right\}.
\]
Together with the values at $j/m$ for $j<K$, this gives
\eqref{eq:interpolation} by \eqref{eq:first-coordinate}.

To prove continuity for uniform convergence on compact intervals,
we first bound the effect of truncation. For $t>A>0$,
\[
 M_h(A)\leq\sup_{0<s\leq A}\frac{h(s)-1}{s}+\frac{2}{A}
 \leq M_h(t)+\frac{2}{A},
 \qquad
 0\leq\inf_{0<u\leq A}M_h(u)-\mathcal T(h)\leq\frac{2}{A}.
\]
Fix $A$ and choose $0<d<A$ such that $|h(t)|\leq1/4$ on
$[0,d]$. If $\|k-h\|_{\infty,[0,A]}\leq1/4$, then for $0<t\leq d$,
\[
 \frac{k(t)+1}{t}\geq\frac{1}{2t},\qquad
 \frac{k(t)-1}{t}\leq-\frac{1}{2t}.
\]
On $[d,A]$ both quotients are bounded in absolute value by
$B=(2+\|h\|_{\infty,[0,A]})/d$. Choose $0<\delta<d$ with
$1/(2\delta)>B$. Then $M_k(A)\leq B$, so $t<\delta$
cannot decrease the outer infimum. For $\delta\leq t\leq A$,
the upper quotient is at least $-B$, so values $s<\delta$
can also be omitted from the inner supremum. Thus
\[
 |\mathcal T(k)-\mathcal T(h)|
 \leq\delta^{-1}\|k-h\|_{\infty,[0,A]}+2/A .
\]
Letting $k$ converge to $h$ on compact intervals and then
$A\to\infty$ proves continuity. Approximating $h$ by piecewise
linear interpolants as in \eqref{eq:interpolation}, with
$m\to\infty$ and $K/m\to\infty$, and applying
Lemma~\ref{lem:first-coordinate} gives $\mathcal T(-h)=-\mathcal T(h)$.

For any sequence $Q_n\in\mathcal Q$ and deterministic $K$
with $K/m\to\infty$, the Lindeberg condition holds on every
fixed interval $[0,T]$. Indeed, for $\epsilon>0$,
\[
 \frac1m\sum_{i=1}^{\lceil mT\rceil}
 \E_{Q_n} \left[\varepsilon_i^2
  \mathbb I\{|\varepsilon_i|>\epsilon\sqrt m\}\right]
 \leq (T+1/m)\sup_{Q\in\mathcal Q}
 \E_Q[\varepsilon_1^2\mathbb I\{|\varepsilon_1|>\epsilon\sqrt m\}]
 \longrightarrow0\qquad(n\to\infty).
\]
The functional central limit theorem therefore gives
$h_{\sigma_0\bf{\varepsilon}}\xrightarrow{d}W$ in $C[0,\infty)$
with the topology of uniform convergence on compact intervals,
where $W$ is standard Brownian motion. By \eqref{eq:interpolation},
\[
 \frac{2\lambda}{\sigma_0^2}T_\lambda(\sigma_0\bf{\varepsilon})
 =2\mathcal T(h_{\sigma_0\bf{\varepsilon}})
 \ \xrightarrow{d}\ 2\mathcal T(W).
\]
Hence $2\mathcal T(W)$ has the standard logistic law by
Theorem~\ref{thm:logistic}.

\begin{proof}
\textit{Step 1. A uniform bound on the separation of the estimates.}
Let $h_n=m/(np_{\min})$ and let $N(t)$ count the observations
on the chosen side within distance $t$ of $x$.
By \eqref{eq:implemented-lambda},
\[
 \frac{Lh_n^\alpha}{a_n}
 =\frac{L\lambda^{2\alpha+1}}{\sigma_0^{2\alpha+2}(np_{\min})^\alpha}
 =c^{2\alpha+1}.
\]
Denote by $\mathcal D_n$ the event that
\[
 K\geq np_{\min}r/2,\qquad
 N(2jh_n)\geq jm\quad\text{for all integers }1\leq j\leq r/(2h_n).
\]
Since $\E_p N(2jh_n)\geq 2jm$, Lemma~\ref{cmp:design} yields
\[
 \sup_{p\in\mathcal P}\bP_p(\mathcal D_n^c)
 \leq e^{-np_{\min}r/8}+\frac{e^{-m/4}}{1-e^{-m/4}}=o(a_n).
\]
On $\mathcal D_n$ we have $t_{\lceil m\rceil}\leq2h_n$ for large $n$,
so \eqref{eq:pathwise-width} with index $\lceil m\rceil$ gives
\[
 0\leq S_n:=\frac{T_\lambda(\bf{Y}+\bf{b})-T_\lambda(\bf{Y}-\bf{b})}{a_n}
 \leq \frac{2}{a_n}\left\{L(2h_n)^\alpha+\frac{\lambda}{\lceil m\rceil}\right\}
 \leq 2(2^\alpha c^{2\alpha+1}+1).
\]
For $K\geq1$, taking the index $K$ instead gives
$S_n\leq2Lr^\alpha/a_n$. Setting $S_n=0$ for $K=0$, we obtain
\[
 \E_{p,f,Q}[S_n\mathbb I_{\mathcal D_n^c}]
 \leq (2Lr^\alpha/a_n)\bP_p(\mathcal D_n^c)=o(1)
\]
uniformly over $p,f,Q$.

\textit{Step 2. Conditional expectations for a fixed penalty.}
Adjoin $\Phi$ to $\mathcal Q$ if necessary. This preserves
uniform integrability of the squared errors. Fix arbitrary
sequences of designs in $\mathcal D_n$, functions $f_n\in\mathcal F$
and laws $Q_n\in\mathcal Q$. For $\nu=\pm1$, write $H_{n,\nu}$
for the interpolant of $\bf{\theta}-f_{n,\pm}(x)\bf{1}+\nu \bf{b}$,
where $\nu$ specifies the shift and the side of $x$ is fixed.
The slope of $H_{n,\nu}$ on $((i-1)/m,i/m)$ equals
$(\theta_i-f_{n,\pm}(x)+\nu b_i)/a_n$. For fixed $T>0$ and
all sufficiently large $n$, the definition of $\mathcal D_n$ gives
\[
 \max_{i\leq\lceil mT\rceil}
 \frac{|\theta_i-f_{n,\pm}(x)+\nu b_i|}{a_n}
 \leq\frac{2L(2\lceil T\rceil h_n)^\alpha}{a_n}
 =2c^{2\alpha+1}(2\lceil T\rceil)^\alpha .
\]
Since $H_{n,\nu}(0)=0$, the Arzel\`a--Ascoli theorem and a
diagonal argument yield a subsequence $(n_j)$ and continuous
functions $H_{-1},H_1$ such that, for every $T>0$,
\[
 \lim_{j\to\infty}\max_{\nu=\pm1}\sup_{0\leq t\leq T}
 |H_{n_j,\nu}(t)-H_\nu(t)|=0 .
\]

By linearity of interpolation,
\[
 h_{\bf{Y}-f_{n,\pm}(x)\bf{1}+\nu \bf{b}}
 =h_{\sigma_0\bf{\varepsilon}}+H_{n,\nu},\qquad \nu=\pm1.
\]
Conditional on the design, the same noise path occurs in both
coordinates. Since $K/m\to\infty$, the two paths converge jointly
in distribution to $(W+H_{-1},W+H_1)$ along this subsequence
under both $Q_n$ and $\Phi$. By translation equivariance,
\eqref{eq:interpolation} and continuity of $\mathcal T$,
\[
 S_n\ \xrightarrow{d}\
 \mathcal T(W+H_1)-\mathcal T(W+H_{-1}).
\]
The bound in Step~1 implies convergence of the conditional
expectations under both laws to the expectation of the same
limit. Since the original sequences were arbitrary, we obtain
\[
 \sup_{\substack{\bf{X}\in\mathcal D_n,  f\in\mathcal F\\ Q\in\mathcal Q}}
 \left|\E_{f,Q}(S_n\mid \bf{X})-\E_{f,\Phi}(S_n\mid \bf{X})\right|
 \longrightarrow0\qquad(n\to\infty).
\]
Indeed, if this supremum were bounded away from zero along
a subsequence, choosing designs, functions and laws within
$1/n$ of the supremum would contradict the preceding convergence
on a further subsequence.

For either choice of scale and deterministic $\lambda$,
\eqref{eq:plugin-signal-energy}
gives, on $\{K\geq2\}$,
\[
 \frac{2}{a_n}\E_{f,Q}(w_\sigma\mid \bf{X})
 =\log(2/\gamma-1)
 \begin{cases}
  1,&\sigma=\sigma_0,\\
  s_{\bf{X}}^2/\sigma_0^2,&\sigma=\hat\sigma_K.
 \end{cases}
\]
Both expressions are independent of $Q$. Since
$\mathcal D_n\subset\{K\geq2\}$ for large $n$, the bound on
$\mathcal D_n^c$ in Step~1 now gives \eqref{eq:length-universal}
for a deterministic penalty.

\textit{Step 3. Estimated penalty.}
Let $\kappa=\alpha/(1+2\alpha)$. By \eqref{eq:implemented-lambda},
\[
 R_n:=\frac{\hat\lambda}{\lambda}
 =\left(\frac{\hat\sigma_K^2}{\sigma_0^2}\right)^{1-\kappa}.
\]
For the designs in Step~2, pass to a further subsequence along
which $s_{\bf{X}}^2\to s^2\in[\sigma_0^2,\sigma_0^2+2L^2r^{2\alpha}]$.
Under the conditional law given $\bf{X}$, \eqref{plug:eq:scale-ui} gives
$R_n\xrightarrow{p} R=(s^2/\sigma_0^2)^{1-\kappa}$
for either $Q_n$ or $\Phi$. On $\{R_n>0\}$, homogeneity and
\eqref{eq:interpolation} give
\begin{align*}
  \frac{T_{\hat\lambda}(\bf{v})}{a_n}
  &=R_n\frac{T_\lambda(\bf{v}/R_n)}{a_n}
   =R_n\mathcal T(h_{\bf{v}}/R_n),\\
  \frac{2w_{\hat\sigma_K}}{a_n}
  &=\frac{\hat\sigma_K^2}{\sigma_0^2 R_n}\log(2/\gamma-1)
   =\left(\frac{\hat\sigma_K^2}{\sigma_0^2}\right)^\kappa\log(2/\gamma-1),
\end{align*}
where the critical value is evaluated at $\hat\lambda$. Since
$R>0$, Slutsky's theorem and the joint convergence in Step~2
give, conditionally on the design,
\[
 \frac{|\hat C_n^\pm(x)|}{a_n}\ \xrightarrow{d}\
 R\{\mathcal T((W+H_1)/R)-\mathcal T((W+H_{-1})/R)\}
       +(s^2/\sigma_0^2)^\kappa\log(2/\gamma-1).
\]
For $\bf{X}\in\mathcal D_n$, \eqref{eq:pathwise-width} gives
\[
 \frac{|\hat C_n^\pm(x)|}{a_n}
 \leq 2(2^\alpha c^{2\alpha+1}+R_n)
   +\left(\frac{\hat\sigma_K^2}{\sigma_0^2}\right)^\kappa\log(2/\gamma-1).
\]
This also holds on $\{R_n=0\}$ since the reported interval then
has length zero. As $\kappa/(1-\kappa)\leq1$ and
$R_n^{1/(1-\kappa)}=\hat\sigma_K^2/\sigma_0^2$,
\[
 \E_{f,Q} \left[
 \left(\frac{|\hat C_n^\pm(x)|}{a_n}\right)^{1/(1-\kappa)}
  \middle| \bf{X}\right]
 \leq C\left(1+\frac{s_{\bf{X}}^2}{\sigma_0^2}\right)
 \leq C\left(2+\frac{2L^2r^{2\alpha}}{\sigma_0^2}\right).
\]
Thus the normalized lengths are uniformly integrable, and the
conditional expectations converge to the same limit for the two
error laws. On $\mathcal D_n^c$, the bound at index $K$ and
Jensen's inequality give, for $K\geq2$,
\[
 \E_{f,Q} \left(\frac{|\hat C_n^\pm(x)|}{a_n} \middle| \bf{X}\right)
 \leq \frac{2Lr^\alpha}{a_n}
      +\left(\frac{s_{\bf{X}}^2}{\sigma_0^2}\right)^\kappa\log(2/\gamma-1).
\]
As $|\hat C_n^\pm(x)|=0$ for $K<2$ and
$\sup_p\bP_p(\mathcal D_n^c)=o(a_n)$, integration over
$\mathcal D_n^c$ contributes $o(1)$ uniformly. The subsequence
argument of Step~2 proves \eqref{eq:length-universal}.
\end{proof}

\subsection{Proof of Theorem~\ref{thm:local}}\label{sec:path-limit-proof}

We show that the subsequential limits of the drifts in the proof
of Theorem~\ref{thm:length-universal} are $H_-$ and $H_+$ as
defined in Section~\ref{sec:local-law}. Since $s_n=m/(np_*)$
and $Ls_n^\alpha/a_n=\Delta$, \eqref{eq:known-target-envelope}
gives $|g_n(u)|\leq\Delta u^\alpha$ for $0<u\leq r/s_n$.
By \eqref{eq:local-drift}, $|g(u)|\leq\Delta u^\alpha$ almost
everywhere.

\begin{proof}
Fix $p$ and let $n\to\infty$ along any sequence $Q_n\in\mathcal Q$.
We suppress $p$ and $Q_n$ in expectations involving the responses
and set $d_n(\bf{X})=0$ for $K<2$ in \eqref{eq:plugin-signal-energy}.
We first establish the following
joint convergence in distribution under $\bP_{p,f_n,Q_n}$,
\begin{equation}\label{eq:joint-path}
 \frac{1}{a_n}
 \begin{pmatrix} T_\lambda(\bf{Y}-\bf{b})-f_{n,\pm}(x)\\ T_\lambda(\bf{Y}+\bf{b})-f_{n,\pm}(x)\end{pmatrix}
 \ \xrightarrow{d}\
 \begin{pmatrix}\mathcal T(W+H_-)\\ \mathcal T(W+H_+)\end{pmatrix},
\end{equation}
and the corresponding expansion of expected length
\begin{equation}\label{eq:local-length}
 \frac{\E_{f_n}|\hat C_n^\pm(x)|}{a_n}=
 \begin{cases}
   \mathcal L(g)+o(1),&\text{known scale},\\[2pt]
   \mathcal L(g)+\dfrac{\E_p d_n(\bf{X})}{\sigma_0^2}\log(2/\gamma-1)+o(1),
   &\text{estimated scale}.
 \end{cases}
\end{equation}

\textit{Step 1. Convergence of the drifts.}
Fix $T>0$ and take $n$ sufficiently large that $s_n(T+1)\leq r$.
Write $u_i=t_i/s_n$ and $N_n(t)=\#\{i:u_i\leq t\}$.
By the assumption on the average density, for $0\leq t\leq T+1$,
\[
 \frac{\E_p N_n(t)}m
 =\frac1{p_*s_n}\int_0^{s_nt}p(x\pm v) dv\to t,\qquad
 \Var_p \left(\frac{N_n(t)}m\right)
 \leq \frac{\E_p N_n(t)}{m^2}=O(m^{-1}).
\]
On a partition $0=v_0<\cdots<v_J=T+1$ of mesh at most $\delta$,
monotonicity gives
\[
 \sup_{0\leq t\leq T+1}|N_n(t)/m-t|
 \leq\max_{0\leq j\leq J}|N_n(v_j)/m-v_j|+\delta .
\]
Letting $n\to\infty$ with the partition fixed and then
$\delta\downarrow0$ proves uniform convergence in probability
to the identity function.

For the weighted sums, independence of the original observations
gives, for $0\leq t\leq T$,
\begin{align*}
 \E\left[\frac1m\sum_{u_i\leq t}g_n(u_i)\right]
 &=\int_0^t g_n(u)\frac{p(x\pm s_n u)}{p_*} du
 \xrightarrow[n\to\infty]{}\int_0^t g(u) du,\\
 \Var\left(\frac1m\sum_{u_i\leq t}g_n(u_i)\right)
 &\leq\frac1m\int_0^t g_n(u)^2\frac{p(x\pm s_n u)}{p_*} du
 \leq\frac{p_{\max}\Delta^2 t^{2\alpha+1}}{mp_*(2\alpha+1)}.
\end{align*}
For a step function $h$ on $[0,T]$, the error in the first
limit is bounded by
\begin{align*}
 &\left|\int_0^t g_n(u)\frac{p(x\pm s_nu)}{p_*} du-\int_0^t g(u) du\right|\\
 &\quad\leq\frac{p_{\max}}{p_*}\|g_n-g\|_{L^1[0,T]}
  +\left(1+\frac{p_{\max}}{p_*}\right)\|g-h\|_{L^1[0,T]}\\
 &\qquad\quad+\left|\int_0^t h(u)
           \left\{\frac{p(x\pm s_nu)}{p_*}-1\right\}du\right|.
\end{align*}
The first term tends to zero by \eqref{eq:local-drift}. The last
term tends to zero by the convergence of $\E_pN_n(t)/m$ at the
endpoints of the intervals on which $h$ is constant. Taking
$h$ arbitrarily close to $g$ in $L^1[0,T]$ proves the limit.
To pass from pointwise to uniform convergence in probability,
observe that, for $v_j\leq t\leq v_{j+1}\leq T$,
\[
 \left|\frac1m\sum_{v_j<u_i\leq t}g_n(u_i)-\int_{v_j}^t g(u) du\right|
 \leq \Delta T^\alpha
 \left\{\frac{N_n(v_{j+1})-N_n(v_j)}m+\delta\right\}.
\]
On a fixed partition of $[0,T]$ the maximum of the right-hand
side is at most $2\Delta T^\alpha\delta+o_p(1)$. Letting
$\delta\downarrow0$ proves the assertion. The same argument
applies to the weights $\Delta u_i^\alpha$.

For either $w_i=g_n(u_i)$ or $w_i=\Delta u_i^\alpha$, on
$\{N_n(T+1)\geq mT\}$ we have
\[
 \sup_{0\leq t\leq T}\left|
 \frac1m\sum_{i=1}^{N_n(t)}w_i-\frac1m\sum_{i=1}^{\lfloor mt\rfloor}w_i
 \right|
 \leq\Delta(T+1)^\alpha
 \left\{\sup_{0\leq t\leq T}|N_n(t)/m-t|+\frac1m\right\}.
\]
The interpolation error is at most $\Delta(T+1)^\alpha/m$ for
each sum. At a knot $k/m\leq T$ the interpolant in Step~2 of the
proof of Theorem~\ref{thm:length-universal} satisfies
\[
 H_{n,\nu}(k/m)
 =\frac1\lambda\sum_{i=1}^k\{\theta_i-f_{n,\pm}(x)+\nu b_i\}
 =\frac1m\sum_{i=1}^k\{g_n(u_i)+\nu\Delta u_i^\alpha\}.
\]
Since $\bP_p\{N_n(T+1)\geq mT\}\to1$, we obtain
\[
 \max_{\nu=\pm1}\sup_{0\leq t\leq T}|H_{n,\nu}(t)-H_\nu(t)|
 \xrightarrow{p}0,\qquad H_1=H_+,\quad H_{-1}=H_- .
\]

\textit{Step 2. Joint convergence and expected length.}
Conditional on the design, the errors in distance order have
the law of the first $K$ terms of an i.i.d.\ sequence with law $Q_n$ that is independent of the design. Since $K/m\xrightarrow{p}\infty$, the probability
that $K<\lceil mT\rceil$ tends to zero for every $T>0$. The
functional central limit theorem in Appendix~\ref{sec:length-proof}
and Step~1 therefore give
\[
 (h_{\sigma_0\bf{\varepsilon}}+H_{n,-1},h_{\sigma_0\bf{\varepsilon}}+H_{n,1})
 \xrightarrow{d}(W+H_-,W+H_+)
 \quad\text{in } C[0,\infty)^2 .
\]
Continuity of $\mathcal T$ and \eqref{eq:interpolation} imply
\eqref{eq:joint-path}, with arbitrary values assigned on $\{K=0\}$.
By the bound on $S_n$ in Step~1 of the preceding proof and the
conditional expectation in \eqref{eq:plugin-signal-energy},
\begin{align*}
 \lim_{n\to\infty}\E_{f_n} S_n &=\mathcal L(g)-\log(2/\gamma-1),\\
 \frac{2}{a_n}\E_{f_n}
  \bigl[w_{\hat\sigma_K}\mathbb I\{K\geq2\}\bigr]
 &=\left\{\bP_p(K\geq2)+\frac{\E_p d_n(\bf{X})}{\sigma_0^2}\right\}
       \log(2/\gamma-1).
\end{align*}
When the scale is known, the normalized contribution of twice the
critical value is $\bP_p(K\geq1)\log(2/\gamma-1)$. When the scale is
estimated, omitting the difference between the estimates on the event
$K=1$ changes the normalized expected length by at most
$2Lr^\alpha\bP_p(K=1)/a_n=o(1)$. This proves
\eqref{eq:local-length}.

\Needspace{9\baselineskip}
\textit{Step 3. Estimated variance and penalty.}
Set $\hat\sigma_K^2=0$ for $K<2$ in this argument.
Lemma~\ref{plug:scale-lower} and the binomial bound imply
\[
 \E_{f_n}|\hat\sigma_K^2-\sigma_0^2-d_n(\bf{X})|
 = \E_{f_n} \left[|\hat\sigma_K^2-s_{\bf{X}}^2|
                \mathbb I\{K\geq2\}\right]
      +\sigma_0^2\bP_p(K<2)\xrightarrow[n\to\infty]{}0 .
\]
Since $0\leq d_n(\bf{X})\leq 2L^2r^{2\alpha}$, it follows that
\[
 \hat\sigma_K^2\xrightarrow{p}\sigma_0^2
 \quad\Longleftrightarrow\quad
 d_n(\bf{X})\xrightarrow{p}0
 \quad\Longleftrightarrow\quad
 \lim_{n\to\infty}\E_p d_n(\bf{X})=0 .
\]
Under consistency, \eqref{eq:local-length} gives the desired
limit for the deterministic penalty. For the estimated penalty,
$R_n=\hat\lambda/\lambda\xrightarrow{p}1$, so for either shift
the representation in Step~3 of the preceding proof gives
\[
 \frac{T_{\hat\lambda}(\bf{Y}+\nu \bf{b})-f_{n,\pm}(x)}{a_n}
 =R_n\mathcal T \left(\frac{h_{\sigma_0\bf{\varepsilon}}+H_{n,\nu}}{R_n}\right)
 \xrightarrow{d}\mathcal T(W+H_\nu)
\]
jointly for $\nu=\pm1$, with arbitrary values assigned on
$\{K<2\}\cup\{R_n=0\}$. The normalized contribution of the two
critical values converges in probability to $\log(2/\gamma-1)$.
The moment bound on $\mathcal D_n$ and the $o(1)$ bound on the
expectation over $\mathcal D_n^c$ in that step thus yield
$\E_{f_n}|\hat C_n^\pm(x)|/a_n\to\mathcal L(g)$. The arbitrariness of
$Q_n\in\mathcal Q$ proves \eqref{eq:profile-length}.
\end{proof}

For a deterministic penalty, the two expansions in
\eqref{eq:local-length} agree to first order precisely when
$\E_p d_n(\bf{X})\to0$. If the total variation of $f_n$ on the
chosen side is bounded by $V$ uniformly in $n$, then
\[
 2(K-1)d_n(\bf{X})\leq
 \left(\sum_{i=2}^K|\theta_i-\theta_{i-1}|\right)^2\leq V^2,
 \qquad K\geq2 .
\]
Splitting the expectation at $K=np_{\min}r/2$ and applying
Lemma~\ref{cmp:design} gives $\E_p d_n(\bf{X})=O(n^{-1})$.

For fixed $f\in\mathcal F$, write $f(x\pm t)=h(t)+e(t)$ on $(0,r]$, with
$h$ smooth on $[0,r]$. Since
$\sum_{i=2}^K(e(t_i)-e(t_{i-1}))^2\leq4\sum_{i=1}^K e(t_i)^2$,
\[
 d_n(\bf{X})\leq\frac{\bigl(\int_0^r |h'(t)| dt\bigr)^2}{K-1}
        +\frac{4}{K-1}\sum_{i=1}^K e(t_i)^2,\qquad K\geq2 .
\]
Conditional on $K$, the unordered distances have density bounded
by $p_{\max}/(p_{\min}r)$. Lemma~\ref{cmp:design} therefore gives
\[
 \limsup_{n\to\infty}\E_p d_n(\bf{X})
 \leq\frac{8p_{\max}}{p_{\min}r}\int_0^r e(t)^2 dt .
\]
The right-hand side can be made arbitrarily small by the density of
smooth functions in $L^2[0,r]$.

\noindent\textit{Symmetry and continuity in the local profile.}
Replacing $g$ by $-g$ changes $(H_-,H_+)$ to $(-H_+,-H_-)$.
Oddness of $\mathcal T$ and Brownian symmetry therefore give
$\mathcal L(-g)=\mathcal L(g)$. Fix $\Delta$ and suppose that
$g_j\to g$ in $L^1[0,T]$ for each $T>0$ as $j\to\infty$, with
$|g_j(u)|\leq\Delta u^\alpha$ almost everywhere. Both drifts
then converge uniformly on compact intervals. With the same $W$
for all $j$, both evaluations of $\mathcal T$ converge almost surely.
For a bound independent of $g$, observe that
$H_+(s)-H_-(s)=2\Delta s^{1+\alpha}/(1+\alpha)$. Hence, for
$0<u\leq t$,
\[
 0\leq M_{W+H_+}(u)-M_{W+H_-}(u)
 \leq \frac{2\Delta t^\alpha}{1+\alpha}.
\]
Taking infima over $0<u\leq t$ and using the truncation bound
from Appendix~\ref{sec:length-proof} yields
\[
 0\leq \mathcal T(W+H_+)-\mathcal T(W+H_-)
 \leq\inf_{t>0}\left\{\frac{2\Delta t^\alpha}{1+\alpha}+\frac{2}{t}\right\}.
\]
Since the right-hand side is finite and independent of $g$,
dominated convergence yields continuity of $\mathcal L$ for
local $L^1$ convergence under the stated pointwise bound.

\section{Proof of Remark~\ref{rem:affine}}\label{app:affine}

Suppose that the design is uniform on $[0,1]$, $p_{\min}=1$ and
the errors are Gaussian with known variance. For $\lambda=c\lambda_{n,0}$
we have $s_n=m/n$ and $\Delta=c^{2\alpha+1}$ in the notation of
Appendix~\ref{app:local}. Conditional on a design with $K\geq1$,
let $\ell_{\rm aff}$ be the minimum length of an interval with
center affine in the responses, length depending only on the design
and coverage at least $1-\gamma$ for every $f\in\mathcal F$.
On $\{K=0\}$ we set $\ell_{\rm aff}=0$ by convention.

A constant function has local profile $0$. The sequence in
Remark~\ref{rem:affine} has profile $g_\rho$ since $Ls_n^\alpha/a_n=\Delta$
and the sign change at distance $\rho s_n$ occurs at $u=\rho$
in \eqref{eq:local-drift}. The following theorem compares the
corresponding expected lengths.

\begin{theorem}\label{thm:all}
Fix $0<\alpha\leq1$ and $0<\gamma\leq0.05$. For every fixed
$c>0$ there is a constant $C_{\rm aff}$ such that
\[
 \lim_{n\to\infty}\E_p\left|\frac{\ell_{\rm aff}}{a_n}-C_{\rm aff}\right|=0 .
\]
There exist $c>0$ and a nonempty open interval
$J\subset(0,\infty)$ such that, for all $\rho\in J$,
\begin{equation}\label{eq:all}
 \mathcal L(g_\rho)<C_{\rm aff}<\mathcal L(0).
\end{equation}
\end{theorem}
The limiting affine length depends on $c$ only through the
normalization by $a_n$. We derive this limit and then choose $c$
and $\rho$ to separate it from the two limiting expected lengths
in \eqref{eq:all}.

\subsection{Length of the optimal affine interval}\label{sec:affine-details}

Fix a design with distinct covariates and $K\geq1$. Since the
regression function is unrestricted outside the chosen neighborhood,
a nonzero weight on any observation outside it would give unbounded
bias. For a center $a+\bf{w}^\top \bf{Y}$ based on the remaining observations,
put $\mu=f_\pm(x)$ and $e_i=\theta_i-\mu$. Every choice of
$|e_i|\leq b_i$ is attainable by taking $f$ to be constant on the
chosen side except at the observed covariates. Thus
\[
 \sup_{\mu\in\R, |e_i|\leq b_i}
 \left|a+(\bf{w}^\top\bf{1}-1)\mu+\bf{w}^\top \bf{e}\right|
 =\begin{cases}
  |a|+\sum_i|w_i|b_i,&\bf{w}^\top\bf{1}=1,\\
  \infty,&\bf{w}^\top\bf{1}\ne1 .
 \end{cases}
\]
We may therefore impose $\bf{w}^\top\bf{1}=1$. With standard deviation
$s=\sigma_0\|\bf{w}\|_2$ and absolute bias $st$, the coverage of an interval
of half-length $s q$ equals $\Phi(q-t)+\Phi(q+t)-1$. This expression
is nonincreasing in $t\geq0$, so the optimal intercept is zero.
Writing $A=\sum_i|w_i|b_i$, we obtain the minimum half-length
$s q(A/s)$ for a given $\bf{w}$, where
\[
 \Phi(q(t)-t)+\Phi(q(t)+t)=2-\gamma .
\]
Replacing $\bf{w}$ by $|\bf{w}|/\|\bf{w}\|_1$ divides both $A$ and $s$ by
$\|\bf{w}\|_1\geq1$. In what follows all minima over $\bf{w}$ are taken
over nonnegative weights summing to one.

For $\xi>0$, the equation
$\sum_i(v-b_i)_+^2=\sigma_0^2\xi^2$ has a unique solution
$v_\xi>\min_i b_i$. By the Cauchy--Schwarz inequality,
\[
 v_\xi-A=\sum_i w_i(v_\xi-b_i)
 \leq\sum_i w_i(v_\xi-b_i)_+
 \leq\|\bf{w}\|_2\Big\{\sum_i(v_\xi-b_i)_+^2\Big\}^{1/2}
 =\xi s .
\]
Both inequalities are equalities for
$w_i=(v_\xi-b_i)_+/\sum_{j=1}^K(v_\xi-b_j)_+$.
For $z=\Phi^{-1}(1-\gamma)$ and $z_2=\Phi^{-1}(1-\gamma/2)$,
the defining equation for $q$ gives
$1-\gamma\leq\Phi(q(t)-t)\leq1-\gamma/2$. Hence
\[
 v_\xi=\min_{\bf{w}}(A+\xi s),\qquad
 2v_z\leq\ell_{\rm aff}=2\min_{\bf{w}} s q(A/s)\leq2v_{z_2}.
\]

To determine the limit of $v_\xi/a_n$, set $v_\xi=0$ on $\{K=0\}$
and use $a_n^2/\sigma_0^2=1/m$ and
$b_i/a_n=\Delta(nt_i/m)^\alpha$. For fixed $y>0$, the sum
\[
 S_n(y)=\frac1{\sigma_0^2}\sum_{i=1}^K(a_ny-b_i)_+^2
       =\frac1m\sum_{i=1}^K\{y-\Delta(nt_i/m)^\alpha\}_+^2
\]
can be written in the original sample order as a sum of $n$
independent variables in $[0,y^2/m]$, each zero outside the
neighborhood. Consequently,
\begin{align*}
 \E_p S_n(y)
 &=\frac nm\int_0^r\{y-\Delta(nt/m)^\alpha\}_+^2 dt
 =\int_0^{nr/m}(y-\Delta u^\alpha)_+^2 du,\\
 \Var_p\{S_n(y)\}&\leq \frac{y^2}m \E_p S_n(y).
\end{align*}
For large $n$, the upper limit exceeds $(y/\Delta)^{1/\alpha}$.
Substituting $u=(y/\Delta)^{1/\alpha}v$ then yields
\[
 \E_p S_n(y)
 =y^2(y/\Delta)^{1/\alpha}I_\alpha
 =I_\alpha(y/c)^{1/\kappa},\qquad
 I_\alpha=\int_0^1(1-v^\alpha)^2 dv
 =\frac{2\alpha^2}{(1+\alpha)(1+2\alpha)},
\]
where $\kappa=\alpha/(2\alpha+1)$ as before. As $n\to\infty$,
$S_n(y)$ converges in probability to this strictly increasing
function of $y$. Since $\{v_\xi\leq a_ny\}=\{S_n(y)\geq\xi^2\}$
on $\{K\geq1\}$ and $\bP_p(K=0)=(1-r)^n$, inversion gives
\[
 v_\xi/a_n\xrightarrow{p}V(\xi):=c(\xi/\sqrt{I_\alpha})^{2\kappa} .
\]

For large $n$, the number $N$ of observations within distance
$2m/n$ on the chosen side is binomial with mean $2m$.
On $\{N\geq m\}$ assign equal weights to these observations.
On $\{N<m, K\geq1\}$ assign unit weight to a single observation.
The resulting values of $A+\xi s$ give
\[
 \frac{v_\xi}{a_n}\leq
 \begin{cases}
  2^\alpha\Delta+\xi\sqrt{m/N},&N\geq m,\\
  (Lr^\alpha+\xi\sigma_0)/a_n,&N<m .
 \end{cases}
\]
Since $\bP_p(N<m)\leq e^{-m/4}$ by Lemma~\ref{cmp:design}
and $a_n^{-1}=\sqrt m/\sigma_0$, the second moments of
$v_\xi/a_n$ are uniformly bounded. The convergence thus holds in
$L^1$ under the design law.

To obtain the exact limit for the affine interval, differentiate
the defining equation for $q$. With $\phi$ the standard normal
density,
\begin{align*}
 q'(t)&=\frac{\phi(q(t)-t)-\phi(q(t)+t)}
             {\phi(q(t)-t)+\phi(q(t)+t)}
       =\tanh\{tq(t)\},\\
 q''(t)&=\{1-q'(t)^2\}\{q(t)+tq'(t)\}>0 .
\end{align*}
Since $tq'(t)<t<q(t)$ for $t>0$ and $t+z\leq q(t)\leq t+z_2$,
$q(t)/t$ decreases from infinity to one, whereas $q'(t)$ increases
from zero to one. Thus $q(t_*)=(1+2\alpha)t_*q'(t_*)$ has a
unique solution $t_*>0$. Taking $\xi_*=2\alpha t_*$, convexity gives
\[
 s q(A/s)\geq s q(t_*)+q'(t_*)(A-st_*)
 =q'(t_*)(A+\xi_*s)\geq q'(t_*)v_{\xi_*}.
\]
For weights attaining $v_{\xi_*}$, denote the bias bound and
standard deviation by $A_*$ and $s_*$. The inequalities
$v_{\xi_*\pm\eta}\leq A_*+(\xi_*\pm\eta)s_*$ imply
\[
 \frac{v_{\xi_*+\eta}-v_{\xi_*}}{\eta}
 \leq s_*\leq\frac{v_{\xi_*}-v_{\xi_*-\eta}}{\eta},
 \qquad 0<\eta<\xi_* .
\]
For fixed $\eta\in(0,\xi_*)$, the two bounds divided by $a_n$
converge in probability as $n\to\infty$ to
\[
 \frac{V(\xi_*+\eta)-V(\xi_*)}{\eta}
 \quad\text{and}\quad
 \frac{V(\xi_*)-V(\xi_*-\eta)}{\eta},
\]
respectively. As $\eta\downarrow0$, both limits tend to
$V'(\xi_*)=2\kappa V(\xi_*)/\xi_*$. Hence
\[
 \frac{s_*}{a_n}\xrightarrow{p} V'(\xi_*),\qquad
 \frac{A_*}{s_*}=\frac{v_{\xi_*}}{s_*}-\xi_*
 \xrightarrow{p}\frac{V(\xi_*)}{V'(\xi_*)}-\xi_*
 =\frac{\xi_*}{2\alpha}=t_*.
\]
The quantities involving these weights can be assigned arbitrary
values on $\{K=0\}$. On $\{K\geq1\}$,
\[
 2q'(t_*)\frac{v_{\xi_*}}{a_n}\leq
 \frac{\ell_{\rm aff}}{a_n}\leq 2\frac{s_*}{a_n}q(A_*/s_*).
\]
Both bounds have the same probability limit because
$V'(\xi_*)q(t_*)=V(\xi_*)q'(t_*)$. Uniform integrability follows
from $\ell_{\rm aff}\leq 2v_{z_2}$. This proves the asserted
$L^1$ convergence with
\[
 2V(z)\leq C_{\rm aff}=2q'(t_*)V(\xi_*)\leq 2V(z_2).
\]

\subsection{Bounds on the limiting expected lengths}\label{sec:quantitative}

In the representation of $\mathcal L(g)$ in
Appendix~\ref{sec:path-limit-proof}, both shifted processes use
the same Brownian motion $W$. Monotonicity gives
\[
 \mathcal T(W+H_-)\leq\mathcal T(W)\leq\mathcal T(W+H_+).
\]
The difference of the outer terms is bounded by a deterministic
constant, and $2\mathcal T(W)$ has the standard logistic law by
Appendix~\ref{sec:length-proof}. Both outer terms are therefore
integrable. Brownian symmetry and oddness of $\mathcal T$ imply
\begin{align*}
 \mathcal L(g)-\log(2/\gamma-1)
 &=\E\{\mathcal T(W+H_+)-\mathcal T(W+H_-)\}\\
 &=\E\mathcal T(W+H_+)+\E\mathcal T(W-H_-).
\end{align*}

We use time inversion to bound these expectations. The centered
Gaussian process $\widetilde W_v=vW(1/v)$, $v>0$, has covariance
$uv\min(1/u,1/v)=\min(u,v)$ and extends continuously to
$\widetilde W_0=0$ almost surely, since
$W(t)/t\xrightarrow{\text{a.s.}}0$ as $t\to\infty$.
Thus $\widetilde W$ is standard Brownian motion. For a continuous
drift $H$ with $H(0)=0$, substituting $t=1/v$ and $s=1/u$ in
\eqref{eq:path-functional} gives
\begin{equation}\label{eq:inverted}
 \mathcal T(W+H)=\inf_{v>0}
 \max\left\{\sup_{u>v}\{\widetilde W_u+uH(1/u)-u\}, 
                    \widetilde W_v+vH(1/v)+v\right\}.
\end{equation}

Fix $y,d_1,d_2>0$. The increments
$\widetilde W_{y-t}-\widetilde W_y$ for $0\leq t\leq y$ and
$\widetilde W_{y+t}-\widetilde W_y$ for $t\geq0$ are independent
Brownian motions on their respective time intervals. Extending
the first by independent Brownian increments gives two independent
Brownian motions $B_1,B_2$ on $[0,\infty)$. Write
$Z_i=\sup_{t\geq0}\{B_i(t)-d_i t\}$. For $b>0$, stop the martingale
$\exp\{2d_i(B_i(t)-d_i t)\}$ at the first passage of $B_i(t)-d_i t$
to $b$ or at time $T$, whichever occurs first. The stopped variable
is bounded by $e^{2d_i b}$ and converges almost surely to
$e^{2d_i b}\mathbb I\{Z_i\geq b\}$ as $T\to\infty$. Thus
$\bP(Z_i\geq b)=e^{-2d_i b}$. Splitting the supremum at $y$
and using $\E\widetilde W_y=0$, we obtain
\begin{align*}
 &\E\sup_{u>0}\{\widetilde W_u-d_1(y-u)_+-d_2(u-y)_+\}\\
 &\quad\leq \E\max(Z_1,Z_2)
 =\int_0^\infty\{e^{-2d_1 b}+e^{-2d_2 b}-e^{-2(d_1+d_2)b}\} db\\
 &\quad=\frac1{2d_1}+\frac1{2d_2}-\frac1{2(d_1+d_2)}.
\end{align*}

\noindent\textit{Jump profile.}
For $g=g_\rho$ the drifts are
\[
 H_+(t)=P(t\wedge\rho),\qquad -H_-(t)=\{P(t)-P(\rho)\}_+,
 \qquad P(t)=\frac{2\Delta t^{1+\alpha}}{1+\alpha}.
\]
Take $y=1/\rho$ and suppose $h=P(\rho)>1$. For $H=H_+$ the
second argument of the maximum in \eqref{eq:inverted} tends to zero
as $v\downarrow0$, while the first increases to a nonnegative
supremum by continuity at zero. Consequently,
\[
 \mathcal T(W+H_+)\leq
 \sup_{u>0}\{\widetilde W_u+uH_+(1/u)-u\}.
\]
Since $uP(1/u)$ is decreasing in $u$,
\[
 uH_+(1/u)-u\leq
 \begin{cases}
  (h-1)u,&u\leq y,\\
  hy-u,&u>y
 \end{cases}
 =(h-1)y-(h-1)(y-u)_+-(u-y)_+ .
\]
The preceding bound for the Brownian supremum with
$(d_1,d_2)=(h-1,1)$ therefore gives
\begin{equation}\label{eq:early}
 \E\mathcal T(W+H_+)
 \leq (h-1)y+\frac{1}{2(h-1)}+\frac12-\frac{1}{2h}.
\end{equation}

For $H=-H_-$, restrict the infimum in \eqref{eq:inverted}
to $v\geq y$. Then $H(1/u)=0$ for all $u\geq v$. Set
$E_\pm=\sup_{s\geq0}\{\pm(\widetilde W_{y+s}-\widetilde W_y)-s\}$.
Enlarging the domain of the inner supremum to $[y,\infty)$
makes it independent of $v$, whence
\begin{align*}
 \mathcal T(W-H_-)
 &\leq\max\left\{\sup_{u\geq y}(\widetilde W_u-u),\
                    \inf_{v\geq y}(\widetilde W_v+v)\right\}\\
 &=\widetilde W_y+\max(E_+-y,y-E_-)\\
 &=\widetilde W_y+y-E_-+(E_++E_--2y)_+.
\end{align*}
Each $E_\pm$ is exponential with rate two. Using only the
marginal laws, we obtain
\begin{align*}
 \E\mathcal T(W-H_-)
 &\leq y-\tfrac12+\E(E_+-y)_++\E(E_--y)_+\\
 &=y-\tfrac12+2\int_y^\infty e^{-2t} dt
 =y-\tfrac12+e^{-2y}.
\end{align*}
Adding \eqref{eq:early} yields
\begin{equation}\label{eq:easy-jump}
 \mathcal L(g_\rho)\leq\log(2/\gamma-1)+hy+e^{-2y}
 +\frac{1}{2h(h-1)} .
\end{equation}

\noindent\textit{Constant profile.}
For $g=0$ we have $H_+=-H_-=P/2$. Retaining only the second
argument of the maximum in \eqref{eq:inverted} gives
\[
 \mathcal T(W+H_+)\geq\inf_{u>0}
 \left\{\widetilde W_u+u+\frac{\Delta u^{-\alpha}}{1+\alpha}\right\}.
\]
For $\ell>0$, the minimum of $\ell u+\Delta u^{-\alpha}/(1+\alpha)$
is attained at $u=\{\alpha\Delta/[(1+\alpha)\ell]\}^{1/(1+\alpha)}$
and equals $C\ell^\zeta$, where
\[
 \zeta=\frac{\alpha}{1+\alpha},\qquad
 C=\frac{1+\alpha}{\alpha}
       \left(\frac{\alpha\Delta}{1+\alpha}\right)^{1/(1+\alpha)}.
\]
Choosing $\ell=3/2$ and $\ell=1/2$ gives, with
$u_*=C\{(3/2)^\zeta-(1/2)^\zeta\}$,
\begin{align*}
 u+\frac{\Delta u^{-\alpha}}{1+\alpha}
 &\geq\max\{C(3/2)^\zeta-u/2,\ C(1/2)^\zeta+u/2\}\\
 &=\tfrac C2\{(3/2)^\zeta+(1/2)^\zeta\}+\tfrac12|u-u_*|.
\end{align*}
The bound on the Brownian supremum with $y=u_*$ and $d_1=d_2=1/2$
implies
\[
 \E\inf_{u>0}\{\widetilde W_u+|u-u_*|/2\}
 =-\E\sup_{u>0}\{-\widetilde W_u-|u-u_*|/2\}\geq-\tfrac32.
\]
Since $\mathcal L(0)-\log(2/\gamma-1)=2\E\mathcal T(W+H_+)$, it follows that
\begin{equation}\label{eq:flat-bound}
 \mathcal L(0)\geq\log(2/\gamma-1)+C\{(3/2)^\zeta+(1/2)^\zeta\}-3 .
\end{equation}

\subsection{Comparison of the limiting lengths}\label{sec:joint-comparison}

\begin{proof}[Completion of the proof of Theorem~\ref{thm:all}]
Take
\[
 h=\frac43,\qquad d=\frac94 z^2,\qquad
 \rho=\frac{\alpha h}{(1+\alpha)d},\qquad
 c=\left\{\frac{h(1+\alpha)}{2\rho^{1+\alpha}}\right\}^{1/(1+2\alpha)}.
\]
Then $P(\rho)=h>1$. To bound the right-hand side of
\eqref{eq:easy-jump}, use $z>3/2$ and the lower Mills bound
$\gamma=1-\Phi(z)\geq\phi(z)/(z+1/z)$ to obtain
\begin{align*}
 \log(2/\gamma-1)
 &< z^2/2+\log\{2\sqrt{2\pi}(z+1/z)\}\\
 &< z^2/2+\log(8z)\leq z^2+\log8-1/2 .
\end{align*}
Here the last inequality follows from $2\log z\leq z^2-1$.
Since $\rho\leq h/(2d)<1/7$,
\[
 \log(2/\gamma-1)+\frac{1}{2h(h-1)}+e^{-2/\rho}
 < z^2+\log8-1/2+9/8+e^{-14}<d .
\]
Thus $\mathcal L(g_\rho)<h/\rho+d=d(1+2\alpha)/\alpha$.
Using
\[
 V(z)^{1+2\alpha}
 =\frac{h(1+\alpha)}{2\rho^{1+\alpha}}
  \left\{\frac{z^2(1+\alpha)(1+2\alpha)}{2\alpha^2}\right\}^{\alpha}
\]
and the expression for $\rho$, we obtain
\begin{align*}
 \left\{\frac{\mathcal L(g_\rho)}{2V(z)}\right\}^{(1+2\alpha)/\alpha}
 &<\left\{\frac{d(1+2\alpha)}{2\alpha V(z)}\right\}^{(1+2\alpha)/\alpha}\\
 &=\frac{\alpha hd}{2z^2}
   \left\{\frac{1+2\alpha}{(1+\alpha)^2}\right\}^{(1+\alpha)/\alpha}.
\end{align*}
The logarithmic derivative of the last expression with respect to
$\alpha$ is
\[
 \frac{1}{\alpha(1+2\alpha)}
 +\frac{1}{\alpha^2}\log\frac{(1+\alpha)^2}{1+2\alpha}>0 .
\]
Since $hd/(2z^2)=3/2$, the expression is at most its value
$27/32$ at $\alpha=1$. This proves $\mathcal L(g_\rho)<2V(z)$.

For the constant profile, $\log(2/\gamma-1)\geq\log39>3$ and
\eqref{eq:flat-bound} imply
\[
 \mathcal L(0)>C\{(3/2)^\zeta+(1/2)^\zeta\}
 \geq 2C(3/4)^{\zeta/2}.
\]
To compare this lower bound with $2V(z_2)$, note that
\[
 \frac\gamma2=\int_z^\infty \phi(u+z_2-z) du
 \leq e^{-(z_2^2-z^2)/2}\int_z^\infty\phi(u) du
 =\gamma e^{-(z_2^2-z^2)/2},
\]
so $z_2^2\leq z^2+2\log2<(5/3)z^2$.
By the formulas for $C$ and $V$,
\begin{align*}
 C^{1+\alpha}&=\left(\frac{1+\alpha}{\alpha}\right)^\alpha
 c^{1+2\alpha},\\
 \left\{\frac{C}{V(z_2)}\right\}^{(1+2\alpha)/\alpha}
 &=\frac{C(1+\alpha)I_\alpha}{\alpha z_2^2}
 =\frac{2\alpha C}{(1+2\alpha)z_2^2}.
\end{align*}
Substituting $C=(1+\alpha)(\alpha h/2)^{1/(1+\alpha)}/(\alpha\rho)$
and $\rho=\alpha h/\{(1+\alpha)d\}$ gives
\begin{align*}
 \left\{\frac{C(3/4)^{\zeta/2}}{V(z_2)}\right\}^{(1+2\alpha)/\alpha}
 &=\frac{d}{z_2^2}\frac{(1+\alpha)^2}{1+2\alpha}
   \left(\frac{3}{2\alpha h}\right)^\zeta
   \left(\frac34\right)^{1/(2+2\alpha)}\\
 &>\frac{27}{20}\sqrt{\frac34}>1 ,
\end{align*}
where we used $3/(2\alpha h)\geq9/8$.
We conclude that
\[
 \mathcal L(g_\rho)<2V(z)\leq C_{\rm aff}\leq 2V(z_2)<\mathcal L(0).
\]
With $c$ fixed, $\int_0^T|g_{\rho'}(u)-g_\rho(u)| du
\leq2\Delta T^\alpha|\rho'-\rho|$ for every $T>0$.
Continuity of $\mathcal L$ established in
Appendix~\ref{sec:path-limit-proof} therefore extends the strict
comparison to an open interval of jump locations containing $\rho$.
\end{proof}

\Needspace{16\baselineskip}
\section{Joint choice of rank and penalty for maximum interval length}\label{app:joint-rank}

Fix the design and $\sigma_0>0$. In \eqref{eq:tvd-ci}, use rank
$j$ in both fits and the limiting law of the noise term at that
rank to determine the critical value.
For $a\geq0$ and $0<\gamma<1$, write
\[
 q(a)=\inf\{y:H_a(y)\geq1-\gamma/2\},\qquad
 q(0)=\log(2/\gamma-1).
\]
Extending the interval between the two fitted values by
$\sigma_0^2q(a_{K,j})/(2\lambda)$ in each direction gives the following
maximum length over all response vectors.
\[
 B(j,\lambda)=
 \sup_{\bf{v}\in\R^K}\big\{\hat\theta_{\lambda,j}(\bf{v}+\bf{b})
                  -\hat\theta_{\lambda,j}(\bf{v}-\bf{b})\big\}
       +\frac{\sigma_0^2}{\lambda}q(a_{K,j}),
 \quad a_{K,j}=\frac{\sigma_0^2}{\lambda^2}\min\{j-1,K-j\}.
\]
For $1<j<K$, changing the penalty also changes the rescaled
distance $a_{K,j}$ and hence the quantile $q(a_{K,j})$.

\begin{proposition}\label{prop:joint-rank}
Let $K\geq1$, $0\leq b_1\leq\cdots\leq b_K$ and $0<\gamma\leq1/2$.
With $\min\emptyset=+\infty$,
\begin{equation}\label{eq:joint-rank}
\begin{aligned}
 \inf_{1\leq j\leq K, \lambda>0}B(j,\lambda)
 &=\inf_{\lambda>0}B(1,\lambda)\\
 &=\min\left\{2\bar b_K,\
      \min_{1\leq m<K}\left(2\bar b_m+\sigma_0\sqrt{\frac{8q(0)}{m}}\right)\right\}.
\end{aligned}
\end{equation}
If $m<K$ attains the overall minimum on the right, the pair
\[
 j=1,\qquad \lambda=\sigma_0\sqrt{m q(0)/2}
\]
attains the infimum on the left. Otherwise $B(1,\lambda)\to2\bar b_K$
as $\lambda\to\infty$.
\end{proposition}

Although $m$ determines the penalty, both fits use all $K$
observations. The condition $\gamma\leq1/2$ suffices for this
comparison of lengths and is not required for the coverage result
in Theorem~\ref{thm:ci}. Taking $\lambda\to\infty$
at fixed $K$ in the last case falls outside the asymptotic
regime of Theorem~\ref{thm:logistic}.

The following bound controls the reduction in the critical value
as the rescaled distance from the nearer end increases.

\begin{lemma}\label{lem:joint-quantile}
If $0<\gamma\leq1/2$, then for all $a\geq0$ and $u>0$,
\begin{equation}\label{eq:joint-quantile}
 (u+a)\{q(a)+2/u\}^2\geq8q(0).
\end{equation}
\end{lemma}

\begin{proof}[Proof of Proposition~\ref{prop:joint-rank}]
For $j\leq m$, let $\bar b_{j:m}=(m-j+1)^{-1}\sum_{i=j}^m b_i$.
We first establish the identity
\begin{equation}\label{eq:joint-gap}
 B(j,\lambda)=
 2\min_{j\leq m\leq K}
 \left\{\bar b_{j:m}+\frac{\lambda\mathbb I\{m<K\}}{m-j+1}\right\}
 +\frac{\sigma_0^2}{\lambda}q(a_{K,j}).
\end{equation}
For $j=1$, equality follows from Proposition~\ref{prop:identification}
and \eqref{eq:first-coordinate}. To prove the identity at every
rank, fix $\bf{v}$ and set $\bf{w}^\pm=\hat{\bf{\theta}}_\lambda(\bf{v}\pm \bf{b})$.
The optimality conditions in the proof of Lemma~\ref{lem:first-coordinate}
give
\[
 w_i^\pm-(v_i\pm b_i)=\lambda(z_i^\pm-z_{i-1}^\pm),
 \qquad |z_i^\pm|\leq1.
\]
Put $D_i=w_i^+-w_i^-$ and $h_i=z_i^+-z_i^-$. Since
$z_i^\pm\in\partial|\cdot|(w_{i+1}^\pm-w_i^\pm)$ for $1\leq i<K$,
monotonicity of the subdifferential gives
\[
 D_i=2b_i+\lambda(h_i-h_{i-1})\quad(1\leq i\leq K),\quad h_0=h_K=0,\quad
 h_i(D_{i+1}-D_i)\geq0\quad(i<K).
\]
If $\bf{h}$ had a negative minimum, the smallest minimizing index $i$ would satisfy
$h_{i-1}>h_i\leq h_{i+1}$ and hence
$D_i<2b_i\leq2b_{i+1}\leq D_{i+1}$, a contradiction.
Thus $h_i\geq0$. If $h_i>0$, then $D_i\leq D_{i+1}$, and if $h_i=0$,
then $D_i\leq2b_i\leq2b_{i+1}\leq D_{i+1}$. For $j\leq m\leq K$,
\[
 (m-j+1)D_j\leq\sum_{i=j}^m D_i
 =2\sum_{i=j}^m b_i+\lambda(h_m-h_{j-1})
 \leq2\sum_{i=j}^m b_i+2\lambda\mathbb I\{m<K\}.
\]
This proves the upper bound. To attain it for $j>1$, take
$v_i=-M$ for $i<j$, $v_j=\lambda$ and $v_i=0$ for $i>j$.
Since $|w_i^\pm-(v_i\pm b_i)|\leq2\lambda$, we have
$w_{j-1}^\pm<w_j^\pm$ for sufficiently large $M$, which gives
$z_{j-1}^\pm=1$. Since $v_j-\lambda z_{j-1}^\pm=0$, the equations
on $j,\ldots,K$ are precisely the optimality conditions for TVD
applied to $\pm(b_j,\ldots,b_K)$. By oddness and
\eqref{eq:first-coordinate},
\[
 w_j^+-w_j^-=2T_\lambda((b_j,\ldots,b_K))
 =2\min_{j\leq m\leq K}
 \left\{\bar b_{j:m}+\frac{\lambda\mathbb I\{m<K\}}{m-j+1}\right\},
\]
since $\bf{b}$ is nondecreasing. This proves \eqref{eq:joint-gap}.

For $m<K$, put $u=(m-j+1)\sigma_0^2/\lambda^2$. Since
$u+a_{K,j}\leq m\sigma_0^2/\lambda^2$ and $\bar b_{j:m}\geq\bar b_m$,
Lemma~\ref{lem:joint-quantile} gives
\begin{align*}
 2\bar b_{j:m}+\frac{2\lambda}{m-j+1}
     +\frac{\sigma_0^2}{\lambda}q(a_{K,j})
 &\geq 2\bar b_m+\frac{\sigma_0^2}{\lambda}
             \sqrt{\frac{8q(0)}{u+a_{K,j}}}\\
 &\geq 2\bar b_m+\sigma_0\sqrt{\frac{8q(0)}{m}}.
\end{align*}
For $m=K$, the corresponding term is at least $2\bar b_K$.
This gives the lower bound in \eqref{eq:joint-rank}. At $j=1$,
we can interchange the finite minimum over $m$ and the infimum
over $\lambda$. For $m<K$,
\[
 \min_{\lambda>0}\left\{\frac{2\lambda}{m}+
       \frac{\sigma_0^2q(0)}{\lambda}\right\}
 =\sigma_0\sqrt{8q(0)/m},
 \qquad \lambda_*=\sigma_0\sqrt{m q(0)/2},
\]
where $\lambda_*$ is the minimizer. The term for $m=K$ tends
to $2\bar b_K$ as $\lambda\to\infty$, as required.
\end{proof}

\begin{proof}[Proof of Lemma~\ref{lem:joint-quantile}]
For $a=0$, subtracting $8q(0)$ from the left side of
\eqref{eq:joint-quantile} gives $\{uq(0)-2\}^2/u$. Let $a>0$
and put $y=q(a)$ and $\Delta=H_a(y)-H_0(y)$. By continuity, $H_a(y)=H_0(q(0))=1-\gamma/2$.
Since $H_a\leq H_\infty$ on the positive half-line and
(Appendix~\ref{app:rank})
\[
 1-H_\infty(y)=\frac{2y-1+e^{-2y}}{4\sinh^2 y},
 \qquad 1-H_\infty(3/4)>1/4\geq\gamma/2,
\]
we have $y>3/4$.

To eliminate $u$, put $v=ay$ and substitute $t=yu/2$. Then
\[
 \inf_{u>0}\frac{(u+a)(y+2/u)^2}{8y}
 =F(v),\qquad
 F(v)=\inf_{t>0}\frac{t+v/2}{4}(1+1/t)^2.
\]
As an infimum of increasing affine functions, $F$ is nondecreasing
and concave. Differentiation gives the minimizer
$t=(1+\sqrt{1+4v})/2$, whence
\[
 F(0)=1,\qquad F(3/2)>1.54,\qquad F(4)>2.20.
\]
Using the chords from $0$ to $3/2$ and from $0$ to $4$, respectively,
we see that $F(v)\geq q(0)/y$ follows from
\[
 \frac{q(0)}y-1\leq
 \begin{cases}
  \min\{0.36v,1/2\},&3/4<y\leq3,\\
  \min\{0.30v,1\},&y\geq3.
 \end{cases}
\]

\emph{Case 1. $3/4<y\leq3$.}
We first prove $H_\infty(y)\leq H_0(3y/2)$.
Using $2H_\infty(y)-1=\coth y-y/\sinh^2 y$, this reduces to
\[
 D(y)=2y\cosh(3y/4)-\sinh(5y/4)-\sinh(3y/4)\geq0.
\]
For odd $k\geq1$, the coefficient of $y^k$ in $D(y)$ is
\[
 \frac{(3/4)^k}{k!}\{8k/3-(5/3)^k-1\}.
\]
It vanishes for $k=1$, is positive for $k=3$ and is negative for
$k\geq5$ since the expression in braces is negative and decreasing
there. Thus $D(y)/y^3$ is decreasing and
$D(3)>e^{9/4}(5-e^{3/2})/2>0$.

To bound $\Delta$ in terms of $a$, use the exit
integral in Appendix~\ref{app:rank}. We bound the exponential
weight by one and remove the upper boundary. The reflection principle
then gives
\begin{align*}
 \Delta
 &\leq \frac{y}{\sinh y}\int_0^1
 \sinh \left(\frac{(1-r)y}{2}\right)
 2\Phi \left(-\frac{1+r}{\sqrt a}\right) dr\\
 &\leq\frac{0.36ay}{2\cosh(y/2)}
 \int_0^1\frac{1-r}{(1+r)^2} dr
 =\frac{0.36v(1-\log 2)}{2\cosh(y/2)}.
\end{align*}
The second inequality uses convexity of $\sinh$ on $[0,\infty)$
and $\sup_{x>0}2x^2\Phi(-x)<0.36$. To verify the latter bound,
write $\phi=\Phi'$. For $x>0$,
\[
 \frac{d}{dx}\left\{\frac{x^2+2}{x(x^2+3)}\phi(x)-\Phi(-x)\right\}
 =-\frac{6\phi(x)}{x^2(x^2+3)^2}<0.
\]
The expression in braces tends to zero at infinity. At a maximizer
$x$ of $2x^2\Phi(-x)$, we have $2\Phi(-x)=x\phi(x)$, so
$x^4+x^2<4$ and $x<5/4$. Hence the maximum is
$x^3\phi(x)\leq(5/4)^3\phi(5/4)<0.36$.

By log concavity of $y/\cosh(3y/4)$, comparison at the two endpoints gives
\[
 \frac{\sinh(y/4)}{\cosh(3y/4)}
 \geq\frac{y}{4\cosh(3y/4)}>0.156>\frac{1-\log 2}{2}.
\]
Combining this with the bound on $H_\infty$ and the identity
\[
 H_0(3y/2)-H_0(y)=\frac{\sinh(y/4)}{2\cosh(3y/4)\cosh(y/2)}
\]
yields $\Delta\leq\min\{0.72v,1\}\{H_0(3y/2)-H_0(y)\}$.
For $d=\min\{0.72v,1\}$, concavity of $H_0$ on $[0,\infty)$ yields
\[
 H_0(q(0))\leq(1-d)H_0(y)+dH_0(3y/2)
 \leq H_0\big(y[1+\min\{0.36v,1/2\}]\big).
\]

\emph{Case 2. $y\geq3$.}
Since $1-H_0(q(0))\geq1-H_\infty(y)>(2y-1)e^{-2y}$,
we have $q(0)<2y$. To obtain the bound for small $v$, recall
from Appendix~\ref{app:rank} that the joint distribution of the
initial and final positions on $\{\tau_y>a\}$ is symmetric in
the two positions. Hence sign changes without exit cancel in
$\Delta$, giving
\[
 \Delta\leq\bP\{U_y>0, \tau_y\leq a, \mathcal Z_y(\tau_y)=-1\}
 \leq\{1-H_0(y)\}\bP \left\{\min_{0\leq t\leq a}(W(t)-yt/2)\leq-1\right\}.
\]
The last inequality uses independence of $U_y$ and $W$. Write
\[
 S_b(z)=\bP \left\{\min_{0\leq t\leq z}(W(t)-t/2)>-b\right\},
 \qquad b>0,\ z\geq0.
\]
Brownian scaling yields
\[
 \frac{1-H_a(y)}{1-H_0(y)}\geq S_y(ay^2)\geq S_3(ay^2).
\]
The reflection principle and a change of drift at the hitting
time of $-3$ give
\[
 g(z)=-S_3'(z)=\frac{3}{\sqrt{2\pi z^3}}
 \exp \left\{-\frac{(3-z/2)^2}{2z}\right\},
 \qquad \frac{d}{dz}\log\{4e^{z/4}g(z)\}=\frac{(z-6)^2}{8z^2}.
\]
Thus $4e^{z/4}g(z)$ increases from zero to infinity.
The derivative of $S_3(z)-e^{-z/4}$ changes sign once, from positive
to negative. Since the difference vanishes at zero and tends to zero
at infinity, $S_3(z)\geq e^{-z/4}$. Substituting
$H_a(y)=H_0(q(0))$ gives
\[
 e^{q(0)-y}\leq 1+(1+e^{-y})(e^{ay^2/4}-1)
 \leq \exp\{(1+e^{-y})ay^2/4\},
\]
where we used $(1+x)^p\geq1+px$ for $x\geq0$ and $p\geq1$.
Consequently $q(0)/y-1\leq (1+e^{-3})v/4<0.30v$.
\end{proof}
\clearpage
\bibliographystyle{plainnat}
\bibliography{main}

\end{document}